\documentclass[11pt,reqno]{amsart} 
\usepackage[left=2cm,right=2cm,bottom=3cm]{geometry}
\usepackage{amsfonts}
\usepackage{amsmath}
\usepackage{amssymb}
\usepackage{mathtools}
\usepackage{amsthm}
\usepackage{pgfplots}
\pgfplotsset{compat=newest}
\usepackage[shortlabels]{enumitem}
\usepackage{tikz}   
\usepackage{tikz-cd}  
\usepackage{changepage}
\usetikzlibrary{arrows}
\usepackage{bm}
\usepackage{graphicx}
\usepackage{cases}
\usepackage{appendix}
\usepackage{esint}
\usepackage[hypertexnames=false]{hyperref}
\usepackage{mathrsfs}
\usepackage{mathrsfs}
\numberwithin{equation}{section}

\theoremstyle{plain}
\newtheorem{thm}{Theorem}
\newtheorem{lem}[thm]{Lemma}
\newtheorem{prop}[thm]{Proposition}

\theoremstyle{definition}
\newtheorem{defn}[thm]{Definition}

\newtheorem*{claim}{Claim}
\numberwithin{thm}{section}

\newcommand{\R}{\mathbb{R}}  

\newcommand{\p}{\partial}  

\newcommand{\dif}{\,\textup{d}} 

\newcommand{\Hau}{\mathcal{H}} 
\newcommand{\dist}{\textup{dist}}
\newcommand{\Id}{\textup{Id}}

\usepackage{xcolor}
\usepackage{listings}

\begin{document}
\title[Hessian estimates]{Hessian estimates for stationary harmonic maps}
\author{Xuanyu Li}
\address{Department of Mathematics, Cornell University, Ithaca, NY 14853, USA}
\email{xl896@cornell.edu}
\begin{abstract}
    We show the $L^1$ norm of the Hessian of a stationary harmonic map is uniformly bounded in the interior in terms of its energy, the dimension of the domain and the geometry of target manifold. Our method is based on a weighted energy decomposition and fine characterization of the energy decay in annular regions. 
\end{abstract}
\maketitle

\tableofcontents
\section{Introduction}
In this paper, we study stationary harmonic maps from a bounded Euclidean domain $\Omega$ to a closed manifolds $M^m$. For convenience, we assume $M$ is isometrically embedded in some high dimensional Euclidean space $M\hookrightarrow \R^N$. Stationary harmonic maps are critical points of the energy functional
$$ E(u)=\int_{\Omega}\vert\nabla u\vert^2\dif x,\text{ for }u\in W^{1,2}(\Omega,M). $$
We refer readers to Section \ref{s: preliminaries} for the precise definition of stationary harmonic maps. As the solution to a non-linear variational problem, a stationary harmonic map $u$ is not necessarily smooth. A well known problem is what elliptic estimates can be imposed for a general stationary harmonic map. We will prove a uniform Hessian estimates in this paper, which is the borderline case allowed by the size of stationary harmonic maps.
\begin{thm}\label{thm: main theorem}
    Let $n\geqslant2$ and let $u:B_{10}^n\rightarrow M$ be a stationary harmonic map with $E(u)=\int_{B_{10}}|\nabla u|^2\dif x\leqslant\Lambda$. Then, there exists $C(n,M,\Lambda)>0$ such that
    $$\int_{B_1}\vert\nabla^2u\vert\dif x\leqslant C(n,M,\Lambda).$$
\end{thm}
When we are writing constants $C=C(n,M,\Lambda)$, we mean a constant that may depend on $n, M$ and $\Lambda$ while its value can change from line to line.

One of main difficulties in the study of stationary harmonic maps is the energy concentration. A $W^{1,2}$ weak convergence sequence $\lbrace u_i\rbrace$ of stationary harmonic maps may lose energy in the limit. By the work of F. Lin \cite{LinGradientEstimates}, such an energy concentration is captured by a codimension 2 defect measure $\nu$. Near the support of $\nu$, $\vert\nabla^2 u_i\vert$ blows up at a rate $1/r^2$ where $r$ is the distant to the support of $\nu$. The codimension 2 bound for $\nu$ allows us to cover $\nu$ be $\cup B_{r_j}(x_j)$ with $\sum_jr_j^{n-2}\leqslant C$. Therefore, for any $p>1$,
$$\int\vert\nabla^2 u_i\vert^p\dif x\approx\sum_jr_j^{n-2p},$$
which must tend to infinity. As such, it is impossible to prove $W^{2,p}$ estimate in general for any $p>1$ and the borderline case $p=1$ is the best estimate we can hope. It is even possible to establish the intermediate uniform $L^{3,\infty}$ bound for stationary harmonic maps as noted by M. Gianocca \cite{Gianocca2026}.

As noted by F. Lin and T. Rivi\`ere \cite{LinRiviere}, such a Hessian estimate implies the energy identity of stationary harmonic maps, which states that the energy density of the defect measure of the energy concentration of harmonic maps can be calculated by the energies of harmonic maps from 2-d spheres. Moreover, they notice that when the target manifold is the round sphere, the symmetry of the target allows them to derive the conversation law for the stationary harmonic maps, and this conversation law allows them to establish the uniform $L^1$ Hessian estimates in that setting. When the target manifold has certain symmetry or there are complex structures compatible with the maps, the corresponding $L^1$ Hessian estimate can be derived using similar ideas, see for example F. Lin and C. Wang \cite{LinWangQuasiharmonicsphere}, C. Wang \cite{WangTriholomorphicmaps},  C. Bellettini and G. Tian \cite{BellettiniTian} and H. Zhang and M. Zhu \cite{ZhangZHu}. Moreover, such a bound is known for the energy minimizing maps through the Minkowski content estimate of singular set by J. Cheeger and A. Naber \cite{CheegerNaber} and A. Naber and D. Valtorta \cite{NaberValtortaRectifiable}. For 2-dimensional domains, T. Lamm and B. Sharp \cite{LammSharp} have derived the $L^1$ Hessian estimate for general targets. Finally, the energy identity for stationary harmonic maps is derived by A. Naber and D. Valtorta \cite{NaberVolortaEnergyIdentity} through energy estimates in annular regions. See also the author's work \cite{li2025energy} on the related energy identity for Ginzburg-Landau approximation of harmonic maps.

There are many similar estimates among other geometric variational problems. W. Jiang and A. Naber \cite{JiangNaber} proved the uniform $L^2$ curvature bound for manifolds with Ricci curvature bounded in $L^{\infty}$. A. Naber and D. Valtorta \cite{NaberValtortaYangMills} derived the uniform $L^1$ estimate for stationary Yang-Mills connections. The methods used to derive above two results build on the $\epsilon$-harmonic gauges in annular regions, and their estimates make use of the Green functions. When the singular sets of the objects have codimension at least three, the Green function takes the form of $cr^{\alpha}$ which leads to the key super convexity used in \cite{JiangNaber} and \cite{NaberValtortaYangMills}. In the setting of stationary harmonic maps, however, the codimension two singular sets make such a Green function grows like $\log r$ and therefore create extra difficulty in the analysis.

\subsection*{AI usage statement}
The author first derived a proof for the $L^1$ Hessian estimates of harmonic maps from 2-dimensional domains independently using the idea of the energy decompositions discussed in Section \ref{s: energy decomposition in annular regions}. The author then started to investigate higher dimensional cases. At first, the author tried to carry the radial derivative tricks of \cite{NaberVolortaEnergyIdentity} into the current weighted energy decomposition setting by himself, but that calculation did not go through because there is an uncontrollable term $\vert\nabla\mathfrak{r}_x\vert/\mathbf{r}_x$. The author then collaborated with a publicly available LLM to derive finer and more local arguments. Finally, the author obtained the current version of the proof. When preparing this manuscript, the author noticed the work \cite{GuoXiang}, which established the same result in this paper using different methods. Although the paper is not totally polished yet, the author decided to post it first. The author will polish the proof further in the next version of this paper.

\section{Preliminaries}\label{s: preliminaries}
In this section we recall some preliminary results regarding the stationary harmonic maps and the annular regions, in particular those used by A. Naber and D. Valtorta \cite{NaberVolortaEnergyIdentity}. We refer readers to \cite{NaberVolortaEnergyIdentity} for the proof of the corresponding properties and omit them here. We also refer readers to the monograph of F. Lin and C. Wang \cite{LinWangBook} for a comprehensive understanding of stationary harmonic maps.
\begin{defn}
    Let $\Omega\subset\R^n$ be an open set. We say $u\in W^{1,2}(\Omega,M)$ is a \textbf{stationary harmonic map} if it satisfies the following two equations
    \begin{align}
        \int_{\Omega}\langle\nabla u,\nabla X\rangle\dif x=\int_{\Omega}\langle A_u(\nabla u,\nabla u),X\rangle\dif x,\quad&\text{ for all }X\in C_c^{\infty}(\Omega,\R^N);\nonumber\\
        \int_{\Omega}\vert\nabla u\vert^2\operatorname{div}\xi\dif x=2\sum_{i,j=1}^n\int_{\Omega}\langle\p_{i}u,\p_{j}u\rangle\p_{i}\xi^{j}\dif x,\quad&\text{ for all }\xi\in C_c^{\infty}(\Omega,\R^n).\tag{*}\label{eq: stationary equation}
    \end{align}
\end{defn}
Stationary harmonic maps satisfy the following $\varepsilon_0$-regularity.
\begin{thm}[R. Schoen and K. Uhlenbeck \cite{SchoenUhlenbeckRegularity}, F. Bethuel \cite{Bethuel} and T. Rivi\`ere and M. Struwe \cite{RiviereStruwe}]\label{thm: epsilon regularity}
    Let $r>0$ and $u\in W^{1,2}(B_{4r},M)$ be a stationary harmonic map. There exists $\varepsilon_0=\varepsilon_0(n,M)>0$ such that if
    $$r^{2-n}\int_{B_{2r}}\vert\nabla u\vert^2\dif x\leqslant\varepsilon_0,$$
    then $u\in C^{\infty}(B_r,M)$ with estimates
    $$\sup_{B_r}( r^2\vert\nabla u\vert^2+r^4\vert\nabla^2 u\vert^2)\leqslant \frac{C(n,M)}{r^{n-2}}\int_{B_{2r}}\vert\nabla u\vert^2\dif x.$$
\end{thm}
\subsection{partial energy densities}
   Let us consider the energy density 
    $$\theta(x,r)=\frac{1}{r^{n-2}}\int_{B_r(x)}\vert\nabla u(y)\vert^2\dif y.$$
    
    The energy density satisfies the monotonicity formula,  which can be proved by taking $\xi(y)=\rho_r(y-x)(y-x)$ in the stationary equation \eqref{eq: stationary equation}, where $\rho_r(y-x)$ is a family of cutoff functions approximating the characteristic function of $B_r(x)$.
    \begin{lem}\label{lem: monotonicity formula}
        Let $u:B_{10}\rightarrow M$ be a stationary harmonic map and $B_r(x)\subset B_R(x)\Subset B_{10}$. There holds
        $$\theta(x,R)-\theta(x,r)=2\int_{B_R(x)\setminus B_r(x)}\vert y-x\vert^{-n}\vert\nabla_{y-x}u(y)\vert^2\dif y\geqslant0.$$
        In particular, 
        $$2^{n+1}r^{-n}\int_{B_r(x)\setminus B_{r/2}(x)}\vert\nabla_{y-x}u\vert^2\geqslant\theta(x,r)-\theta(x,r/2)\geqslant2r^{-n}\int_{B_r(x)\setminus B_{r/2}(x)}\vert\nabla_{y-x}u(y)\vert^2.$$
    \end{lem}
    
    As a corollary of Lemma \ref{lem: monotonicity formula}, we have
    \begin{lem}
        Let $u:B_{10}\rightarrow M$ be a stationary harmonic map. If $B_r(x)\subset B_{r'}(x')\Subset B_{10}$ and $r\geqslant r'/10$, then
        $$\theta(x,r)\leqslant C(n)\theta(x',r').$$
    \end{lem}
    We also need the definition of energy density on the components of the energy. These components are no longer monotone, but we will be able to control them by the pinching of monotone quantities.
    \begin{defn}\label{def: partial energies}
        Given $u\in W^{1,2}(B_{10},M), B_r(x)\Subset B_{10}$ and $(n-2)$-dimensional plane $L\subset\R^n$, we define the following partial energies. Below $\pi_L$ and $\pi_{L}^{\perp}$ denote respectively the orthogonal projection to $L$ and $L^{\perp}$.
        \begin{enumerate}
            \item $$\theta(x,r;L)=r^{2-n}\int_{B_r(x)}\vert\pi_L\nabla u(y)\vert^2\dif y;$$
            \item $$\theta(x,r;n_{L^{\perp}})=r^{-n}\int_{B_r(x)\setminus B_{r/2}(x+L)}\vert\nabla_{\pi_{L}^{\perp}(y-x)}u\vert^2\dif y=r^{-n}\int_{B_r(x)\setminus B_{r/2}(x+L)}\vert\pi_{L}^{\perp}(y-x)\vert^2\vert\nabla_{n_{L^{\perp}}}u\vert^2\dif y,$$ where $n_{L^{\perp}}=n_{L^{\perp}}(y-x)=\pi_{L}^{\perp}(y-x)/\vert \pi_{L}^{\perp}(y-x)\vert$ is the radial direction in 2-dimensional plane $L^{\perp}$;
            \item $$\theta(x,r;\alpha_{L^{\perp}})=r^{-n}\int_{B_r(x)\setminus B_{r/2}(x+L)}\vert\pi_{L}^{\perp}(y-x)\vert^2\vert\nabla_{\alpha_{L^{\perp}}}u\vert^2\dif y,$$ where $\alpha_{L^{\perp}}=\alpha_{L^{\perp}}(y-x)$ is the $\pi/2$ rotation of $n_{L^{\perp}}$ in $L^{\perp}$;
            \item $$\theta(x,r;L^{\perp})=\theta(x,r;n_{L^{\perp}})+\theta(x,r;\alpha_{L^{\perp}})=r^{-n}\int_{B_r(x)\setminus B_{r/2}(x+L)}\vert\pi_{L}^{\perp}(y-x)\vert^2\vert\pi_{L}^{\perp}\nabla u\vert^2\dif y.$$
        \end{enumerate}
    \end{defn}
    We emphasize that the partial energies with respect to $L$ and $L^{\perp}$ use different weights. In particular, the one with respect to $L^{\perp}$ uses a quadratic decaying weight $\vert\pi_L^{\perp}(y-x)\vert^2$. We observe the following comparison for $L$-energy: if $B_{r}(x)\subset B_{r'}(x')$ and $r\geqslant r'/10$, there holds
    $$\theta(x,r;L)\leqslant C(n)\theta(x',r';L).$$

    We need the following quantitative cone splitting result for the use of rest of this paper.
    \begin{lem}[{Cf. \cite[Theorem 2.21]{NaberVolortaEnergyIdentity}}]\label{lem: quantitative cone splitting}
        Let $u:B_{10}\rightarrow M$ be a stationary harmonic map with $10^{2-n}\int_{B_{10}}\vert\nabla u\vert^2\dif y\leqslant \Lambda$. Let $x_0,x_1,\dots,x_{n-2}\in B_1$ be points such that 
        $$x_i\notin B_{1/2}(x_{0}+L_{i-1}),\text{ for }1\leqslant i\leqslant n-2,\quad L_0=\{0\},\quad L_i=\operatorname{span}\lbrace x_1-x_0,\dots,x_{i}-x_0\rbrace.$$
        Write $L=L_{n-2}$. We have
        $$\theta(x_0,1;L)+\theta(x_0,1;L^{\perp})\leqslant C(n,\Lambda)\sum_{i=0}^{n-2}\int_{B_4}\vert\nabla_{y-x_i}u\vert^2\dif y.$$
    \end{lem}
    \subsection{Annular regions and bubble regions}
    The decomposition used below consists of regular balls, bubble regions, and annular regions. On a bubble region the map is close to a two-dimensional harmonic map. Annular regions connect the bubble regions, and the derivatives may become large near their central set. We give the definitions of the latter two types of regions.
    \begin{defn}[Cf. {\cite[Definition 3.1]{NaberVolortaEnergyIdentity}}]\label{def: annular regions}
        Let $n\geqslant3$, let $u:B_{10}\rightarrow M$ be stationary
        harmonic, and let $\delta>0$. Suppose that $\mathcal T$ is the
        graph of a $C^2$ map $\mathfrak t_{\mathcal T}$ over
        $L_{\mathcal A}\cap B_4$, where $L_{\mathcal A}$ is an
        $(n-2)$-plane. Let $\mathfrak r:\mathcal T\rightarrow[0,\infty)$
        be a $C^2$ function. We assume
        \begin{enumerate}
            \item[(a1)] $\mathfrak r_x+|\nabla\mathfrak r_x|+
                    \mathfrak r_x|\nabla^2\mathfrak r_x|\leqslant\delta$;
            \item[(a2)] $|\mathfrak t_{\mathcal T}|+
                    |D\mathfrak t_{\mathcal T}|+
                    \mathfrak r_{z+\mathfrak t_{\mathcal T}(z)}
                    |D^2\mathfrak t_{\mathcal T}|\leqslant\delta$;
            \item[(a3)] $\theta(x,s)-\theta(x,s/2)\leqslant\delta$
                    for $x\in\mathcal T$ and
                    $0<\mathfrak r_x\leqslant s\leqslant4$;
                    when $\mathfrak r_x=0$, this is required for every
                    $0<s\leqslant4$;
            \item[(a4)] $\theta(x,\mathfrak r_x)\geqslant\varepsilon_0$
                    for $x\in\mathcal T$.
        \end{enumerate}
        Then
        \[
            \mathcal A=B_2\setminus
                  \bigcup_{x\in\mathcal T}\overline{B_{\mathfrak r_x}(x)}
        \]
        is called a $\delta$-annular region. At $\mathfrak{r}_x=0$,
        we use $\overline{B_0(x)}=\{x\}$ and
        $\theta(x,0)=\lim_{s\downarrow0}\theta(x,s)$.
    \end{defn}

    The graph over $B_4$ and the pinching range up to $4$ provide fixed
    buffers for estimates on $B_2$. We use this convention throughout.
    A region in $B_{2s}(p)$ is annular if its image under
    $y\mapsto(y-p)/s$, together with the rescaled map and stopping
    function, has these properties. Constants in the definition may
    be changed by fixed factors by adjusting $\delta$.

    Write $x_z=z+\mathfrak t_{\mathcal T}(z)$ and define
    \[
        \pi^{\mathcal T}(y)=x_{\pi_{L_{\mathcal A}}y},\qquad
        \mathfrak r_y=\mathfrak r_{\pi^{\mathcal T}(y)}.
    \]
    This extends $\mathfrak r$ to a $2\delta$-Lipschitz function on
    $B_3$, constant in the $L_{\mathcal A}^\perp$ directions. The next
    lemma justifies the whole-ball form of the pinching condition.
    The neighboring graph centers are essential here: a dyadic
    annulus at one center alone does not control its innermost ball.

    \begin{lem}\label{lem: full ball pinching from annular pinching}
        Suppose $n\geqslant3$, $u:B_{10}\longrightarrow M$ is a stationary harmonic map,
        and $10^{2-n}\int_{B_{10}}|\nabla u|^2\leqslant\Lambda$.
        Let $\mathcal T$ be a graph over $L_{\mathcal A}\cap B_4$ with
        $\|D\mathfrak t_{\mathcal T}\|_\infty\leqslant\delta$, and suppose
        $0\leqslant\mathfrak r_x\leqslant\delta$ and
        $\operatorname{Lip}(z\mapsto\mathfrak r_{x_z})\leqslant2\delta$.
        Assume $0<\delta\leqslant1/32$ and
        \[
            \theta(x,R)-\theta(x,R/2)\leqslant\delta
            \qquad\bigl(x\in\mathcal T,\quad
                        \mathfrak r_x\leqslant R\leqslant4\bigr).
        \]
        Then, for $x\in\mathcal T\cap B_3$ and
        $\mathfrak r_x\leqslant r\leqslant4$, $r>0$,
        \begin{equation}\tag{a3'}\label{eq: equivalent condition for annular regions}
            r^{-n}\int_{B_r(x)}|\nabla_{y-x}u(y)|^2\dif y
            \leqslant C(n,\Lambda)\delta.
        \end{equation}
        Conversely, the same whole-ball bound with right side $\delta$
        implies $\theta(x,r)-\theta(x,r/2)\leqslant2^{n+1}\delta$.
    \end{lem}
    \begin{proof}
        Put $C_e=(10/7)^{n-2}\Lambda$. Since $x\in B_3$,
        monotonicity and $B_7(x)\subset B_{10}$ give
        $\theta(x,r)\leqslant C_e$ for $0<r\leqslant4$.
        We first assume $\mathfrak r_x\leqslant r\leqslant1/8$.
        Write $x=x_z$ and choose a unit vector $e\in L_{\mathcal A}$,
        which is possible because $n-2\geqslant1$. Set
        \[
            x_\pm=x_{z\pm4re},\qquad
            v=\frac{x_++x_-}{2}-x.
        \]
        The two base points lie in $B_{7/2}\subset B_4$. Orthogonality and
        the graph slope give
        \[
            4r\leqslant|x_\pm-x|\leqslant4r\sqrt{1+\delta^2},
            \qquad |v|\leqslant4\delta r.
        \]
        Hence
        \[
            B_r(x)\subset
            B_{11r/2}(x_\pm)\setminus B_{11r/4}(x_\pm).
        \]
        Moreover,
        $\mathfrak r_{x_\pm}\leqslant\mathfrak r_x+8\delta r
        \leqslant(1+8\delta)r<11r/2$, and $11r/2\leqslant11/16<4$.
        The assumed annular pinching and the monotonicity identity
        therefore imply
        \begin{align*}
            \int_{B_r(x)}|\nabla_{y-x_\pm}u|^2\dif y
            &\leqslant\frac12(11r/2)^n
             \bigl[\theta(x_\pm,11r/2)-\theta(x_\pm,11r/4)\bigr]\\
            &\leqslant\frac12(11r/2)^n\delta.
        \end{align*}
        Since
        \[
            \nabla_{y-x}u
            =\frac12\bigl(\nabla_{y-x_+}u+\nabla_{y-x_-}u\bigr)
                  +\nabla_vu,
        \]
        we obtain
        \begin{align*}
            r^{-n}\int_{B_r(x)}|\nabla_{y-x}u|^2\dif y
            &\leqslant(11/2)^n\delta+
                         32\delta^2r^{2-n}\int_{B_r(x)}|\nabla u|^2\dif y\\
            &\leqslant\bigl[(11/2)^n+32C_e\bigr]\delta.
        \end{align*}
        This proves the assertion at the small scales, including when
        $\mathfrak r_x=0$.

        For $1/8<r\leqslant4$, choose an integer $j_0$ so that
        $a=2^{-j_0}r\in(1/16,1/8]$. In particular
        $a>\delta\geqslant\mathfrak r_x$.
        Decompose $B_r(x)$ into $B_a(x)$ and the annuli
        $B_{2^{-j}r}(x)\setminus B_{2^{-j-1}r}(x)$,
        $0\leqslant j<j_0$. The small-scale estimate and monotonicity give
        \begin{align*}
            r^{-n}\int_{B_r(x)}|\nabla_{y-x}u|^2\dif y
            &\leqslant C\delta(a/r)^n+
                  \frac\delta2\sum_{j=0}^{j_0-1}2^{-jn}\\
            &\leqslant\left[C+\frac1{2(1-2^{-n})}\right]\delta.
        \end{align*}
        For the converse, use
        \[
            \theta(x,r)-\theta(x,r/2)
            =2\int_{B_r(x)\setminus B_{r/2}(x)}
                 |y-x|^{-n}|\nabla_{y-x}u|^2\dif y
            \leqslant2^{n+1}r^{-n}
                 \int_{B_r(x)}|\nabla_{y-x}u|^2\dif y.
        \]
    \end{proof}

    In the subsequent estimates we absorb the fixed factor
    $C(n,\Lambda)$ in \eqref{eq: equivalent condition for annular regions}
    into the pinching parameter. More precisely, apply the estimates
    with $\bar\delta=C(n,\Lambda)\delta$ and reduce the allowed upper
    bound for $\delta$ accordingly. A conclusion $C\bar\delta$ or
    $C\sqrt{\bar\delta}$ is respectively $C'\delta$ or $C'\sqrt\delta$;
    this does not change any quantitative exponent.

    \begin{defn}[{\cite[Definition 3.19]{NaberVolortaEnergyIdentity}}]\label{def: bubble regions}
        Fix $R\geqslant2$. Let $u:B_{10Rr}(p)\rightarrow M$ be a stationary harmonic map with \\$(10Rr)^{2-n}\int_{B_{10Rr}(p)}\vert\nabla u\vert^2\dif x\leqslant\Lambda$ and $\delta>0$. Given an $(n-2)$-subspace $L\subset\R^n$ and disjoint balls $B^2_{r_i}(x_i)\subset p+L^{\perp}$. Set
        $$\mathcal{B}=B_r(p)\setminus\bigcup_i\overline{ B_{r_i}(x_i+L)}.$$
        If there exists a harmonic map $b:p+L^{\perp}\rightarrow M$ and
        \begin{enumerate}
            \item[(b1)] $r^2\vert\pi_L\nabla u\vert^2\leqslant\delta$ on $\mathcal{B}$;
            \item[(b2)] $\vert b-u\vert^2+r^2\vert\nabla b-\nabla u\vert^2\leqslant\delta$ on $\mathcal{B}_R=B_{Rr}(p)\setminus\cup_i\overline{ B_{R^{-1}r_i}(x_i+L)};$
            \item[(b3)] $\int_{\mathcal{B}\cap L^{\perp}}\vert\nabla b\vert^2\geqslant\varepsilon_0(n,M)$ and $\int_{\mathcal{B}^c\cap L^{\perp}}\vert\nabla b\vert^2\leqslant\sqrt\delta$;
            \item[(b4)] $r_i\geqslant a_*r$ for $i$, where $a_*=a_*(n,M,\Lambda,\delta)>0$ is fixed in the construction.
        \end{enumerate}
        we say $\mathcal{B}$ is a $\delta$-bubble region for $u$.
    \end{defn}

    \begin{lem}[Hessian bound on bubble regions]
        \label{lem: Hessian bound on bubble regions}
        Let $n\geqslant3$ and let $\mathcal B\subset B_r(p)$ be a
        bubble region from Definition~\ref{def: bubble regions},
        with comparison map $b:p+L^\perp\rightarrow M$. Fix
        $R>1$ and $a_*>0$, and assume that $r_i\geqslant a_*r$. Suppose $B_{Rr}(p)$ lies in
        the domain of $u$, that the $C^1$ comparison in (b2)
        holds on
        \[
            \mathcal B_R=B_{Rr}(p)\setminus
                 \bigcup_i\overline{B_{r_i/R}(x_i+L)}
        \]
        and that
        \[
            r^{2-n}\int_{B_{Rr}(p)}|\nabla u|^2\dif X
                     \leqslant\Lambda_0.
        \]
        If $0<\delta\leqslant1$, then
        \begin{equation}\label{eq: Hessian bound on bubble region}
            \int_{\mathcal B}|\nabla^2u|\dif X
                 \leqslant C(n,M,\Lambda_0,R,a_*)r^{n-2}.
        \end{equation}
        In particular, the lower bound
        $a_*=a_*(n,M,\Lambda,\delta)>0$ supplied by the bubble
        construction gives the constant required in
        Theorem~\ref{thm: annulus bubble decomposition}.
    \end{lem}

    The existence and maximality results for annular and bubble regions
    are used below through their annulus/bubble decomposition. We refer to
    \cite[Section 3]{NaberVolortaEnergyIdentity} and
    \cite{NaberValtortaYangMills} for that construction; see also
    \cite{li2025energy} for an analogous construction for the
    Ginzburg--Landau approximation. We state the precise form needed here
    in Theorem~\ref{thm: annulus bubble decomposition}.

    \subsection{Local best planes}

    We first record two consequences of the annular hypotheses. They
    also give the local regularity estimates used below. Throughout the
    annular argument we assume $n\geqslant3$.

    \begin{lem}\label{lem: elementary annular estimates}
        Suppose that $\delta\leqslant\delta(n,M,\Lambda)$. For
        $x\in\mathcal T\cap B_{11/4}$ and $0<t\leqslant7/2$,
        \begin{equation}\label{eq: fixed plane tangential estimate}
            t^{2-n}\int_{B_t(x)}|\pi_{L_{\mathcal A}}\nabla u|^2\dif y
            \leqslant C\left(1+\frac{\mathfrak r_x}{t}\right)^n\delta.
        \end{equation}
        For $0<t\leqslant7/3$ we also have
        \begin{equation}\label{eq: transverse coordinate moment}
            t^{-n}\int_{B_t(x)}|\pi_{L_{\mathcal A}}^\perp(y-x)|^2
                         |\nabla u(y)|^2\dif y
            \leqslant C\left(1+\frac{\mathfrak r_x}{t}\right)^n\delta.
        \end{equation}
        In particular, if $y\in B_{5/2}$ and
        $0<h=|y-\pi^{\mathcal T}(y)|\leqslant9/4$ with $h\geqslant\mathfrak r_y/2$, then $u$ is
        smooth near $y$ and
        \begin{equation}\label{eq: annular pointwise regularity}
            h^2|\nabla u(y)|^2+h^4|\nabla^2u(y)|^2\leqslant C\delta.
        \end{equation}
        More generally, replacing $1/2$ by any fixed positive constant
        changes only $C$ and the required upper bound for $\delta$.
    \end{lem}
    \begin{proof}
        Let $x=z+\mathfrak t_{\mathcal T}(z)$ and choose an orthonormal
        basis $e_1,\ldots,e_{n-2}$ of $L_{\mathcal A}$. Put
        $h_0=\min\{t,1/16\}$ and
        \[
            x_i=z+h_0e_i+\mathfrak t_{\mathcal T}(z+h_0e_i),\qquad
            v_i=(x_i-x)/h_0.
        \]
        The graph bound gives $|v_i-e_i|\leqslant\delta$ and
        $\mathfrak r_{x_i}\leqslant\mathfrak r_x+2\delta h_0$.
        Apply \eqref{eq: equivalent condition for annular regions} at
        $x$ and $x_i$ on balls containing $B_t(x)$, with radii at most
        $t+2h_0+2\mathfrak r_x$. These radii are at most $4$. Since
        \[
            h_0\nabla_{v_i}u=\nabla_{y-x}u-\nabla_{y-x_i}u,
        \]
        we obtain
        \[
            t^{2-n}\int_{B_t(x)}|\nabla_{v_i}u|^2\dif y
            \leqslant C\delta\frac{t^2}{h_0^2}
                    \left(1+\frac{\mathfrak r_x}{t}\right)^n
            \leqslant C\delta
                    \left(1+\frac{\mathfrak r_x}{t}\right)^n.
        \]
        Monotonicity and the total energy bound give
        $t^{2-n}\int_{B_t(x)}\vert \nabla u\vert^2\leqslant C\Lambda$. Replacing $v_i$ by
        $e_i$ therefore costs at most $C\Lambda\delta^2$, proving
        \eqref{eq: fixed plane tangential estimate}.

        Write $Y=y-x$ and $P=\pi_{L_{\mathcal A}}^\perp$. Choose a smooth
        nonincreasing function $\eta$, supported in $[0,9/4)$, with
        $-\eta'\geqslant1$ on $[0,1]$ and $|\eta|+|\eta'|\leqslant C$.
        Stationarity with $\xi(y)=\eta(|Y|^2/t^2)PY$ gives
        \[
            \int(-\eta')|PY|^2\vert\nabla u\vert^2
            =t^2\int\eta|\pi_{L_{\mathcal A}}\nabla u|^2
               -2\int\eta'\langle\nabla_Yu,\nabla_{PY}u\rangle.
        \]
        Young's inequality bounds the last term by
        \[
            \frac12\int(-\eta')|PY|^2\vert\nabla u\vert^2+
                         C\int_{B_{3t/2}(x)}|\nabla_Yu|^2.
        \]
        Use \eqref{eq: fixed plane tangential estimate} on $B_{3t/2}(x)$
        and \eqref{eq: equivalent condition for annular regions} at
        radius $\max\{3t/2,\mathfrak r_x\}$ to obtain
        \eqref{eq: transverse coordinate moment}.

        Finally set $x=\pi^{\mathcal T}(y)$. On a sufficiently small
        fixed-fraction ball $B_{ch}(y)$, the normal coordinate relative
        to $x+L_{\mathcal A}$ has length at least $h/2$. For $h\leqslant1/4$,
        \[
            (ch)^{2-n}\int_{B_{ch}(y)}\vert\nabla u\vert^2
            \leqslant Ch^{-n}\int_{B_{2h}(x)}|P(y'-x)|^2\vert\nabla u(y')\vert^2\dif y'
            \leqslant C\delta.
        \]
        If $1/4<h\leqslant9/4$, use \eqref{eq: transverse coordinate moment}
        at radius $7/3$ instead; the ball $B_{ch}(y)$ is contained in
        $B_{7/3}(x)$ when $c$ is sufficiently small, and $h$ is bounded below.
        Theorem~\ref{thm: epsilon regularity}
        now proves \eqref{eq: annular pointwise regularity}.
    \end{proof}

    The fixed plane $L_{\mathcal A}$ gives a useful a priori bound, but
    the argument requires a plane chosen separately on each ball. For
    every $B_s(x)\Subset B_{10}$ define
    \[
        \theta_L(x,s)=\min_{\dim L=n-2}\theta(x,s;L),
    \]
    and choose a minimizing plane $L_{x,s}$. The minimum exists by
    compactness of the Grassmannian. No uniqueness is needed on balls
    below the with raidus less than $\mathfrak{r}_x$; on the balls used in the argument it
    follows from the next theorem. We use the Hilbert--Schmidt norm for
    differences of orthogonal projections.

    \begin{thm}\label{thm: local best planes}
        Let $\mathcal A$ be a $\delta$-annular region, with
        $\delta\leqslant\delta(n,M,\Lambda)$. Suppose
        \[
            x\in B_2,\qquad 0<r\leqslant2,\qquad
            \dist(x,\mathcal T)\leqslant r/4,\qquad
            \mathfrak r_x\leqslant2r.
        \]
        Then $L_{x,r}$ is unique. With $\pi_{x,r}=\pi_{L_{x,r}}$, for
        every $(n-2)$-plane $L$ we have
        \begin{equation}\label{eq: best plane quadratic gap}
            c\|\pi_{x,r}-\pi_L\|^2
            \leqslant\theta(x,r;L)-\theta_L(x,r)
            \leqslant C\|\pi_{x,r}-\pi_L\|^2.
        \end{equation}
        In particular, $\pi_{x,r}$ depends continuously on $(x,r)$ in
        this range and
        \begin{equation}\label{eq: best plane angle bound}
            \theta_L(x,r)+\|\pi_{x,r}-\pi_{L_{\mathcal A}}\|^2
            \leqslant C\delta.
        \end{equation}
        If $r\leqslant R\leqslant2$, then
        \begin{align}
            \|\pi_{x,r}-\pi_{x,R}\|^2
            &\leqslant C(R/r)^{n-2}\theta_L(x,R),\label{eq: comparison of best planes}\\
            R^{2-n}\int_{B_R(x)}|\pi_{x,r}\nabla u|^2\dif y
            &\leqslant C(R/r)^{n-2}\theta_L(x,R).
            \label{eq: larger ball fixed plane estimate}
        \end{align}
        The constants depend only on $n,M,\Lambda$.
    \end{thm}
    \begin{proof}
        Consider the nonnegative quadratic form
        \[
            Q(x,r)[v,w]=r^{2-n}\int_{B_r(x)}
                           \langle\nabla_vu,\nabla_wu\rangle\dif y,
        \]
        and write its eigenvalues in decreasing order as
        $\lambda_1\geqslant\cdots\geqslant\lambda_n$. The energy bound
        gives $\lambda_1\leqslant C\Lambda$. Set
        $\bar x=\pi^{\mathcal T}(x)$ and $a=r/4$. The graph bound implies
        $|x-\bar x|\leqslant(1+C\delta)r/4$; in particular,
        $B_{2a}(\bar x)\subset B_r(x)$. Also
        $\mathfrak r_{\bar x}=\mathfrak r_x\leqslant8a$. Noncollapse
        and monotonicity, followed by
        \eqref{eq: equivalent condition for annular regions}, give
        \begin{equation}\label{eq: noncollapse on interior comparison ball}
            \theta(\bar x,a)\geqslant\varepsilon_0-C\delta.
        \end{equation}
        To see this when $a<\mathfrak r_{\bar x}$, apply monotonicity
        between these two radii and use
        \[
            2a^{-n}\int_{B_{\mathfrak r_{\bar x}}(\bar x)}
                      |\nabla_{y-\bar x}u|^2\dif y\leqslant C\delta.
        \]

        We need noncollapse in both normal directions. Let
        $\nu\in L_{\mathcal A}^\perp$ be a unit vector and choose a radial
        cutoff $\eta_a$, equal to one on $B_a(\bar x)$ and supported in
        $B_{2a}(\bar x)$. Test stationarity with
        $\xi(y)=\eta_a(y)\langle y-\bar x,\nu\rangle\nu$. This yields
        \begin{align*}
            2\int\eta_a|\nabla_\nu u|^2
            ={}&\int\eta_a e+
                \int\langle y-\bar x,\nu\rangle\partial_\nu\eta_a\,e\\
             &-2\int\langle y-\bar x,\nu\rangle
                     \langle\nabla_\nu u,\nabla_{\nabla\eta_a}u\rangle.
        \end{align*}
        The last two terms have absolute value at most $C\delta a^{n-2}$.
        Indeed, the first is bounded by the transverse moment on
        $B_{2a}(\bar x)$, divided by $a^2$; for the second use
        Cauchy--Schwarz with that moment and the full-ball radial
        estimate. Here $\mathfrak r_{\bar x}/a\leqslant8$, so all
        constants are fixed. Together with
        \eqref{eq: noncollapse on interior comparison ball}, this gives
        \[
            Q(x,r)[\nu,\nu]\geqslant
            (a/r)^{n-2}(\varepsilon_0/2-C\delta)\geqslant c>0.
        \]
        Since this holds for every unit vector in the two-dimensional
        space $L_{\mathcal A}^\perp$, the min--max principle gives
        $\lambda_2\geqslant c$. On the other hand,
        \eqref{eq: fixed plane tangential estimate}, applied at $\bar x$
        on a ball containing $B_r(x)$, gives
        \[
            \sum_{i=3}^n\lambda_i
            \leqslant\theta(x,r;L_{\mathcal A})\leqslant C\delta.
        \]
        Thus $\lambda_2-\lambda_3\geqslant c/2$ when $\delta$ is small.

        Let $v_i$ be an orthonormal eigenbasis and let $L_{x,r}$ be the
        span of $v_3,\ldots,v_n$. For any other $(n-2)$-plane $L$,
        \[
            A:=\sum_{i=1}^2|\pi_Lv_i|^2
              =\sum_{i=3}^n(1-|\pi_Lv_i|^2)
              =\tfrac12\|\pi_L-\pi_{x,r}\|^2.
        \]
        Consequently,
        \[
            (\lambda_2-\lambda_3)A
            \leqslant\operatorname{tr}_LQ-\sum_{i=3}^n\lambda_i
            \leqslant\lambda_1A.
        \]
        This proves uniqueness and \eqref{eq: best plane quadratic gap}.
        Taking $L=L_{\mathcal A}$ proves \eqref{eq: best plane angle bound}.
        The matrix $Q(x,r)$ is continuous by dominated convergence;
        the spectral gap therefore gives continuity of its minimizing
        projection.

        Finally, test the minimum on $B_r(x)$ with $L_{x,R}$. Inclusion
        of the two balls and \eqref{eq: best plane quadratic gap} imply
        \[
            \|\pi_{x,r}-\pi_{x,R}\|^2
            \leqslant C\theta(x,r;L_{x,R})
            \leqslant C(R/r)^{n-2}\theta_L(x,R).
        \]
        On $B_R(x)$ use
        $|\pi_{x,r}\nabla u|^2\leqslant
        2|\pi_{x,R}\nabla u|^2+
        2\|\pi_{x,r}-\pi_{x,R}\|^2|\nabla u|^2$ and the energy bound.
        This proves \eqref{eq: larger ball fixed plane estimate}.
    \end{proof}

    \section{Control of Hessian and energy decomposition in annular regions}\label{s: energy decomposition in annular regions}
    After having annular regions in mind, there are two pieces of the proof of Theorem \ref{thm: main theorem}. We first write the ball as the union of annular regions and bubble regions and a zero measure singular set, and control the Hessian on each pieces. 
    \subsection{Annulus/bubble decomposition}

    We use the iterated form of the annulus/bubble decomposition.
    Besides annular and bubble regions, the decomposition retains the
    balls on which small-energy regularity applies. These regular
    balls are needed even when the original map has small energy.

    \begin{thm}[Annulus/bubble decomposition; cf. {\cite{NaberValtortaYangMills,NaberVolortaEnergyIdentity}}]
        \label{thm: annulus bubble decomposition}
        Let $n\geqslant3$ and let $u:B_{10}\rightarrow M$ be stationary
        harmonic with $10^{2-n}\int_{B_{10}}|\nabla u|^2\leqslant\Lambda$.
        For fixed $0<\delta\leqslant\delta(n,M,\Lambda)$, there are
        annular regions $\mathcal A_a\subset B_{2r_a}(x_a)$, bubble
        regions $\mathcal B_b\subset B_{r_b}(x_b)$, regular balls
        $B_{r_c}(x_c)$, and a set $\mathcal S$ such that
        \[
            B_1\subset
            \bigcup_a\mathcal A_a
            \cup\bigcup_b\mathcal B_b
            \cup\bigcup_c B_{r_c}(x_c)\cup\mathcal S,
            \qquad \Hau^{n-2}(\mathcal S)=0,
        \]
        and
        \[
            \sum_a r_a^{n-2}+\sum_b r_b^{n-2}+\sum_c r_c^{n-2}
            \leqslant C(n,M,\Lambda,\delta).
        \]
        The bubble regions and regular balls satisfy
        \[
            \int_{\mathcal B_b}|\nabla^2u|\dif y
               \leqslant C(n,M,\Lambda,\delta)r_b^{n-2},\qquad
            r_c^2\sup_{B_{r_c}(x_c)}|\nabla^2u|
               \leqslant C(n,M).
        \]
        The singular set of $u$ in $B_1$ is contained in $\mathcal S$.
    \end{thm}

We refer reader to \cite{NaberValtortaYangMills} for a proof of this decomoposition.

    \begin{thm}\label{thm: small integration of hessian in annular regions}
        Let $n\geqslant3$ and let $u:B_{10}\rightarrow M$ be a stationary
        harmonic map with $10^{2-n}\int_{B_{10}}|\nabla u|^2\leqslant\Lambda$.
        Suppose $\mathcal A=B_2\setminus
        \bigcup_{x\in\mathcal T}\overline{B_{\mathfrak r_x}(x)}$ is a
        $\delta$-annular region. If $\delta\leqslant\delta(n,M,\Lambda)$,
        then
        \[
            \int_{\mathcal A\cap B_1}|\nabla^2u|\dif y
                  \leqslant C(n,M,\Lambda)\sqrt\delta.
        \]
    \end{thm}

    \begin{proof}[Proof of Theorem~\ref{thm: main theorem}, assuming
        Theorem~\ref{thm: small integration of hessian in annular regions}]
        First let $n\geqslant3$ and fix $\delta$ so that both preceding
        theorems apply. Rescale the annular estimate Theorem \ref{thm: small integration of hessian in annular regions} gives
        \begin{equation}\label{eq: Hessian bound off the singular set}
            \int_{B_1\setminus\mathcal S}|\nabla^2u|\dif y
            \leqslant C\left(\sum_a r_a^{n-2}+
                        \sum_b r_b^{n-2}+\sum_c r_c^{n-2}\right)
            \leqslant C.
        \end{equation}
        For the removability argument, replace $\mathcal S$ by the
        actual singular set of $u$. This set is relatively closed and
        is contained in the residual set above. The discarded regular
        points have zero Lebesgue measure, so
        \eqref{eq: Hessian bound off the singular set} is unchanged.
        We must also identify this integrable Hessian with the
        distributional Hessian across $\mathcal S$.

        Fix a compact set $K\Subset B_1$ and $\eta>0$. Cover
        $\mathcal S\cap K$ by balls $B_{r_i}(x_i)$ with
        $r_i<\eta$ and $\sum_i r_i^{n-2}<\eta$. Compactness gives a
        finite subcover. There is a cutoff
        $0\leqslant\chi_\eta\leqslant1$, vanishing near this set and
        equal to one outside $\bigcup_iB_{2r_i}(x_i)$, such that
        \[
            |\nabla\chi_\eta|
              \leqslant C\sum_i r_i^{-1}\mathbf1_{B_{2r_i}(x_i)}.
        \]
        Monotonicity gives
        $\int_{B_{2r_i}(x_i)}|\nabla u|^2\leqslant C\Lambda r_i^{n-2}$.
        Hence Cauchy--Schwarz on each ball yields
        \begin{equation}\label{eq: cutoff error at singular set}
            \int|\nabla\chi_\eta||\nabla u|
            \leqslant C\sqrt\Lambda\sum_i r_i^{n-2}
            \leqslant C\sqrt\Lambda\,\eta.
        \end{equation}
        Let $H_{ij}$ be the classical Hessian on the regular set,
        extended by zero on $\mathcal S$. For a test function
        $\varphi\in C_c^\infty(\operatorname{int}K)$, integration by parts away from
        $\mathcal S$ gives
        \[
            \int\chi_\eta\partial_i u\,\partial_j\varphi
            =-\int\chi_\eta H_{ij}\varphi
             -\int(\partial_j\chi_\eta)\partial_i u\,\varphi.
        \]
        Choose a sequence $\eta\downarrow0$ for which
        $\chi_\eta\rightarrow1$ almost everywhere. Such a sequence
        exists because the volumes of the exceptional sets tend to
        zero. The first two integrals converge by dominated
        convergence, using $\nabla u\in L^2$ and
        \eqref{eq: Hessian bound off the singular set}; the last tends
        to zero by \eqref{eq: cutoff error at singular set}. Thus
        $\partial_j\partial_i u=H_{ij}$ in distributions. This proves
        the required $W^{2,1}$ estimate for $n\geqslant3$. The case $n=2$ is known to 
    \end{proof}

    \subsection{Weighted energy decomposition in annular regions}
    We control the $L^1$ norm of the Hessian via the integration of weighted energies. We first set partial energies according to our local best planes $L_{x,r}$: define
    $$\theta_L(x,r)=\theta(x,r;L_{x,r}),\theta_{\alpha}(x,r)=\theta(x,r;\alpha_{x,r}^{\perp}),\theta_n(x,r)=\theta(x,r;n_{x,r}^{\perp}),$$
    where respectively $\alpha_{x,r}^{\perp}$ and $n_{x,r}^{\perp}$ denote the angular and radial direction in 2-dimensional plane $L_{x,r}^{\perp}$. Then, we integrate these partial energies along the annular regions.
    \begin{defn}
        Let $u: B_{10}\rightarrow M$ be a stationary harmonic map with $(10)^{2-n}\int_{B_{10}}\vert\nabla u\vert^2\dif x\leqslant\Lambda$ and $\mathcal{A}=B_2\setminus\overline{B_{\mathfrak{r}_x}(\mathcal{T})}$ be a $\delta$-annular region for $u$. For any $\beta>0$, set $\psi_{\mathcal{T}}(x,r)$ be the characteristic function of $\lbrace x\in\mathcal{T}\cap B_{3/2}:\mathfrak{r}_x\leqslant r/2\rbrace$, and
        $$\theta_{L}^{\beta}(\mathcal{T},r)=\int_{\mathcal{T}}\frac{\psi_{\mathcal{T}}(x,r)}{r^{\beta}+(\mathfrak{r}_x/r)^{\beta}}\theta_{L}(x,r)\dif\Hau^{n-2}(x)=\int_{\mathcal{T}}\frac{\psi_{\mathcal{T}}(x,r)}{r^{\beta}+(\mathfrak{r}_x/r)^{\beta}}\dif\Hau^{n-2}(x)\int_{B_r(x)} r^{2-n}\vert\pi_{x,r}\nabla u(y)\vert^2\dif y,$$
        \begin{align*}
            \theta_{\alpha}^{\beta}(\mathcal{T},r)&=\int_{\mathcal{T}}\frac{\psi_{\mathcal{T}}(x,r)}{r^{\beta}+(\mathfrak{r}_x/r)^{\beta}}\theta_{\alpha}(x,r)\dif\Hau^{n-2}(x)\\&=\int_{\mathcal{T}}\frac{\psi_{\mathcal{T}}(x,r)}{r^{\beta}+(\mathfrak{r}_x/r)^{\beta}}\dif\Hau^{n-2}(x)\int_{B_r(x)\setminus B_{r/2}(x+L_{x,r})}r^{-n} \vert\pi_{x,r}^{\perp}(y-x)\vert^2\vert\nabla_{\alpha_{x,r}^{\perp}} u(y)\vert^2\dif y,
        \end{align*}
        \begin{align*}
            \theta_{n}^{\beta}(\mathcal{T},r)&=\int_{\mathcal{T}}\frac{\psi_{\mathcal{T}}(x,r)}{r^{\beta}+(\mathfrak{r}_x/r)^{\beta}}\theta_{n}(x,r)\dif\Hau^{n-2}(x)\\&=\int_{\mathcal{T}}\frac{\psi_{\mathcal{T}}(x,r)}{r^{\beta}+(\mathfrak{r}_x/r)^{\beta}}\dif\Hau^{n-2}(x)\int_{B_r(x)\setminus B_{r/2}(x+L_{x,r})}r^{-n}\vert\pi_{x,r}^{\perp}(y-x)\vert^2\vert\nabla_{n_{x,r}^{\perp}} u(y)\vert^2\dif y.
        \end{align*}
    \end{defn}
    \begin{lem}\label{lem: weighted energy decomposition in annular regions}
        Suppose $n\geqslant3$. Under the annular hypotheses, with the derived
        whole-ball pinching estimate
        \eqref{eq: equivalent condition for annular regions}, assume
        $\delta\leqslant\delta(n,M,\Lambda)$. Keep the characteristic function
        $\psi_{\mathcal T}(x,r)=\mathbf 1_{\{x\in\mathcal T\cap B_{3/2},\,
        \mathfrak r_x\leqslant r/2\}}$. For every $0<\beta\leqslant1$,
        \begin{align*}
            \int_{\mathcal A\cap B_1}|\nabla^2u|\dif y
            &\leqslant C\sqrt\delta+
            C\beta^{-1/2}\left[\int_0^2
            \bigl(\theta_L^\beta(\mathcal T,r)+
            \theta_\alpha^\beta(\mathcal T,r)+
            \theta_n^\beta(\mathcal T,r)\bigr)\frac{\dif r}{r}
            \right]^{1/2}.
        \end{align*}
        Here $C=C(n,M,\Lambda)$ is independent of the minimum of
        $\mathfrak r$, which is allowed to be zero.
    \end{lem}
    \begin{proof}
        Write $x_y=\pi^{\mathcal T}(y)$ and
        $h(y)=|y-x_y|$. If $y\in\mathcal A\cap B_1$, then
        $h(y)>\mathfrak r_{x_y}$ and $h(y)\leqslant1+\delta$.
        We first record the fixed-fraction regularity estimate
        \begin{equation}\label{eq: local Hessian bound away from stopping tube}
            h(y)^2|\nabla^2u(y)|\leqslant C\sqrt\delta.
        \end{equation}
        Indeed, $y\in B_1$, $h(y)\leqslant1+\delta<5/4$, and
        $h(y)>\mathfrak r_{x_y}$. Thus
        \eqref{eq: annular pointwise regularity} applies and gives the
        stated bound.

        We separate the region
        $\{y\in\mathcal A\cap B_1:h(y)<4\mathfrak r_{x_y}\}$.
        In the original coordinates $y=z+w$, with
        $z\in L_{\mathcal A}$ and $w\in L_{\mathcal A}^\perp$, Fubini and
        \eqref{eq: local Hessian bound away from stopping tube} give
        \begin{align*}
            \int_{\substack{y\in\mathcal A\cap B_1\\
                    h(y)<4\mathfrak r_{x_y}}}|\nabla^2u|\dif y
            &\leqslant C\sqrt\delta
            \int_{L_{\mathcal A}\cap B_1}\dif\Hau^{n-2}(z)
            \int_{\mathfrak r_{x_z}}^{4\mathfrak r_{x_z}}
                    \frac{\dif h}{h}
            \leqslant C\sqrt\delta.
        \end{align*}
        A fiber with $\mathfrak r_{x_z}=0$ contributes nothing to this
        inequality. The angular factor $2\pi$ is included in $C$.

        Now let $y\in\mathcal A\cap B_1$ satisfy
        $h=h(y)\geqslant4\mathfrak r_{x_y}$. Consider the pairs $(x,r)$ with
        \[
            \frac{4h}{3}<r<\frac{3h}{2},\qquad
            x\in\mathcal T,\qquad
            |\pi_{L_{\mathcal A}}(x-y)|<\frac h{32}.
        \]
        The graph and stopping-function Lipschitz bounds imply
        $x\in B_{3/2}$, $0<r<2$, and
        \[
            \mathfrak r_x\leqslant\mathfrak r_{x_y}+C\delta h
            \leqslant h/4+C\delta h\leqslant r/2.
        \]
        Thus $\psi_{\mathcal T}(x,r)=1$. The graph slope and the plane
        angle bound $\|\pi_{x,r}-\pi_{L_{\mathcal A}}\|\leqslant C\sqrt\delta$
        also show, after decreasing $\delta$, that
        \[
            B_{r/100}(y)\subset
            B_r(x)\setminus B_{r/2}(x+L_{x,r}).
        \]
        On this ball the two transverse directions are orthogonal and
        $|\pi_{x,r}^\perp(y'-x)|\geqslant r/2$. Consequently,
        \begin{align*}
            r^{2-n}\int_{B_{r/100}(y)}|\nabla u|^2
            &\leqslant\theta_L(x,r)
            +4\theta_\alpha(x,r)+4\theta_n(x,r).
        \end{align*}
        The fixed-fraction regularity estimate applies on
        $B_{r/100}(y)$. Its quantitative derivative bound therefore gives
        \[
            r^2|\nabla^2u(y)|\leqslant
            C\sqrt{\theta_L(x,r)+\theta_\alpha(x,r)+\theta_n(x,r)}.
        \]
        The set of centers in the preceding pairs has surface measure
        comparable to $h^{n-2}$, while
        $\int_{4h/3}^{3h/2}\dif r/r=\log(9/8)$. Hence
        \begin{align*}
            |\nabla^2u(y)|
            &\leqslant C\int_{4h/3}^{3h/2}\frac{\dif r}{r}
            \int_{\substack{x\in\mathcal T\\
               |\pi_{L_{\mathcal A}}(x-y)|<h/32}}
            r^{-n}\sqrt{\theta_L(x,r)+\theta_\alpha(x,r)+\theta_n(x,r)}
            \dif\Hau^{n-2}(x).
        \end{align*}
        For fixed $(x,r)$, the points $y$ occurring in this integral lie
        in $B_r(x)$, a set of volume at most $\omega_nr^n$.
        Tonelli thus proves
        \begin{equation}\label{eq: control of Hessian through squares}
            \int_{\mathcal A\cap B_1}|\nabla^2u|\dif y
            \leqslant C\sqrt\delta+
            C\int_0^2\frac{\dif r}{r}\int_{\mathcal T}
            \psi_{\mathcal T}(x,r)
            \sqrt{\theta_L(x,r)+\theta_\alpha(x,r)+\theta_n(x,r)}
            \dif\Hau^{n-2}(x).
        \end{equation}

        Cauchy--Schwarz, with measure
        $\psi_{\mathcal T}(x,r)\dif\Hau^{n-2}(x)\dif r/r$, bounds the last
        integral by
        \begin{align*}
            &\left[\int_0^2
               (\theta_L^\beta+\theta_\alpha^\beta+\theta_n^\beta)
                         (\mathcal T,r)\frac{\dif r}{r}\right]^{1/2}\\
            &\qquad\cdot
            \left[\int_{\mathcal T\cap B_{3/2}}\dif\Hau^{n-2}(x)
               \int_{2\mathfrak r_x}^{2}
               \bigl(r^\beta+(\mathfrak r_x/r)^\beta\bigr)
                                      \frac{\dif r}{r}\right]^{1/2}.
        \end{align*}
        Empty intervals contribute zero. For $a>0$,
        \[
            \int_{2a}^{2}\bigl(r^\beta+(a/r)^\beta\bigr)\frac{\dif r}{r}
            \leqslant\frac{2^\beta+2^{-\beta}}\beta
            \leqslant\frac3\beta;
        \]
        for $a=0$ the integral is $2^\beta/\beta$. The graph area bound
        now proves the assertion.
    \end{proof}

    Given Lemma \ref{lem: weighted energy decomposition in annular regions}, our goal is to derive the Dini type estimates for the weighted energies $\theta_L^{\beta}(\mathcal{T},r),\theta_{\alpha}^{\beta}(\mathcal{T},r)$ and $\theta_{n}^{\beta}(\mathcal{T},r)$.

\section{Selection of good centers and estimate for L-energies}\label{s: selection of good centers}
    In view of Lemma~\ref{lem: weighted energy decomposition in annular regions},
    we seek a power decay estimate for the $L$-energy:
    $$\int_{\lbrace x\in\mathcal T\cap B_2:\mathfrak r_x\leqslant r^2\rbrace}
          \theta_L(x,r)\dif\Hau^{n-2}(x)\leqslant C\delta r^\gamma.$$
    We first prove an alternative: either this estimate already holds,
    or one can select a ball and many original centers on which the energy
    has controlled growth and is nearly constant when tested against smooth
    functions. The free accuracy $\epsilon'$ below is distinct from the
    fixed dimensional growth exponent $\epsilon$.

\begin{thm}\label{thm: alternative choice of balls}
    Let $u:B_{10}\rightarrow M$ be a stationary harmonic map with
    $10^{2-n}\int_{B_{10}}\vert\nabla u\vert^2\dif y\leqslant\Lambda$, and let
    $\mathcal{A}=B_2\setminus\overline{B_{\mathfrak r_x}(\mathcal T)}$ be a
    $\delta$-annular region. Set
    $$G(r)=\int_{\lbrace x\in\mathcal T\cap B_2:\mathfrak r_x\leqslant r^2\rbrace}
    \theta_L(x,r)\dif\Hau^{n-2}(x),\qquad
    \epsilon=\frac{1}{1000(n-1)}.$$
    For each $K\geqslant2$ and $0<\epsilon'\leqslant1$, there exist
    $\delta_0,r_0,\gamma>0$, depending on $n,M,\Lambda,K,\epsilon'$, such that
    if $\delta\leqslant\delta_0$ and $0<r\leqslant r_0$, either
    $$G(r)\leqslant C(n,M,\Lambda)\delta r^\gamma,$$
    or there exist a ball $B_*=B_{s_*}(z_*)$ of the tree in
    Definition~\ref{defn: definition of tree}, a set of admissible retained
    centers $\mathcal G\subset\mathcal T\cap B_*$, and $x^0\in\mathcal G$
    with the following properties. Write
    $$b=\frac{\theta_L(z_*,s_*)}{\omega_{n-2}}>0,\qquad
    \Vert\varphi\Vert_{C^1_{s_*}}
    =\Vert\varphi\Vert_{L^\infty}+s_*\Vert\nabla\varphi\Vert_{L^\infty},$$
    where $\omega_{n-2}$ is the volume of the unit ball in $\R^{n-2}$.
    \begin{enumerate}
        \item The selected radius and energy satisfy
        $$r^{1/4}\leqslant s_*\leqslant r^{1/6},\qquad
        c(n)G(r)r^{2\epsilon}\leqslant b\leqslant C(n,M,\Lambda)\delta.$$
        The retained measure $\mathbf M$ of Definition~\ref{defn: definition of mass}
        satisfies $G(r)/2\leqslant\mathbf M(B_2)\leqslant G(r)$ and
        $\mathbf M(B_*)>0$.
        \item For $x\in\mathcal G$, $s\in[s_*r^{1/12},s_*r^{-1/12}]$, and
        $\lambda\geqslant1$ such that $r\leqslant r(n,\lambda)$,
        \begin{equation}\label{eq: selected ball growth in theorem}
            s^{2-n}\int_{B_{\lambda s}(x)}\vert\pi_{z_*,s_*}\nabla u\vert^2\dif y
            \leqslant C(n,M,\Lambda,\lambda)b
            \max\left\lbrace(s/s_*)^{1/8},(s_*/s)^{1/8}\right\rbrace.
        \end{equation}
        These growth constants do not depend on $K$ or $\epsilon'$.
        \item For every $\varphi\in C_c^1(B_{Ks_*}(x^0))$,
        \begin{equation}\label{eq: selected ball physical tests}
        \begin{aligned}
            &\left\vert\frac{1}{bs_*^{n-2}}\int\varphi\vert\pi_{z_*,s_*}\nabla u\vert^2\dif y
            -\frac{1}{s_*^{n-2}}\int_{x^0+L_{z_*,s_*}}\varphi\dif\Hau^{n-2}\right\vert\\
            &\quad+\max_{\substack{e\in L_{z_*,s_*},\ e'\in L_{z_*,s_*}^{\perp}\\
                         \vert e\vert=\vert e'\vert=1}}
            \left\vert\frac{1}{\sqrt b\,s_*^{n-2}}
            \int\varphi\langle\nabla_eu,\nabla_{e'}u\rangle\dif y\right\vert
            \leqslant\epsilon'\Vert\varphi\Vert_{C^1_{s_*}}.
        \end{aligned}
        \end{equation}
        \item Define the measure on the linear plane $L_{z_*,s_*}$ by
        $$\mu=\frac{\operatorname{vol}_{\mathcal T}(B_*\cap\mathcal T)}{\mathbf M(B_*)}
                  (\pi_{z_*,s_*})_\#\mathbf M.$$
        For every $\phi\in C_c^1(B_{Ks_*}(\pi_{z_*,s_*}x^0)\cap L_{z_*,s_*})$,
        \begin{equation}\label{eq: selected ball center tests}
            \frac{1}{s_*^{n-2}}
            \left\vert\int\phi\dif\mu-\int_{L_{z_*,s_*}}\phi\dif\Hau^{n-2}\right\vert
            \leqslant\epsilon'\Vert\phi\Vert_{C^1_{s_*}}.
        \end{equation}
        \item The squared distance moment satisfies
        \begin{equation}\label{eq: selected ball distance moment}
            \frac{1}{bs_*^n}\int_{B_{Ks_*}(x^0)}
            \dist(y,\mathcal T)^2\vert\pi_{z_*,s_*}\nabla u(y)\vert^2\dif y
            \leqslant\epsilon'.
        \end{equation}
        Moreover,
        $$\mathcal G\subset B_{s_*/2}(x^0),\qquad
        \mu(\pi_{z_*,s_*}\mathcal G)\geqslant
        \frac{\omega_{n-2}}{4\cdot8^{n-2}}s_*^{n-2},\qquad
        \mathfrak r_x\leqslant r^2\quad(x\in\mathcal G).$$
    \end{enumerate}
\end{thm}
\begin{proof}
    We use the results proved in the following subsections. Choose the
    parameters $J_-,J_+,\eta,\delta_0,r_0$ as in
    Lemma~\ref{lem: tests on the selected ball}, with the given $K,\epsilon'$.
    Let $\gamma_0$ be the packing exponent of
    Proposition~\ref{prop: packing estimate}, let
    $\gamma'=\gamma'(n,J_-,J_+,\eta)$ be the exponent in
    Proposition~\ref{prop: choice of admissible centers}, and put
    $$\gamma=\min\lbrace\gamma_0/4,\gamma'\rbrace.$$
    Lemma~\ref{lem: smallness of integral or comparison with total mass}
    gives the first alternative, or $G(r)/2\leqslant\mathbf M(B_2)\leqslant G(r)$.
    In the latter case, if $\mathbf M(B_2)<C_2\delta r^{\gamma'}$, then
    $G(r)\leqslant2C_2\delta r^{\gamma'}$ and again the first alternative holds.
    Otherwise Proposition~\ref{prop: choice of admissible centers}
    selects $B_*$, and Lemma~\ref{lem: tests on the selected ball} gives
    the tests, the moment, and the set $\mathcal G$. The lower bound for $b$
    follows from Proposition~\ref{prop: choice of admissible centers}(d)
    and $\mathbf M(B_2)\geqslant G(r)/2$; its upper bound follows from
    Theorem~\ref{thm: local best planes}. Finally,
    Lemma~\ref{lem: growth control wrt L*} gives
    \eqref{eq: selected ball growth in theorem}.
\end{proof}

\subsection{Almost covering of central manifold \texorpdfstring{$\mathcal{T}$}{T}}
    In order to localize the argument, we cover almost all of $\mathcal T$ by
    buffered balls. Throughout this section we take $0<r\leqslant1/16$.
\begin{defn}\label{defn: definition of tree}
    We define the almost covering of $\mathcal T$ by the following rooted tree $T$.
    \begin{enumerate}
        \item The root is $B_2$; every other node is a ball $B_s(z)$ with $z\in\mathcal T$.
        \item For a node $B_s(z)$ with $s>\sqrt r$, all the balls constructed
        at the following stages are its direct children. At stage $j\geqslant1$,
        take a maximal disjoint family $\lbrace B_{10^{-j}s}(z_i^{(j)})\rbrace$,
        with centers on $\mathcal T$, disjoint from all balls chosen at earlier
        stages, and satisfying
        $$5B_{10^{-j}s}(z_i^{(j)})=B_{5\cdot10^{-j}s}(z_i^{(j)})\subset B_s(z).$$
        At each fixed stage such a maximal family is finite, by disjointness
        and the common positive radius.
        \item The leaves have radii $s\leqslant\sqrt r$. A leaf is
        \textbf{active} if $s\geqslant r^{3/4}$, and \textbf{inactive} otherwise.
    \end{enumerate}
\end{defn}
    The depth of $T$ is at most
    $$N=\left\lceil\frac{\log(2/\sqrt r)}{\log10}\right\rceil\leqslant-2\log r.$$

\begin{prop}\label{prop: packing estimate}
    Under the geometric hypotheses of Theorem~\ref{thm: alternative choice of balls},
    the children $B_k=B_{s_k}(z_k)$ of any non-leaf node $B=B_s(z)$ cover
    $B\cap\mathcal T$ up to a set of zero $\Hau^{n-2}$ measure. In particular,
    $$\sum_k\operatorname{vol}_{\mathcal T}(B_k\cap\mathcal T)
           =\operatorname{vol}_{\mathcal T}(B\cap\mathcal T).$$
    There exists $\gamma_0=\gamma_0(n)>0$ such that
    \begin{enumerate}
        \item $$\sum_ks_k^{-\gamma_0}\operatorname{vol}_{\mathcal T}(B_k\cap\mathcal T)
               \leqslant C(n)s^{-\gamma_0}\operatorname{vol}_{\mathcal T}(B\cap\mathcal T);$$
        \item for $0<\lambda<1$,
        $$\sum_{k:s_k\leqslant\lambda s}\operatorname{vol}_{\mathcal T}(B_k\cap\mathcal T)
               \leqslant C(n)\lambda^{\gamma_0}\operatorname{vol}_{\mathcal T}(B\cap\mathcal T);$$
        \item $$\sum_ks_k^{n-2}\theta_L(z_k,s_k)\leqslant s^{n-2}\theta_L(z,s).$$
    \end{enumerate}
\end{prop}
\begin{proof}
    Set $s_j=10^{-j}s$, and write $V=\operatorname{vol}_{\mathcal T}(B\cap\mathcal T)$ and
    $$V_j=\sum_i\operatorname{vol}_{\mathcal T}(B_{s_j}(z_i^{(j)})\cap\mathcal T),\quad
      R_j=V-\sum_{j'=1}^jV_{j'},\quad
      D_j=5s^{-1}V+\sum_{j'=1}^js_{j'}^{-1}V_{j'}.$$
    Thus $V_j$ is the volume chosen at stage $j$, while $R_j$ is the remaining
    volume, and $R_0=V$, $D_0=5V/s$. By maximality, the part of $B\cap\mathcal T$
    not covered before stage $j$ is contained, up to boundaries, in
    $$\left(A_{s-5s_j,s}(z)
       \cup\bigcup_{1\leqslant j'<j}\bigcup_i
          A_{s_{j'},s_{j'}+s_j}(z_i^{(j')})
       \cup\bigcup_iB_{2s_j}(z_i^{(j)})\right)\cap\mathcal T.$$
    Indeed, an uncovered center outside the boundary and old-ball is eligible at stage $j$, and hence its ball meets a selected ball. The small graph bounds imply
    $$\operatorname{vol}_{\mathcal T}(A_{q,q+h}(x)\cap\mathcal T)
       \leqslant C(n)\frac hq\operatorname{vol}_{\mathcal T}(B_q(x)\cap\mathcal T),
       \qquad x\in\mathcal T,\quad0<h\leqslant q,$$
    as well as the corresponding doubling bound. These follow by applying
    the area formula to radial intervals on the graph; the radial derivative
    of distance is bounded above and below. They also hold for the root
    boundary, where $q$ is comparable to $2$.
    Choose $C_{\rm col}=C_{\rm col}(n)\geqslant2$ larger than these constants.
    Then
    $$R_{j-1}\leqslant C_{\rm col}(V_j+s_jD_{j-1}),\qquad
      R_j=R_{j-1}-V_j,\qquad D_j=D_{j-1}+V_j/s_j.$$
    Put $\lambda=1-(2C_{\rm col})^{-1}$. Since $s_j=s_{j-1}/10$ and
    $1/10\leqslant\lambda/2$,
    \begin{align*}
        R_j+\frac12s_jD_j
        &=R_{j-1}-\frac12V_j+\frac12s_jD_{j-1}\\
        &\leqslant\lambda R_{j-1}+s_jD_{j-1}
         \leqslant\lambda\left(R_{j-1}+\frac12s_{j-1}D_{j-1}\right).
    \end{align*}
    The initial quantity is $R_0+s_0D_0/2=7V/2$, so
    $$R_j\leqslant\frac72\lambda^jV,\qquad
      V_j\leqslant R_{j-1}\leqslant\frac72\lambda^{j-1}V.$$
    In particular $R_j\rightarrow0$, proving the covering assertion.
    Taking $\gamma_0=-\log\lambda/(2\log10)$ gives
    $$\sum_k(s/s_k)^{\gamma_0}\operatorname{vol}_{\mathcal T}(B_k\cap\mathcal T)
       =\sum_{j=1}^{\infty}10^{j\gamma_0}V_j
       \leqslant\frac{7}{2\sqrt\lambda(1-\sqrt\lambda)}V,$$
    which proves (1). Restricting this sum proves (2). Finally, disjointness
    and the minimizing property on each child give
    $$\sum_ks_k^{n-2}\theta_L(z_k,s_k)
       \leqslant\sum_k\int_{B_k}\vert\pi_{z,s}\nabla u\vert^2\dif y
       \leqslant\int_B\vert\pi_{z,s}\nabla u\vert^2\dif y
       =s^{n-2}\theta_L(z,s).$$
\end{proof}

    \subsection{Restricted mass and its comparison with total L-integral}
    We study the integration of $\theta_L(x,r)$ restricted to the active leaves of $T$.
    \begin{defn}\label{defn: definition of mass}
        We define the \textbf{mass} of a measurable set $U$ by
        $$\mathbf{M}(U)=\sum_{B_s(z)\text{ is an active leaf of }T}\int_{\lbrace x\in U\cap B_{s-r}(z)\cap\mathcal{T}:\mathfrak{r}_x\leqslant r^2\rbrace}\theta_L(x,r)\dif\text{vol}_{\mathcal{T}}(x).$$
    \end{defn}
    We remark that the integral domains in this definition are not active leaves $B_s(x)$, but those leaves removing $r$-neighborhoods of their boundaries. We remove these annuli in order to make better use of the minimizing properties of best planes $L_{x,r}$. Indeed, let $B=B_s(z)$ be a node of $T$, either $B$ is an inactive leaf of $T$ and $\mathbf{M}(B)=0$, or we write all the active leaves contained in $B$ as $B_k=B_{s_k}(z_k)$. For each $x\in B_{s_k-r}(z_k)$, there holds $B_r(x)\subset B_{s_k}(z_k)\subset B_s(z)$. Therefore,
    \begin{align*}
        \mathbf{M}(B)&\leqslant\sum_k\int_{B_{s_k-r}(z_k)\cap\mathcal{T}}\dif\Hau^{n-2}(x)r^{2-n}\int_{B_r(x)}\vert\pi_{x,r}\nabla u(y)\vert^2\dif y\\&\leqslant\sum_k\int_{B_{s_k-r}(z_k)\cap\mathcal{T}}\dif\Hau^{n-2}(x)r^{2-n}\int_{B_r(x)}\vert\pi_{z,s}\nabla u(y)\vert^2\dif y\\&\leqslant C(n)\sum_k\int_{B_{s_k}(z_k)}\vert\pi_{z,s}\nabla u(y)\vert^2\dif y\leqslant C(n)s^{n-2}\theta_L(z,s).
    \end{align*}
    In either case, there holds
    \begin{equation}
        \mathbf{M}(B_s(z))\leqslant C(n)s^{n-2}\theta_L(z,s),\text{ for any node }B_s(z).\label{eq: control of mass through L-energy}
    \end{equation}
    
    We show that the discarded annuli and inactive leaves have small mass.
    \begin{lem}\label{lem: smallness of integral or comparison with total mass}
        Under the geometric hypotheses of Theorem \ref{thm: alternative choice of balls}, either we already have
        $$\int_{\lbrace x\in\mathcal{T}\cap B_2:\mathfrak{r}_x\leqslant r^2\rbrace}\theta_L(x,r)\dif\text{vol}_{\mathcal{T}}(x)\leqslant C_1(n,M,\Lambda)\delta r^{\gamma_0/4},\text{ for some }\gamma_0=\gamma_0(n)>0,$$
        or the total mass of the $B_2\cap\mathcal{T}$ is comparable to this integral
        $$\frac{1}{2}\int_{\lbrace x\in\mathcal{T}\cap B_2:\mathfrak{r}_x\leqslant r^2\rbrace}\theta_L(x,r)\dif\text{vol}_{\mathcal{T}}(x)\leqslant\mathbf{M}(B_2\cap\mathcal{T})\leqslant \int_{\lbrace x\in\mathcal{T}\cap B_2:\mathfrak{r}_x\leqslant r^2\rbrace}\theta_L(x,r)\dif\text{vol}_{\mathcal{T}}(x).$$
    \end{lem}
    \begin{proof}
        By the definition of mass, it is clear that 
        $$\mathbf{M}(B_2\cap\mathcal{T})\leqslant\int_{\lbrace x\in\mathcal{T}\cap B_2:\mathfrak{r}_x\leqslant r^2\rbrace}\theta_L(x,r)\dif\text{vol}_{\mathcal{T}}(x).$$
        Let us estimate their difference. By the construction of the tree $T$, the union of leaves of $T$ equals $B_2\cap\mathcal{T}$ minus a zero measure set. Hence,
        \begin{equation}
            \begin{aligned}
                &\int_{\lbrace x\in\mathcal{T}\cap B_2:\mathfrak{r}_x\leqslant r^2\rbrace}\theta_L(x,r)\dif\text{vol}_{\mathcal{T}}(x)-\mathbf{M}(B_2)\\\leqslant&\sum_{\text{inactive leaves }B_s(z)}\int_{\lbrace x\in\mathcal T\cap B_s(z):\mathfrak r_x\leqslant r^2\rbrace}\theta_L(x,r)\dif\text{vol}_{\mathcal{T}}(x)\\&\quad+\sum_{\text{active leaves }B_s(z)}\int_{\lbrace x\in\mathcal T\cap A_{s-r,s}(z):\mathfrak r_x\leqslant r^2\rbrace}\theta_L(x,r)\dif\text{vol}_{\mathcal{T}}(x)\\\leqslant&C(n,M,\Lambda)\delta\left(\sum_{\text{inactive leaves }B_s(z)}\operatorname{vol}_{\mathcal{T}}(B_s(z)\cap\mathcal{T})+\sum_{\text{active leaves }B_s(z)}\operatorname{vol}_{\mathcal{T}}(A_{s-r,s}(z)\cap\mathcal{T})\right).
            \end{aligned}\label{eq: estimate of the difference of mass and total integration}
        \end{equation}
        
        The last inequality relies on the fact that $\theta_L(x,r)\leqslant C(n,M,\Lambda)\delta$. We need to estimate how much volume was discarded in the definition of $\mathbf{M}$. We first look at the inactive leaves $B_s(z)$. They are balls with $s<r^{3/4}$. By the construction of tree $T$, any such ball must have a parent $B_{s'}(z')$ for some $s'>\sqrt r$. In particular, $s'/s\geqslant r^{-1/4}$. By Proposition \ref{prop: packing estimate}(2), 
        $$\sum_{\text{inactive children }B_s(z)\text{ of }B_{s'}(z')}\operatorname{vol}_{\mathcal{T}}(B_s(z)\cap\mathcal{T})\leqslant C(r^{3/4}/s')^{\gamma_0}\operatorname{vol}_{\mathcal{T}}(B_{s'}(z')\cap\mathcal{T}).$$
        This implies
        \begin{equation}\label{eq: estimate inactive leaves through non-leaf nodes}
            \sum_{\text{inactive leaves }B_s(z)}\operatorname{vol}_{\mathcal{T}}(B_s(z)\cap\mathcal{T})\leqslant C(n)r^{3\gamma_0/4}\sum_{\text{non-leaf }B_s(z)}s^{-\gamma_0}\operatorname{vol}_{\mathcal{T}}(B_s(z)\cap\mathcal{T}).
        \end{equation}
        There are, of course, many non-leaf nodes $B_s(z)$, but we still can estimate the RHS as follows. For each $y\in \mathcal{T}\cap B_2$, all non-leaf nodes containing $y$ forms a single branch of the tree $T$, which we label as $B_2=B_{s_0}(z_0)\supset \cdots\supset B_{s_J}(z_J)\ni y$. By our construction of $T$, $s_{j+1}\leqslant s_j/10$ while being not a leaf implies $s_J>\sqrt r$. Thus, 
        $$\sum_{j=0}^Js_j^{-\gamma_0}\leqslant s_J^{-\gamma_0}\sum_{j=0}^{J}10^{-(J-j)\gamma_0}\leqslant C(n)s_J^{-\gamma_0}\leqslant Cr^{-\gamma_0/2}.$$
        We can estimate the sum in the RHS of \eqref{eq: estimate inactive leaves through non-leaf nodes} from this
        \begin{equation}
            \begin{aligned}
                \sum_{\text{non-leaf }B}s_B^{-\gamma_0}\operatorname{vol}_{\mathcal{T}}(B\cap\mathcal{T})=\int_{\mathcal{T}\cap B_2}\sum_{\text{non-leaf }B}s_B^{-\gamma_0}\mathbf{1}_B(y)\dif\text{vol}_{\mathcal{T}}(y)\leqslant C(n)r^{-\gamma_0/2}.
            \end{aligned}\nonumber
        \end{equation}
        \begin{equation}
            \begin{aligned}
                \sum_{\text{inactive leaves }B_s(z)}\operatorname{vol}_{\mathcal{T}}(B_s(z)\cap\mathcal{T})&\leqslant C(n)r^{3\gamma_0/4}\sum_{\text{non-leaf }B_s(z)}s^{-\gamma_0}\operatorname{vol}_{\mathcal{T}}(B_s(z)\cap\mathcal{T})\\&\leqslant C(n)r^{3\gamma_0/4}r^{-\gamma_0/2}=C(n)r^{\gamma_0/4}.
            \end{aligned}
            \label{eq: estimate of volume of inactive leaves}
        \end{equation}
        For the annuli cut from the active leaves $B_s(z)$, we note that their radii $s\in[r^{3/4},r^{1/2}]$. Using $$\operatorname{vol}_{\mathcal{T}}(A_{r,r+h}(x)\cap\mathcal{T})\leqslant  C(n)r^{-1}h\operatorname{vol}_{\mathcal{T}}(B_r(x)\cap\mathcal{T}),\text{ for }0<h\leqslant r,$$
        again and the fact that leaves are disjoint, we get 
        \begin{equation}
            \begin{aligned}
                \sum_{\text{active leaves }B_s(z)}\operatorname{vol}_{\mathcal{T}}(A_{s-r,s}(z)\cap\mathcal{T})\leqslant C(n)\sum_{\text{active leaves }B_s(z)}s^{-1}r\operatorname{vol}_{\mathcal{T}}(B_s(z)\cap\mathcal{T})\leqslant C(n)r^{1/4}.
            \end{aligned}\label{eq: estimate of volume of active leaves edges}
        \end{equation}
        \eqref{eq: estimate of the difference of mass and total integration}, \eqref{eq: estimate of volume of inactive leaves} and \eqref{eq: estimate of volume of active leaves edges} together yield
        $$\int_{\lbrace x\in\mathcal{T}\cap B_2:\mathfrak{r}_x\leqslant r^2\rbrace}\theta_L(x,r)\dif\text{vol}_{\mathcal{T}}(x)-\mathbf{M}(B_2)\leqslant C(n,M,\Lambda)(r^{\gamma_0/4}+r^{1/4})\delta\leqslant Cr^{\gamma_0/4}\delta.$$
        Choose $C_1$ to be twice the constant in the last estimate.
        If $G(r)\leqslant C_1\delta r^{\gamma_0/4}$, the first alternative holds.
        Otherwise,
        $$G(r)-\mathbf M(B_2)\leqslant\frac{C_1}{2}\delta r^{\gamma_0/4}<\frac12G(r),$$
        which proves $G(r)/2\leqslant\mathbf M(B_2)\leqslant G(r)$.
    \end{proof}

\subsection{Cost functions and their estimates}
    We assume from now on that the first possibility in
    Lemma~\ref{lem: smallness of integral or comparison with total mass} fails,
    so that $G(r)/2\leqslant\mathbf M(B_2)\leqslant G(r)$. The following cost
    records the logarithmic variation of the energy and mass densities.
\begin{defn}\label{defn: definition of cost function}
    Let $B=B_s(z)$ be a non-leaf node with $\mathbf M(B)>0$, and let
    $B_k=B_{s_k}(z_k)$ be its children. Set
    $$m_k=\frac{\mathbf M(B_k)}{\mathbf M(B)},\qquad
      l_k=\frac{s_k^{n-2}\theta_L(z_k,s_k)}{s^{n-2}\theta_L(z,s)},\qquad
      v_k=\frac{\operatorname{vol}_{\mathcal T}(B_k\cap\mathcal T)}
                  {\operatorname{vol}_{\mathcal T}(B\cap\mathcal T)}.$$
    Define the \textbf{cost function}
    $$\mathbf C(B)=\sum_{m_k>0}m_k\log\frac{m_k^2}{l_kv_k}.$$
    If $\mathcal U$ is a partition of $B\cap\mathcal T$, up to a null set,
    by descendant balls, define its \textbf{total weighted cost}
    $$\mathbf W(B;\mathcal U)
       =\sum_{B'\in\mathcal U,\,m_{B'}>0}m_{B'}\log\frac{m_{B'}^2}{l_{B'}v_{B'}},$$
    where $m_{B'},l_{B'},v_{B'}$ are the corresponding ratios relative to $B$.
    Cells with zero mass remain in the geometric partition and in the sums
    of volume and energy fractions, but contribute zero to the cost.
\end{defn}
    There are only finitely many positive-mass nodes: every such node is an
    ancestor of an active leaf, the active leaves are disjoint balls with
    radii at least $r^{3/4}$, and the tree has finite depth.

\begin{prop}\label{prop: estimates for total cost}
    Under the geometric hypotheses of Theorem~\ref{thm: alternative choice of balls},
    the cost has the following properties.
    \begin{enumerate}
        \item If $\widetilde{\mathcal U}$ refines $\mathcal U$, then
        $0\leqslant\mathbf W(B;\mathcal U)\leqslant\mathbf W(B;\widetilde{\mathcal U})$.
        Moreover,
        \begin{equation}\label{eq: alternative definition of total cost}
            \mathbf M(B)\mathbf W(B;\mathcal U)
            =\sum_{\substack{B'\text{ between }B\text{ and }\mathcal U\\\mathbf M(B')>0}}
               \mathbf M(B')\mathbf C(B').
        \end{equation}
        The sum includes $B$ and excludes the cells of $\mathcal U$.
        \item The fractions satisfy
        $$0\leqslant1-\sum_{B'\in\mathcal U}l_{B'}\leqslant\mathbf W(B;\mathcal U),$$
        $$\sum_{B'\in\mathcal U}\vert m_{B'}-v_{B'}\vert\leqslant2\sqrt{\mathbf W(B;\mathcal U)},
          \qquad\sum_{B'\in\mathcal U}\vert l_{B'}-v_{B'}\vert\leqslant4\sqrt{\mathbf W(B;\mathcal U)}.$$
        Thus the sum of the two variations is at most $6\sqrt{\mathbf W(B;\mathcal U)}$.
        \item For the partition $\mathcal U$ into all leaves,
        $$\mathbf W(B_2;\mathcal U)
           \leqslant2\log\frac{C_2(n,M,\Lambda)\delta}{\mathbf M(B_2)}.$$
        We choose $C_2$ so that $\mathbf M(B_2)\leqslant C_2\delta$.
    \end{enumerate}
\end{prop}
\begin{proof}
    We have $\sum m_{B'}=\sum v_{B'}=1$ and $\sum l_{B'}\leqslant1$.
    Applying $-\log t\geqslant2(1-\sqrt t)$ to both logarithms gives
    \begin{equation}\label{eq: positivity of logarimatic cost}
        \mathbf W(B;\mathcal U)\geqslant
        \sum_{B'\in\mathcal U}\left((\sqrt{m_{B'}}-\sqrt{l_{B'}})^2
                    +(\sqrt{m_{B'}}-\sqrt{v_{B'}})^2\right)
                +1-\sum_{B'\in\mathcal U}l_{B'}\geqslant0.
    \end{equation}
    This formula includes the zero-mass cells. Expanding the logarithm in
    the definition of $\mathbf C(B)$ gives
    \begin{align*}
        \mathbf C(B)
        &=\mathbf M(B)^{-1}\sum_{m_k>0}\mathbf M(B_k)
          \log\frac{\mathbf M(B_k)^2}
                    {s_k^{n-2}\theta_L(z_k,s_k)\operatorname{vol}_{\mathcal T}(B_k\cap\mathcal T)}\\
        &\quad-\log\frac{\mathbf M(B)^2}
                    {s^{n-2}\theta_L(z,s)\operatorname{vol}_{\mathcal T}(B\cap\mathcal T)}.
    \end{align*}
    Intermediate terms cancel, proving \eqref{eq: alternative definition of total cost}.
    Refinement only adds nonnegative local costs, which proves (1).
    Cauchy--Schwarz and \eqref{eq: positivity of logarimatic cost} give
    $$\sum\vert m_{B'}-v_{B'}\vert
       \leqslant\left(\sum(\sqrt{m_{B'}}-\sqrt{v_{B'}})^2\right)^{1/2}
                \left(\sum(\sqrt{m_{B'}}+\sqrt{v_{B'}})^2\right)^{1/2}
       \leqslant2\sqrt{\mathbf W(B;\mathcal U)}.$$
    The same estimate holds for $\sum\vert m_{B'}-l_{B'}\vert$; the triangle
    inequality proves the remaining assertion in (2).

    To prove (3), let $B'=B_s(z)$ be a leaf with positive mass.
    Equation~\eqref{eq: control of mass through L-energy} and
    $\theta_L(x,r)\leqslant C\delta$ on the retained centers give
    $$\frac{\mathbf M(B')}{s^{n-2}\theta_L(z,s)}\leqslant C(n),\qquad
      \frac{\mathbf M(B')}{\operatorname{vol}_{\mathcal T}(B'\cap\mathcal T)}
                  \leqslant C(n,M,\Lambda)\delta.$$
    The root also satisfies $\theta_L(0,2)\leqslant C\delta$ and
    $\operatorname{vol}_{\mathcal T}(B_2\cap\mathcal T)\leqslant C(n)$. Consequently,
    \begin{align*}
        \frac{m_{B'}^2}{l_{B'}v_{B'}}
        &=\frac{\mathbf M(B')}{s^{n-2}\theta_L(z,s)}
          \frac{\mathbf M(B')}{\operatorname{vol}_{\mathcal T}(B'\cap\mathcal T)}
          \frac{2^{n-2}\theta_L(0,2)\operatorname{vol}_{\mathcal T}(B_2\cap\mathcal T)}
               {\mathbf M(B_2)^2}\\
        &\leqslant\frac{C(n,M,\Lambda)\delta^2}{\mathbf M(B_2)^2}.
    \end{align*}
    Enlarge $C_2$ once, take logarithms, and average with the weights $m_{B'}$.
\end{proof}

\subsection{Selection of admissible centers}
    We select points whose whole branch has controlled energy and radius growth.
\begin{defn}\label{defn: definition of admissible centers}
    Let $B_*=B_{s_*}(z_*)$ be a positive-mass node of generation $j_*$. A point
    $x\in B_*\cap\mathcal T$ retained in Definition~\ref{defn: definition of mass}
    and lying in a positive-mass leaf is \textbf{admissible} if its branch $\lbrace B_{s_j}(z_j)\rbrace$ satisfies
    \begin{enumerate}
        \item controlled $\theta_L$ growth:
        $$\left\vert\log\frac{s_j^{n-2}\theta_L(z_j,s_j)/\operatorname{vol}_{\mathcal T}(B_{s_j}(z_j)\cap\mathcal T)}
                    {s_*^{n-2}\theta_L(z_*,s_*)/\operatorname{vol}_{\mathcal T}(B_*\cap\mathcal T)}\right\vert
                    \leqslant\epsilon\vert j-j_*\vert;$$
        \item controlled radius growth:
        $$\log(s_j/s_{j+1})\leqslant H+\epsilon\vert j-j_*\vert.$$
    \end{enumerate}
    The first condition is imposed at every node of the branch, and the
    second at every non-leaf node. We fix $\epsilon=(1000(n-1))^{-1}$ and
    choose $H=H(n)\geqslant2$ below.
\end{defn}

\begin{lem}\label{lem: technical lemma in selecting admissible points}
    Let $B=B_{s_{j_B}}(z_{j_B})$ run over the positive-mass leaves, with its
    branch indexed from the root $j=0$ to the leaf $j=j_B$. Then
    \begin{enumerate}
        \item the weighted sum of consecutive logarithmic increments satisfies
        \begin{align*}
            &\sum_B\mathbf M(B)\sum_{j=0}^{j_B-1}
            \left\vert\log\frac{s_{j+1}^{n-2}\theta_L(z_{j+1},s_{j+1})/
                         \operatorname{vol}_{\mathcal T}(B_{s_{j+1}}(z_{j+1})\cap\mathcal T)}
                        {s_j^{n-2}\theta_L(z_j,s_j)/
                         \operatorname{vol}_{\mathcal T}(B_{s_j}(z_j)\cap\mathcal T)}\right\vert\\
            &\quad\leqslant20\mathbf M(B_2)\left(
                  \log\frac{C_2\delta}{\mathbf M(B_2)}
                  +\sqrt{\log\frac{C_2\delta}{\mathbf M(B_2)}\log\frac1r}\right);
        \end{align*}
        \item for every $H'\geqslant0$, the weighted radius tail satisfies
        $$\sum_B\mathbf M(B)\sum_{j=0}^{j_B-1}
                    \left(\log\frac{s_j}{s_{j+1}}-H'\right)_+
          \leqslant C(n)\mathbf M(B_2)\left(
                    \log\frac{C_2\delta}{\mathbf M(B_2)}
                         +e^{-\gamma_0H'}\log\frac1r\right).$$
    \end{enumerate}
    Here $C_2$ and $\gamma_0$ are from
    Propositions~\ref{prop: estimates for total cost} and~\ref{prop: packing estimate}.
\end{lem}
\begin{proof}
    For a non-leaf $B$ with positive mass, let $m_i,l_i,v_i$ be its child fractions.
    The same square-root estimate used in
    Proposition~\ref{prop: estimates for total cost} gives
    $$\sum_i\vert m_i-l_i\vert\leqslant2\left(\sum_{m_i>0}m_i\log\frac{m_i}{l_i}\right)^{1/2},\qquad
      \sum_i\vert m_i-v_i\vert\leqslant2\left(\sum_{m_i>0}m_i\log\frac{m_i}{v_i}\right)^{1/2}.$$
    Both logarithmic sums are nonnegative. Since
    $$\sum_{m_i>0}m_i\left\vert\log\frac{m_i}{l_i}\right\vert
       \leqslant\sum_{m_i>0}m_i\log\frac{m_i}{l_i}+2\sum_i\vert m_i-l_i\vert,$$
    and similarly for $v_i$, we obtain
    \begin{equation}\label{eq: control of lagarithmic growth through cost function}
        \sum_{m_i>0}m_i\left\vert\log\frac{l_i}{v_i}\right\vert
             \leqslant\mathbf C(B)+10\sqrt{\mathbf C(B)}.
    \end{equation}
    Interchanging the leaf and edge sums, and using the chain rule
    \eqref{eq: alternative definition of total cost}, gives
    \begin{align*}
        \sum_B\mathbf M(B)\sum_{j=0}^{j_B-1}\vert\log(l_j/v_j)\vert
        &\leqslant\sum_{\text{non-leaf }C}\mathbf M(C)
                   \left(\mathbf C(C)+10\sqrt{\mathbf C(C)}\right)\\
        &\leqslant\mathbf M(B_2)\mathbf W(B_2;\mathcal U)
          +10\left(\sum_C\mathbf M(C)\right)^{1/2}
               \left(\mathbf M(B_2)\mathbf W(B_2;\mathcal U)\right)^{1/2}.
    \end{align*}
    In the first line $l_j/v_j$ is the ratio of the densities at consecutive
    nodes, and $\mathcal U$ is the leaf partition. At each generation the
    masses sum to at most $\mathbf M(B_2)$, so
    $$\sum_C\mathbf M(C)\leqslant2\mathbf M(B_2)\log\frac1r.$$
    Together with $\mathbf W(B_2;\mathcal U)\leqslant2\log(C_2\delta/\mathbf M(B_2))$,
    this proves (1).

    For (2), put $t_i=\log(s/s_i)$ for a child of $B=B_s(z)$.
    The packing moment gives $\sum_i v_i e^{\gamma_0t_i}\leqslant C(n)$, and hence
    $$\sum_i v_i e^{\gamma_0(t_i-H')_+/2}\leqslant1+C(n)e^{-\gamma_0H'}.$$
    Jensen's inequality yields
    \begin{align*}
        -\sum_{m_i>0}m_i\log\frac{m_i}{v_i}
           +\frac{\gamma_0}{2}\sum_i m_i(t_i-H')_+
        &\leqslant\log\sum_i v_i e^{\gamma_0(t_i-H')_+/2},\\
        \frac{\gamma_0}{2}\sum_i m_i(t_i-H')_+
        &\leqslant\mathbf C(B)+C(n)e^{-\gamma_0H'}.
    \end{align*}
    Multiply by $\mathbf M(B)$ and sum over non-leaf nodes. The same chain
    rule and depth bound prove (2).
\end{proof}

\begin{prop}\label{prop: choice of admissible centers}
    Assume the first alternative in
    Lemma~\ref{lem: smallness of integral or comparison with total mass} fails.
    Fix $J_-,J_+\geqslant1$ and $0<\eta<1$. There exist
    $\gamma'=\gamma'(n,J_-,J_+,\eta)>0$ and $r(n,J_-)>0$ such that, if
    $$0<r\leqslant r(n,J_-),\qquad
      \mathbf M(B_2)\geqslant C_2(n,M,\Lambda)\delta r^{\gamma'},$$
    we can choose a positive-mass node $B_*=B_{s_*}(z_*)$ with
    \begin{enumerate}[(a)]
        \item generation $j_*\geqslant J_-$;
        \item $\mathbf W(B_-;\mathcal U)\leqslant\eta$, where $B_-$ is its
        ancestor at generation $j_*-J_-$ and $\mathcal U$ is the partition
        of $B_-$ stopped at generation $j_*+J_+$ or at earlier leaves;
        \item $s_*\in[r^{1/4},r^{1/6}]$;
        \item $\theta_L(z_*,s_*)\geqslant c(n)\mathbf M(B_2)r^{2\epsilon}$.
    \end{enumerate}
    With $H=H(n)$ fixed in the proof, the admissible retained points in $B_*$
    have mass at least $(1-\kappa_n)\mathbf M(B_*)\geqslant0.999\mathbf M(B_*)$, where
    $$\epsilon=\frac{1}{1000(n-1)},\qquad\kappa_n=\frac{1}{1000\cdot8^{n-2}}.$$
\end{prop}
\begin{proof}
    A positive-mass node is called a \textbf{candidate} if
    $2r^{1/4}\leqslant s_j\leqslant2r^{1/5}$. Write
    $$W=\sum_{\text{candidates }B}\mathbf M(B).$$
    The mass hypothesis is equivalently
    $\log(C_2\delta/\mathbf M(B_2))\leqslant\gamma'\log(1/r)$.

    \begin{claim}
        If $H=H(n)$ is sufficiently large, $\gamma'>0$ is sufficiently
        small, and $-\log r\geqslant80H$, then
        \begin{equation}\label{eq: lower bound of total mass for candidate balls}
            W\geqslant\frac{\mathbf M(B_2)(-\log r)}{40H}.
        \end{equation}
    \end{claim}
    \begin{proof}[Proof of Claim]
        On each positive-mass branch,
        $$\bigcup_j[\log(2/s_j),\log(2/s_{j+1}))
           \supset[\log(1/r)/5,\log(1/r)/4].$$ Except possibly for the first intersecting
        interval, their left endpoints belong to candidates. Therefore
        $$\frac{-\log r}{20}
             \leqslant H(\#\lbrace\text{candidate ancestors}\rbrace+1)
                     +\sum_j(\log(s_j/s_{j+1})-H)_+.$$
        Multiply by the leaf mass, sum over leaves, and apply
        Lemma~\ref{lem: technical lemma in selecting admissible points}(2):
        $$W\geqslant\mathbf M(B_2)\left(
            \frac{-\log r}{20H}-1
            -\frac{C(n)}H\left(\log\frac{C_2\delta}{\mathbf M(B_2)}
                              +e^{-\gamma_0H}\log\frac1r\right)\right).$$
        Choose $C(n)\gamma'\leqslant1/160$ and
        $C(n)e^{-\gamma_0H}\leqslant1/160$. The assumed bound on $r$ then
        proves \eqref{eq: lower bound of total mass for candidate balls}.
    \end{proof}

    \begin{claim}
        After increasing $H=H(n)$ and decreasing $\gamma'$ further, the
        candidate-point pairs violating either admissibility condition obey
        \begin{equation}\label{eq: estimate for candidate violating admissible condition (1)}
            \sum_{\text{positive-mass leaves }B}\mathbf M(B)
            \#\lbrace j_*\text{ candidate}:\text{ condition (1) fails on this branch}\rbrace
              \leqslant\frac{\kappa_n^2}{32}W,
        \end{equation}
        \begin{equation}\label{eq: estimate for candidate violating admissible condition (2)}
            \sum_{\text{positive-mass leaves }B}\mathbf M(B)
            \#\lbrace j_*\text{ candidate}:\text{ condition (2) fails on this branch}\rbrace
              \leqslant\frac{\kappa_n^2}{32}W.
        \end{equation}
    \end{claim}
    \begin{proof}[Proof of Claim]
        On a branch write
        $$q_j=\frac{s_j^{n-2}\theta_L(z_j,s_j)}
                     {\operatorname{vol}_{\mathcal T}(B_{s_j}(z_j)\cap\mathcal T)},\qquad
          a_j=\vert\log(q_{j+1}/q_j)\vert.$$
        Then
        $$\vert\log(q_j/q_{j_*})\vert
            \leqslant\sum_{j'=\min\lbrace j,j_*\rbrace}^{\max\lbrace j,j_*\rbrace-1}a_{j'}.$$
        The counting inequality, Lemma~\ref{lem: counting inequality}, bounds
        the number of candidates violating (1) by $2\epsilon^{-1}\sum_j a_j$.
        By the preceding technical lemma and the lower bound for $W$,
        \begin{equation}\label{eq: estimate for candidate violating admissible condition (1)'}
        \begin{aligned}
            \sum_B\mathbf M(B)\#\lbrace\text{violations of (1)}\rbrace
            &\leqslant\frac{40}{\epsilon}\mathbf M(B_2)
               \left(\log\frac{C_2\delta}{\mathbf M(B_2)}
                    +\sqrt{\log\frac{C_2\delta}{\mathbf M(B_2)}\log\frac1r}\right)\\
            &\leqslant3200H\epsilon^{-1}\sqrt{\gamma'}\,W,
            \qquad\gamma'\leqslant1.
        \end{aligned}
        \end{equation}
        For a fixed edge put $t_j=\log(s_j/s_{j+1})$. The number of integers
        $j_*$ satisfying $t_j>H+\epsilon\vert j-j_*\vert$ is at most
        $$\frac2\epsilon(t_j-H+\epsilon)_+.$$
        The shift by $\epsilon$ also counts $j_*=j$ when $0<t_j-H<\epsilon$.
        Applying the tail bound with $H'=H-\epsilon\geqslant0$ gives
        \begin{equation}\label{eq: estimate for candidate violating admissible condition (2)'}
        \begin{aligned}
            \sum_B\mathbf M(B)\#\lbrace\text{violations of (2)}\rbrace
            &\leqslant\frac2\epsilon\sum_B\mathbf M(B)
                           \sum_j(t_j-H+\epsilon)_+\\
            &\leqslant C(n)H\epsilon^{-1}
                    (\gamma'+e^{-\gamma_0(H-\epsilon)})W.
        \end{aligned}
        \end{equation}
        First fix $H$ so that the exponential term is at most
        $\kappa_n^2/64$, and then choose $\gamma'$ so that the remaining
        coefficients in \eqref{eq: estimate for candidate violating admissible condition (1)'}
        and \eqref{eq: estimate for candidate violating admissible condition (2)'}
        are at most $\kappa_n^2/32$ and $\kappa_n^2/64$, respectively.
    \end{proof}

    By Markov's inequality, candidates whose nonadmissible mass exceeds
    $\kappa_n\mathbf M(B)$ have total candidate mass at most $\kappa_n W/16$.
    Any remaining candidate contains an admissible point. On its branch,
    $$\frac15\log\frac1r\leqslant\log\frac2{s_*}
         =\sum_{j=0}^{j_*-1}\log\frac{s_j}{s_{j+1}}
         \leqslant Hj_*+\frac\epsilon2j_*(j_*+1).$$
    By requiring
    $$\frac15\log\frac1r>H(J_--1)+\frac\epsilon2J_-(J_--1),$$
    every such candidate has generation $j_*\geqslant J_-$.

    For these generations, let $B_-(B_*)$ and $\mathcal U(B_*)$ denote the
    ancestor and window partition in the statement. At a fixed candidate
    generation, descendants with the same ancestor have total mass at most
    that ancestor's mass. The chain rule therefore gives
    \begin{align*}
        \sum_{\substack{B_*\text{ candidate}\\j_*\geqslant J_-}}
               \mathbf M(B_*)\mathbf W(B_-(B_*);\mathcal U(B_*))
        &\leqslant(J_-+J_+)\sum_C\mathbf M(C)\mathbf C(C)\\
        &\leqslant2(J_-+J_+)\mathbf M(B_2)
                          \log\frac{C_2\delta}{\mathbf M(B_2)}\\
        &\leqslant80H(J_-+J_+)\gamma'W.
    \end{align*}
    Each local cost occurs in at most $J_-+J_+$ generation windows.
    Notice that the candidate weight here is $\mathbf M(B_*)$.
    Consequently, after imposing
    $80H(J_-+J_+)\gamma'\leqslant\eta/8$,
    \begin{equation}\label{eq: estimate for balls violating cost controll}
        \sum_{\substack{B_*\text{ candidate},\ j_*\geqslant J_-\\
             \mathbf W(B_-(B_*);\mathcal U(B_*))>\eta}}\mathbf M(B_*)
             \leqslant\frac18W.
    \end{equation}
    Since $\kappa_n/16+1/8<1$, some positive-mass candidate satisfies both
    the cost bound and the asserted admissible mass bound. Choose this
    ball as $B_*=B_{s_*}(z_*)$, and let $j_*$ be its generation. This proves
    (a) and (b). Taking also $r\leqslant2^{-30}$ gives
    $[2r^{1/4},2r^{1/5}]\subset[r^{1/4},r^{1/6}]$, proving (c).

    Finally, admissibility at the root and $j_*\leqslant-2\log r$ imply
    $$\frac{s_*^{n-2}\theta_L(z_*,s_*)}{\operatorname{vol}_{\mathcal T}(B_*\cap\mathcal T)}
      \geqslant r^{2\epsilon}
       \frac{2^{n-2}\theta_L(0,2)}{\operatorname{vol}_{\mathcal T}(B_2\cap\mathcal T)}.$$
    The graph volume bounds and \eqref{eq: control of mass through L-energy}
    give (d). The choices of $H$ precede those of $\gamma'$ and $r$, so
    $H$ is dimensional, $\gamma'$ depends only on $n,J_-,J_+,\eta$, and the
    small-scale threshold here depends only on $n,J_-$.
\end{proof}

\begin{lem}\label{lem: counting inequality}
    Let $\lbrace a_j\rbrace_{j=0}^{J-1}$ be a nonnegative sequence and
    $\epsilon>0$. Then
    $$\#\left\lbrace j_*\in\lbrace0,\dots,J\rbrace:
       \exists j\ne j_*,\quad
       \sum_{j'=\min\lbrace j,j_*\rbrace}^{\max\lbrace j,j_*\rbrace-1}a_{j'}
                     >\epsilon\vert j-j_*\vert\right\rbrace
       \leqslant\frac2\epsilon\sum_{j=0}^{J-1}a_j.$$
\end{lem}
\begin{proof}
    Set $A_J=0$ and $A_j=\max\lbrace0,A_{j+1}+a_j-\epsilon\rbrace$.
    Induction gives
    $$A_j=\max\left\lbrace0,\max_{j<j'\leqslant J}
                    \sum_{j''=j}^{j'-1}(a_{j''}-\epsilon)\right\rbrace.$$
    Thus $A_j>0$ exactly when a violating interval starts at $j$ and extends
    to the right. Moreover,
    $\epsilon\mathbf1_{\lbrace A_j>0\rbrace}\leqslant a_j+A_{j+1}-A_j$.
    Summing bounds the number of these indices by
    $\epsilon^{-1}\sum_j a_j$. Apply the same argument to
    $a_{J-1-j}$ for intervals extending to the left, and add the two bounds.
\end{proof}

\subsection{Growth estimate of L-energy with respect to the reference node}
    We now estimate the energy in the fixed plane $L_{z_*,s_*}$ along every
    admissible branch selected in Proposition~\ref{prop: choice of admissible centers}.
\begin{lem}\label{lem: growth control wrt L*}
    Let $B_*=B_{s_*}(z_*)$ be selected by
    Proposition~\ref{prop: choice of admissible centers}, and let $\mathcal G$
    be its admissible retained centers. For every $\lambda\geqslant1$, if
    $$r\leqslant r(n,\lambda):=(e^{-H}/(8\lambda))^{16},$$
    then, for $x\in\mathcal G$ and $s\in[s_*r^{1/12},s_*r^{-1/12}]$,
    $$s^{2-n}\int_{B_{\lambda s}(x)}\vert\pi_{z_*,s_*}\nabla u\vert^2\dif y
       \leqslant C(n,M,\Lambda,\lambda)\theta_L(z_*,s_*)
         \max\left\lbrace(s/s_*)^{1/8},(s_*/s)^{1/8}\right\rbrace.$$
\end{lem}
\begin{proof}
    Fix $x\in\mathcal G$ and write $\lbrace B_{s_j}(z_j)\rbrace$ for its
    branch, with $B_{s_{j_*}}(z_{j_*})=B_*$. The graph volume bounds and
    admissibility give
    \begin{equation}\label{eq: equivalent condition of admissible points}
        \theta_L(z_j,s_j)\leqslant C(n)\theta_L(z_*,s_*)e^{\epsilon\vert j-j_*\vert},
        \qquad s_j/s_{j+1}\leqslant e^{H+\epsilon\vert j-j_*\vert}.
    \end{equation}
    Every ball of this branch has positive mass and radius at least
    $r^{3/4}$. Since it contains the retained point $x$,
    $\mathfrak r_{z_j}\leqslant r^2+C\delta s_j\leqslant2s_j$. Thus the
    local-best-plane gap is applicable, and inclusion gives
    \begin{align*}
        cs_{j+1}^{n-2}\Vert\pi_{z_j,s_j}-\pi_{z_{j+1},s_{j+1}}\Vert^2
        &\leqslant\int_{B_{s_{j+1}}(z_{j+1})}\vert\pi_{z_j,s_j}\nabla u\vert^2\dif y
                       -s_{j+1}^{n-2}\theta_L(z_{j+1},s_{j+1})\\
        &\leqslant s_j^{n-2}\theta_L(z_j,s_j).
    \end{align*}
    Put $a=(n-1)\epsilon$. Equation~\eqref{eq: equivalent condition of admissible points}
    implies
    $$\Vert\pi_{z_j,s_j}-\pi_{z_{j+1},s_{j+1}}\Vert
          \leqslant C(n,M,\Lambda)\sqrt{\theta_L(z_*,s_*)}
                       e^{a\vert j-j_*\vert/2}.$$
    Sum the norms along the segment of the branch from $j_*$ to $j$.
    The geometric sum satisfies
    $$\sum_{j'=\min\lbrace j,j_*\rbrace}^{\max\lbrace j,j_*\rbrace-1}
          e^{a\vert j'-j_*\vert/2}
        \leqslant(1-e^{-a/2})^{-1}e^{a\vert j-j_*\vert/2}.$$
    Consequently,
    $$\Vert\pi_{z_j,s_j}-\pi_{z_*,s_*}\Vert^2
           \leqslant C(n,M,\Lambda)\theta_L(z_*,s_*)e^{a\vert j-j_*\vert}.$$
    The total energy bound then gives
    \begin{equation}\label{eq: growth control of L-energy for j}
        \theta(z_j,s_j;L_{z_*,s_*})
          \leqslant2\theta_L(z_j,s_j)
                     +C(n,\Lambda)\Vert\pi_{z_j,s_j}-\pi_{z_*,s_*}\Vert^2
          \leqslant C(n,M,\Lambda)\theta_L(z_*,s_*)e^{a\vert j-j_*\vert}.
    \end{equation}

    We have $s_*\geqslant r^{1/4}$ and $s_*\leqslant r^{1/6}$, hence
    $$4\lambda s\geqslant s_*r^{1/12}\geqslant r^{1/3}>\sqrt r,
      \qquad s\leqslant r^{1/12}.$$
    Also $j_*\leqslant\log(2/s_*)/\log10$, and admissibility at the root gives
    $$s_1\geqslant2e^{-H-\epsilon j_*}
       \geqslant2e^{-H}(s_*/2)^{\epsilon/\log10}
       \geqslant e^{-H}r^{1/48}\geqslant4\lambda r^{1/12}\geqslant4\lambda s.$$
    Thus there is an index $j_0\geqslant1$ with
    $s_{j_0}\geqslant4\lambda s>s_{j_0+1}$.
    Since consecutive radii decrease by at least a factor $10$,
    \begin{equation}\label{eq: bound for j_0-j_*}
        \vert j_0-j_*\vert\leqslant
                1+\frac{\log(4\lambda)+\vert\log(s/s_*)\vert}{\log10}.
    \end{equation}
    Indeed, for $j_0\geqslant j_*$ use
    $4\lambda s\leqslant s_{j_0}\leqslant s_*10^{j_*-j_0}$;
    for $j_0<j_*$ use
    $s_*\leqslant s_{j_0+1}10^{j_0+1-j_*}<4\lambda s10^{j_0+1-j_*}$.

    The fivefold buffer in the tree construction gives
    $$\dist(x,\p B_{s_{j_0-1}}(z_{j_0-1}))\geqslant4s_{j_0}
         \geqslant16\lambda s,\qquad
      B_{4\lambda s}(x)\subset B_{s_{j_0-1}}(z_{j_0-1}).$$
    Moreover,
    $$\frac{s_{j_0-1}}s
       \leqslant4\lambda\frac{s_{j_0-1}}{s_{j_0}}
                              \frac{s_{j_0}}{s_{j_0+1}}
       \leqslant4\lambda e^{2H+\epsilon}
                         e^{2\epsilon\vert j_0-j_*\vert}.$$
    Combining this with \eqref{eq: growth control of L-energy for j} yields
    \begin{align*}
        s^{2-n}\int_{B_{4\lambda s}(x)}\vert\pi_{z_*,s_*}\nabla u\vert^2\dif y
        &\leqslant C(n,M,\Lambda)\lambda^{n-2}\theta_L(z_*,s_*)
                         e^{(3n-5)\epsilon\vert j_0-j_*\vert}\\
        &\leqslant C(n,M,\Lambda,\lambda)\theta_L(z_*,s_*)
                 \max\left\lbrace(s/s_*)^{1/8},(s_*/s)^{1/8}\right\rbrace.
    \end{align*}
    Here $(3n-5)\epsilon/\log10\leqslant1/8$, as follows from the fixed
    choice $\epsilon=(1000(n-1))^{-1}$. Restricting to $B_{\lambda s}(x)$
    proves the lemma.
\end{proof}

\subsection{Bound when integrating test functions}
    We now pass from the small total cost to estimates against test functions.
    The normalization of the limiting measure is important: the constant
    density is $b=\theta_L(z_*,s_*)/\omega_{n-2}$.

\begin{lem}\label{lem: tests on the selected ball}
    Under the geometric hypotheses of Theorem~\ref{thm: alternative choice of balls},
    fix $K\geqslant2$ and $\epsilon'>0$. One can choose
    $J_-=J_-(K)$, $J_+=J_+(n,M,\Lambda,K,\epsilon')$, and positive
    $\eta,\delta_0,r_0$ depending on $n,M,\Lambda,K,\epsilon'$ as follows.
    If $\delta\leqslant\delta_0$, $r\leqslant r_0$, and
    $B_*=B_{s_*}(z_*)$ is the ball selected in
    Proposition~\ref{prop: choice of admissible centers} with these parameters,
    there exist a subset $\mathcal G$ of its admissible retained centers and
    $x^0\in\mathcal G$ for which the physical tests
    \eqref{eq: selected ball physical tests}, the center tests
    \eqref{eq: selected ball center tests}, and the distance moment
    \eqref{eq: selected ball distance moment} hold. Here
    $$b=\frac{\theta_L(z_*,s_*)}{\omega_{n-2}}>0,\qquad
    \mu=\frac{\operatorname{vol}_{\mathcal T}(B_*\cap\mathcal T)}{\mathbf M(B_*)}
             (\pi_{z_*,s_*})_\#\mathbf M,$$
    and
    $$\mathcal G\subset B_{s_*/2}(x^0),\qquad
    \mu(\pi_{z_*,s_*}\mathcal G)\geqslant
       \frac{\omega_{n-2}}{4\cdot8^{n-2}}s_*^{n-2},\qquad
    \mathfrak r_x\leqslant r^2\quad(x\in\mathcal G).$$
\end{lem}
\begin{proof}
    It suffices to treat
    $0<\epsilon'\leqslant\min\lbrace1/16,\omega_{n-2}/(160\cdot8^{n-2})\rbrace$.
    Choose $J_-\geqslant1$ so that $10^{J_--1}\geqslant4K$, and set
    $$R=\exp\left(J_-H+\frac{\epsilon}{2}J_-(J_-+1)\right).$$
    In this proof, $C$ denotes a constant depending only on
    $n,M,\Lambda,K,J_-$; it is independent of $J_+,\eta,\delta,r$ and $b$.
    We will choose $J_+$ large and $\eta,\delta,r$ small at the end.

    Let $B_-=B_{s_-}(z_-)$ be the ancestor at generation $j_*-J_-$,
    and let $\mathcal U$ be its descendant partition stopped at generation
    $j_*+J_+$ or at earlier leaves. The admissible radius condition gives
    $s_-\leqslant Rs_*$. The child of $B_-$ on the selected branch has radius
    at least $10^{J_--1}s_*\geqslant4Ks_*$. Since its fivefold dilation is
    contained in $B_-$ and $z_*$ belongs to this child,
    $$B_{16Ks_*}(z_*)\subset B_-.$$
    Write
    $$V_B=\operatorname{vol}_{\mathcal T}(B\cap\mathcal T),\qquad
    E_B=s_B^{n-2}\theta_L(z_B,s_B),\qquad
    V_*=V_{B_*},\quad V_-=V_{B_-}.$$
    The graph bounds give
    $$V_-\leqslant C(n)R^{n-2}s_*^{n-2},\qquad
    \left\vert\frac{\omega_{n-2}s_*^{n-2}}{V_*}-1\right\vert
       \leqslant C(n)\delta^2,$$
    and hence
    \begin{equation}\label{eq: lower bound for v_* in lemma for test function}
        v_*:=V_*/V_-\geqslant c(n)R^{-(n-2)}.
    \end{equation}
    Every $B\in\mathcal U$ has radius at most $hs_*$, where
    $$h=\max\left\lbrace R10^{-(J_-+J_+)},r^{1/4}\right\rbrace.$$
    Indeed, a ball at generation $j_*+J_+$ satisfies
    $s_B\leqslant10^{-(J_-+J_+)}s_-$, whereas an earlier leaf satisfies
    $s_B/s_*\leqslant\sqrt r/s_*\leqslant r^{1/4}$.

    Put $m_B=\mathbf M(B)/\mathbf M(B_-)$, $l_B=E_B/E_{B_-}$,
    and $v_B=V_B/V_-$. The cost bound and
    Proposition~\ref{prop: estimates for total cost} give
    \begin{equation}\label{eq: selected window fractions}
        \sum_{B\in\mathcal U}\vert m_B-v_B\vert\leqslant2\sqrt\eta,\qquad
        \sum_{B\in\mathcal U}\vert l_B-v_B\vert\leqslant4\sqrt\eta,\qquad
        0\leqslant1-\sum_{B\in\mathcal U}l_B\leqslant\eta.
    \end{equation}
    By monotonicity under refinement, the same estimates hold for the
    intermediate partition containing $B_*$. Taking
    $\sqrt\eta\leqslant v_*/16$, we obtain
    \begin{align}
        \left\vert\frac{E_{B_-}}{bV_-}-1\right\vert
          &\leqslant16v_*^{-1}\sqrt\eta+C(n)\delta^2,
          &E_{B_-}&\leqslant Cbs_*^{n-2},\nonumber\\
        \left\vert\frac{\mathbf M(B_-)/V_-}{\mathbf M(B_*)/V_*}-1\right\vert
          &\leqslant4v_*^{-1}\sqrt\eta.
          \label{eq: selected ancestor densities}
    \end{align}
    Positive mass implies that $B_*$ contains a retained point $x$ with
    $\mathfrak r_x\leqslant r^2$. Thus
    $\mathfrak r_{z_*}\leqslant r^2+C\delta s_*\leqslant2s_*$, and similarly
    for $B_-$. The gap estimate in Theorem~\ref{thm: local best planes}
    therefore applies to both balls. On $B_*$ it yields
    \begin{align*}
        cs_*^{n-2}\Vert\pi_{z_*,s_*}-\pi_{z_-,s_-}\Vert^2
        &\leqslant\int_{B_*}\vert\pi_{z_-,s_-}\nabla u\vert^2\dif y-E_{B_*}
        \leqslant\eta E_{B_-},\\
        \Vert\pi_{z_*,s_*}-\pi_{z_-,s_-}\Vert^2&\leqslant Cb\eta.
    \end{align*}
    The middle inequality follows by completing $B_*$ to the intermediate
    descendant partition and using the nonnegativity of all its excesses.
    Expanding the corresponding excess on $B_-$ now gives
    \begin{equation}\label{eq: selected fixed plane loss}
    \begin{aligned}
        &\int_{B_-\setminus\bigcup_{B\in\mathcal U}B}
                      \vert\pi_{z_*,s_*}\nabla u\vert^2\dif y
        +\sum_{B\in\mathcal U}
             \left(\int_B\vert\pi_{z_*,s_*}\nabla u\vert^2\dif y-E_B\right)\\
        &\quad\leqslant\eta E_{B_-}
             +Cs_-^{n-2}\Vert\pi_{z_*,s_*}-\pi_{z_-,s_-}\Vert^2
        \leqslant Cb\eta s_*^{n-2}.
    \end{aligned}
    \end{equation}
    Both terms on the first line are nonnegative. Consequently,
    \begin{gather}
        \int_{B_-}\vert\pi_{z_*,s_*}\nabla u\vert^2\dif y
                \leqslant Cbs_*^{n-2},\qquad
        \int_{B_-}\vert\nabla u\vert^2\dif y\leqslant Cs_*^{n-2},
            \label{eq: selected ancestor energy}\\
        \sum_{B\in\mathcal U}
          \left\vert b^{-1}\int_B\vert\pi_{z_*,s_*}\nabla u\vert^2\dif y-V_B\right\vert
             \leqslant C(\sqrt\eta+\delta^2)s_*^{n-2},
            \label{eq: selected energy fractions}\\
        \sum_{B\in\mathcal U}
          \left\vert\frac{\mathbf M(B)}{\mathbf M(B_*)/V_*}-V_B\right\vert
             \leqslant C\sqrt\eta s_*^{n-2}.
            \label{eq: selected mass fractions}
    \end{gather}
    The second bound in \eqref{eq: selected ancestor energy} follows from
    monotonicity and the original total energy bound.

    We also need the signed mixed averages, including balls of zero mass.
    If $Q$ is a nonnegative symmetric matrix, $\lambda_1\geqslant\cdots\geqslant\lambda_n$
    are its eigenvalues and $\Pi$ is the projection onto an $(n-2)$-plane, then
    \begin{equation}\label{eq: mixed excess without spectral gap}
        \Vert\Pi Q(\Id-\Pi)\Vert^2
        \leqslant2\operatorname{tr}Q
             \left(\operatorname{tr}(\Pi Q)-\sum_{i=3}^n\lambda_i\right).
    \end{equation}
    To see this, write $Q-\lambda_3\Id=Q_+-Q_-$ for its positive and negative
    parts. Since $Q_\pm^2\leqslant(\operatorname{tr}Q)Q_\pm$, the left side is at most
    $$2\operatorname{tr}Q\left(\operatorname{tr}(\Pi Q_+)
        +\operatorname{tr}((\Id-\Pi)Q_-)\right)
      =2\operatorname{tr}Q\left(\operatorname{tr}(\Pi Q)-\sum_{i=3}^n\lambda_i\right).$$
    Apply this to $Q_B=\int_B(\dif u)^*\dif u$ and $\Pi=\pi_{z_*,s_*}$.
    Its minimum trace is $E_B$, whether or not $B$ has positive mass.
    By Cauchy--Schwarz, \eqref{eq: selected fixed plane loss} and
    \eqref{eq: selected ancestor energy},
    \begin{equation}\label{eq: selected mixed averages}
        \sum_{B\in\mathcal U}\Vert\pi_{z_*,s_*}Q_B\pi_{z_*,s_*}^{\perp}\Vert
        \leqslant
        \left(2\int_{B_-}\vert\nabla u\vert^2\dif y
        \sum_{B\in\mathcal U}\left(\int_B\vert\pi_{z_*,s_*}\nabla u\vert^2\dif y-E_B\right)\right)^{1/2}
        \leqslant C\sqrt{b\eta}\,s_*^{n-2}.
    \end{equation}

    The plane-angle bound in Theorem~\ref{thm: local best planes} makes
    $\mathcal T$ a graph over $z_*+L_{z_*,s_*}$, with slope at most
    $C(n,M,\Lambda)\sqrt\delta$. Its projection Jacobian satisfies
    $$\dif\operatorname{vol}_{\mathcal T}=J\dif\Hau^{n-2},\qquad
       1\leqslant J\leqslant1+C(n,M,\Lambda)\delta.$$
    The buffer $B_{16Ks_*}(z_*)\subset B_-$ ensures that this graph covers the
    projected domains used below. It also ensures that every graph point
    whose projection lies in $B_{2Ks_*}(\pi_{z_*,s_*}z_*)\cap L_{z_*,s_*}$
    belongs to $B_-$. Thus center tests in this domain use the full measure
    $\mu$, without restricting it to $B_-$.

    For $\varphi\in C_c^1(B_{2Ks_*}(z_*))$, replace its values on each
    $B=B_{s_B}(z_B)\in\mathcal U$ by its value at
    $z_*+\pi_{z_*,s_*}(z_B-z_*)$. A contributing ball satisfies
    $\vert\pi_{z_*,s_*}(z_B-z_*)\vert\leqslant(2K+h)s_*$, so the error
    in the test value is at most
    $$C(h+\sqrt\delta)s_*\Vert\nabla\varphi\Vert_{L^\infty}
        \leqslant C(h+\sqrt\delta)\Vert\varphi\Vert_{C^1_{s_*}}.$$
    For a center test $\phi$ in the corresponding projected ball, replacing
    $\phi(\pi_{z_*,s_*}x)$ by $\phi(\pi_{z_*,s_*}z_B)$ costs at most
    $h\Vert\phi\Vert_{C^1_{s_*}}$. The area formula costs at most
    $C\delta s_*^{n-2}\Vert\phi\Vert_{L^\infty}$, and the same bound holds
    for the restriction of a physical test to the affine plane.
    Equations~\eqref{eq: selected fixed plane loss}--\eqref{eq: selected mixed averages}
    therefore give
    \begin{align}
        &\left\vert\frac{1}{bs_*^{n-2}}\int\varphi\vert\pi_{z_*,s_*}\nabla u\vert^2\dif y
              -\frac{1}{s_*^{n-2}}\int_{z_*+L_{z_*,s_*}}\varphi\dif\Hau^{n-2}\right\vert
           \leqslant C(h+\sqrt\eta+\sqrt\delta)\Vert\varphi\Vert_{C^1_{s_*}},
           \label{eq: physical energy before recentering}\\
        &\max_{\substack{e\in L_{z_*,s_*},\ e'\in L_{z_*,s_*}^{\perp}\\
                          \vert e\vert=\vert e'\vert=1}}
          \frac{1}{\sqrt b\,s_*^{n-2}}
          \left\vert\int\varphi\langle\nabla_eu,\nabla_{e'}u\rangle\dif y\right\vert
           \leqslant C(h+\sqrt\eta+\sqrt\delta)\Vert\varphi\Vert_{C^1_{s_*}},
           \label{eq: mixed tests before recentering}\\
        &\frac{1}{s_*^{n-2}}\left\vert\int\phi\dif\mu
                     -\int_{L_{z_*,s_*}}\phi\dif\Hau^{n-2}\right\vert
           \leqslant C(h+\sqrt\eta+\delta)\Vert\phi\Vert_{C^1_{s_*}}.
           \label{eq: center tests before recentering}
    \end{align}
    For completeness, the mixed integral on the omitted set is bounded by
    $$\left(\int_{B_-\setminus\bigcup\mathcal U}\vert\pi_{z_*,s_*}\nabla u\vert^2\dif y
          \int_{B_-}\vert\nabla u\vert^2\dif y\right)^{1/2}
      \leqslant C\sqrt{b\eta}\,s_*^{n-2};$$
    the error from changing test values is bounded by
    $C\sqrt b\,s_*^{n-2}(h+\sqrt\delta)\Vert\varphi\Vert_{C^1_{s_*}}$.
    These estimates and \eqref{eq: selected mixed averages} prove
    \eqref{eq: mixed tests before recentering} without a gap assumption on
    the finest balls.

    Distance to $\mathcal T$ is at most $hs_*$ on each finest ball, and
    at most $2Ks_*$ on the omitted part of $B_{2Ks_*}(z_*)$. Consequently,
    \begin{equation}\label{eq: moment before recentering}
    \begin{aligned}
        \frac{1}{bs_*^n}\int_{B_{2Ks_*}(z_*)}
                   \dist(y,\mathcal T)^2\vert\pi_{z_*,s_*}\nabla u\vert^2\dif y
        &\leqslant\frac{h^2}{bs_*^{n-2}}
                   \int_{B_-}\vert\pi_{z_*,s_*}\nabla u\vert^2\dif y\\
        &\quad+\frac{4K^2}{bs_*^{n-2}}
                   \int_{B_-\setminus\bigcup\mathcal U}\vert\pi_{z_*,s_*}\nabla u\vert^2\dif y
        \leqslant C(h^2+\eta).
    \end{aligned}
    \end{equation}

    Fix $C_0=C_0(n,M,\Lambda,K,J_-)\geqslant1$ larger than the constants
    in the preceding estimates and their sum, including the affine-plane
    comparison below, and large enough that
    $\sqrt\eta\leqslant v_*/16$ follows from the following choices. Take
    $$R10^{-(J_-+J_+)}\leqslant\frac{\epsilon'}{4C_0},\qquad
      0<\eta,\delta\leqslant\frac{(\epsilon')^2}{16C_0^2},\qquad
      r\leqslant\left(\frac{\epsilon'}{4C_0}\right)^4.$$
    Then
    $$C_0(h+\sqrt\eta+\sqrt\delta)\leqslant\frac34\epsilon',\qquad
      C_0(h^2+\eta)\leqslant\frac{(\epsilon')^2}{8C_0}\leqslant\epsilon'.$$

    To retain enough original centers near $z_*$, choose a plane cutoff
    equal to one on $B_{s_*/8}(\pi_{z_*,s_*}z_*)$, supported in
    $B_{s_*/5}(\pi_{z_*,s_*}z_*)$, with $C^1_{s_*}$ norm at most $40$.
    The center test gives mass at least
    $$s_*^{n-2}\left(\omega_{n-2}8^{-(n-2)}-40\epsilon'\right)
        \geqslant\frac34\omega_{n-2}8^{-(n-2)}s_*^{n-2}$$
    on its support. The corresponding graph points belong to
    $B_{s_*/4}(z_*)\subset B_*$. Proposition~\ref{prop: choice of admissible centers}
    was arranged with a nonadmissible mass fraction at most
    $\kappa_n=(1000\cdot8^{n-2})^{-1}$, so their $\mu$-mass is at most
    $$\kappa_n V_*\leqslant
       \frac{2\omega_{n-2}}{1000\cdot8^{n-2}}s_*^{n-2}.$$
    Projection is one-to-one on $\mathcal T$. The admissible retained
    centers in $B_{s_*/4}(z_*)$ therefore form a set $\mathcal G$ satisfying
    $$\mu(\pi_{z_*,s_*}\mathcal G)
          \geqslant\frac{\omega_{n-2}}{4\cdot8^{n-2}}s_*^{n-2}.$$
    Choose any $x^0\in\mathcal G$. Then
    $$\mathcal G\subset B_{s_*/2}(x^0),\qquad
      \mathfrak r_x\leqslant r^2\ (x\in\mathcal G),\qquad
      B_{Ks_*}(x^0)\subset B_{2Ks_*}(z_*).$$
    The analogous inclusion holds for the projected test domains. Finally,
    the normal separation of the two parallel affine planes is at most
    $$\vert\pi_{z_*,s_*}^{\perp}(x^0-z_*)\vert
          \leqslant C\sqrt\delta\,s_*.$$
    The fundamental theorem of calculus in this normal direction gives
    $$s_*^{2-n}\left\vert\int_{z_*+L_{z_*,s_*}}\varphi\dif\Hau^{n-2}
                     -\int_{x^0+L_{z_*,s_*}}\varphi\dif\Hau^{n-2}\right\vert
          \leqslant C\sqrt\delta\Vert\varphi\Vert_{C^1_{s_*}}.$$
    This constant was included in $C_0$. Restricting the preceding tests
    and moment to the smaller domains proves all the assertions.
\end{proof}

\section{Angular energy and centered moments}\label{s: angular energy and centered moments}

The tangential energy controls the error in the circle equation. We first make this error explicit, and then use the growth estimate from Section~\ref{s: selection of good centers} to control angular energy and centered second moments. All coordinates and radii in this section are the original ones.

\subsection{The circle equation}

Fix an $(n-2)$-plane $L$ and an orthonormal basis of $L^\perp$. Write an arbitrary position vector $y$ in orthogonal decomposition form $y = z+w$, where $z=\pi_Ly$ and $w=\pi_L^\perp y$; for the center $x$ write similarly  $z_x=\pi_Lx$, $w_x=\pi_L^\perp x$. Using $\alpha$ as the angular coordinate in $L^\perp$, the notation $e(\alpha)=(\cos\alpha,\sin\alpha)\in L^\perp$, and $t>0$ as the radial coordinate, one can define the \textit{circle energy}
\begin{equation}\label{eq: circle energy}
 \mathcal E_{\alpha,x}(z,t;L)
 =\frac1{2\pi}\int_0^{2\pi}
   \vert\p_\alpha u(z + w_x + te(\alpha))\vert^2\dif\alpha.
\end{equation}
Here $\p_\alpha u=t\nabla_{\alpha_{L^\perp}}u$ in \eqref{eq: circle energy} means the derivative with respect to coordinate $\alpha$, while $\alpha_{L^\perp}$ in Definition~\ref{def: partial energies} is a unit vector. 
Recall that the annular neighborhood is $A_t(x;L)=B_{3t/2}(x)\setminus B_{t/2}(x+L)$. When $x,L$ are fixed, we abbreviate the circle energy by
$\mathcal E_\alpha(z,t)$ and put
\[
 E(t)=\mathcal E_\alpha(z_x,t),\qquad
 T(t)=t^{2-n}\int_{A_t(x;L)}\vert\pi_L\nabla u\vert^2\dif y.
\]

\begin{prop}[Circle comparison]\label{prop: circle comparison}
Let $0<a<c$, and suppose $u$ is smooth in the annular neighborhoods $A_t(x;L)$, $a\leqslant t\leqslant c$, with 
\begin{equation}\label{eq: circle regularity assumption}
 t\vert\nabla u\vert\leqslant C_0\sqrt\delta.
\end{equation}
If $\delta$ is sufficiently small, depending on $n,M,C_0$, then
\begin{equation}\label{eq: circle green estimate}
 \begin{aligned}
 \sqrt{E(t)}
 &\leqslant (a/t)^{7/8}\sqrt{E(a)} +(t/c)^{7/8}\sqrt{E(c)}\\
 &\quad+C\int_a^c \min\left\{(\rho/t)^{7/8},(t/\rho)^{7/8}\right\} \sqrt{T(\rho)}\,\frac{\dif\rho}{\rho}, \qquad a\leqslant t\leqslant c.
 \end{aligned}
\end{equation}
Moreover, fix $D\geqslant1$. If \eqref{eq: circle regularity assumption} also holds in the balls of radius $t/8$ centered on the radius-$t$ circles with $\vert z-z_x\vert\leqslant Dt$, then
\begin{equation}\label{eq: circle translation estimate}
 \left\vert\sqrt{\mathcal E_\alpha(z,t)}-\sqrt{\mathcal E_\alpha(z_x,t)}\right\vert \leqslant C_D\left(t^{2-n}\int_{B_{(D+2)t}(x)} \vert\pi_L\nabla u\vert^2\dif y\right)^{1/2}.
\end{equation}
All the neighborhoods in these statements are assumed to be contained in $B_{10}$.
\end{prop}

\begin{proof}
The circle in $L^\perp$ with base point $z_x$ has distance $t/2$ from both boundaries of $A_t(x;L)$. We will use interior estimates on fixed smaller neighborhoods of this circle.

The sign convention used here in the weak harmonic map equation is $\Delta u=-A_u(du,du)$. One can extend the second fundamental form $A$ of $M^m \hookrightarrow \mathbb R^N$ to a tubular neighborhood of $M$ by tangent projection. Both the $L$-direction derivatives and the angular derivative $v=\p_ju$, $j\leqslant n-2$, and $v=V:=\p_\alpha u$ satisfy
\begin{equation}\label{eq: differentiated circle equation}
 \Delta v=-dA(u)[v](du,du)-2A(u)(Dv,du).
\end{equation}
For the angular derivative $V$, the extra first derivative terms cancel by skew symmetry. The coefficients on the right satisfy
\[
 \vert dA(u)[v](du,du)\vert\leqslant C\delta t^{-2}\vert v\vert,
 \qquad
 \vert2A(u)(Dv,du)\vert\leqslant C\sqrt\delta\,t^{-1}\vert Dv\vert.
\]
Testing \eqref{eq: differentiated circle equation} against $\chi^2v$
gives
\[
 \int\chi^2\vert Dv\vert^2 \leqslant C\int(t^{-2}\chi^2+\vert D\chi\vert^2)\vert v\vert^2.
\]
Differentiating on nested neighborhoods and applying interior Sobolev estimates yields, for $j\leqslant n-2$,
\begin{equation}\label{eq: tangential derivative estimate on circles}
 \Vert D^\ell\p_ju\Vert_{L^\infty} \leqslant 
 Ct^{-\ell-n/2} \Vert\p_ju\Vert_{L^2(A_t(x;L))}, \qquad \ell=0,1,2.
\end{equation}
The same estimate holds on the local balls in the second assertion.

Since $V$ is tangent to $M$ and $A$ is normal,
\[
 \langle V,\Delta V\rangle =-\langle V,dA(u)[V](du,du)\rangle \geqslant-C\vert V\vert^2\vert\nabla u\vert^2.
\]
Also, $\Delta_LV=\sum_{j=1}^{n-2}\p_\alpha\p_j(\p_ju)$, so
\begin{equation}\label{eq: tangential forcing on circles}
 \Vert t^2\Delta_LV\Vert_{L^2_\alpha}\leqslant C\sqrt{T(t)}.
\end{equation}
Here and below circle norms are calculated using the normalized length form $\dif\alpha/(2\pi)$.

Primes $(\cdot)'$ now denote differentiation with respect to the physical radius $t$. Expressing the Laplacian in $(z,t,\alpha)$ coordinates and using integration by
parts on the circle give
\begin{equation}\label{eq: exact circle identity}
 \begin{aligned}
 t^2E''+tE'
 &=2t^2\Vert V_t\Vert_2^2+2\Vert V_\alpha\Vert_2^2
   -2t^2\langle V,\Delta_LV\rangle
   +2t^2\langle V,\Delta V\rangle\\
 &\geqslant2t^2\Vert V_t\Vert_2^2
       +2(1-C\delta)E-2C\sqrt{E}\sqrt{T}.
 \end{aligned}
\end{equation}
We used the fact $\int_0^{2\pi}V\dif\alpha=0$ and hence $\Vert V_\alpha\Vert_2^2\geqslant E$. In particular, the integration for $\pi_L\nabla u$ in \eqref{eq: exact circle identity} cannot be omitted.

Set $\lambda=7/8$ and shrink $\delta$ so that $1-C\delta\geqslant\lambda^2$. To allow possible zeros of $E$, put $f_\eta=\sqrt{E+\eta^2}$. Since $(E')^2\leqslant4E\Vert V_t\Vert_2^2$,
\[
 \begin{aligned}
 t^2f_\eta''+tf_\eta'
 &=\frac{t^2E''+tE'}{2f_\eta} -\frac{t^2(E')^2}{4f_\eta^3}\\
 &\geqslant \frac{\eta^2t^2\Vert V_t\Vert_2^2}{f_\eta^3} +\lambda^2(f_\eta-\eta)-C\sqrt T.
 \end{aligned}
\]
Thus
\begin{equation}\label{eq: square root circle inequality}
 (t^2\p_t^2+t\p_t-\lambda^2)(f_\eta-\eta)\geqslant-C\sqrt T, \qquad 0\leqslant\sqrt E-(f_\eta-\eta)\leqslant\eta.
\end{equation}
The kernel
\[
 K_\lambda(t,\rho)=\frac1{2\lambda} \min\{(\rho/t)^\lambda,(t/\rho)^\lambda\}
\]
solves the homogeneous equation ($(t^2\p_t^2+t\p_t-\lambda^2)K_{\lambda}=0$) away from $t=\rho$, and $t\p_tK_\lambda$ jumps from $1/2$ to $-1/2$ there. Consequently,
\[
 (-t^2\p_t^2-t\p_t+\lambda^2)
 \int_a^cK_\lambda(t,\rho)\sqrt{T(\rho)}
                     \frac{\dif\rho}{\rho}
 =\sqrt{T(t)}.
\]
Adding the two homogeneous endpoint functions gives the supersolution
\[
 (a/t)^\lambda[f_\eta(a)-\eta] +(t/c)^\lambda[f_\eta(c)-\eta] +C\int_a^cK_\lambda(t,\rho)\sqrt{T(\rho)} \frac{\dif\rho}{\rho}.
\]
It lies above $f_\eta-\eta$ at both endpoints. Applying the maximum principle and then letting $\eta\downarrow0$ give \eqref{eq: circle green estimate}.

Finally, integrate $\p_jV=\p_\alpha\p_ju$ along the segment from $z_x$ to $z$. The local derivative estimate and the inclusion of the required balls in $B_{(D+2)t}(x)$ give
\[
 \begin{aligned}
 \left\vert\sqrt{\mathcal E_\alpha(z,t)}
              -\sqrt{\mathcal E_\alpha(z_x,t)}\right\vert
 &\leqslant
   \Vert V(z,t,\cdot)-V(z_x,t,\cdot)\Vert_{L^2_\alpha}\\
 &\leqslant C_Dt^{1-n/2}
       \Vert\pi_L\nabla u\Vert_{L^2(B_{(D+2)t}(x))},
 \end{aligned}
\]
which is \eqref{eq: circle translation estimate}.
\end{proof}

\subsection{Angular energy growth at the selected scale}

For the rest of this section, take the selected ball $B_{s_*}(z_*)$ and admissible set $\mathcal G$ from Section~\ref{s: selection of good centers}. Set
\[
 L=L_{z_*,s_*},\qquad
 b=\frac{\theta_L(z_*,s_*)}{\omega_{n-2}},
 \qquad \omega_{n-2}=\Hau^{n-2}(B_1^{n-2}).
\]
In particular, $r^{1/4}\leqslant s_*\leqslant r^{1/6}$ and $\mathfrak r_x\leqslant r^2$ for $x\in\mathcal G$.

\begin{lem}\label{lem: angular growth at selected scale}
Fix $D\geqslant1$. There exist $\delta_{\rm ang}(D),r_{\rm ang}(D)>0$, depending only on $n,M,\Lambda,D$, such that the following holds.
If
\[
 0<\delta\leqslant\delta_{\rm ang}(D),\qquad
 0<r\leqslant r_{\rm ang}(D),\qquad
 b\geqslant\delta r^{1/64},
\]
then, for every $x\in\mathcal G$,
\begin{equation}\label{eq: selected angular growth}
 \sup_{\vert z-z_x\vert\leqslant Dt}
       \mathcal E_{\alpha,x}(z,t;L)
 \leqslant C_Db
       \max\{(t/s_*)^{1/2},(s_*/t)^{1/2}\},
 \qquad s_*r^{1/28}\leqslant t\leqslant s_*r^{-1/28}.
\end{equation}
We will also use the following bound, which does not require the lower bound for $b$:
\begin{equation}\label{eq: active fixed-plane moment}
 q^{-n}\int_{B_q(x)}
    \vert\pi_L^\perp(y-x)\vert^2\vert\nabla u(y)\vert^2\dif y
 \leqslant C\delta,
 \qquad 0<q\leqslant1/100,\quad\mathfrak r_x\leqslant q.
\end{equation}
\end{lem}
\begin{proof}
The best-plane inequality in Theorem~\ref{thm: local best planes} and the annular bound for $L_{\mathcal A}$ imply
\[
 \Vert\pi_L-\pi_{L_{\mathcal A}}\Vert^2
 \leqslant C\theta(z_*,s_*;L_{\mathcal A})\leqslant C\delta.
\]
For $x\in\mathcal G$ and $\mathfrak r_x\leqslant q\leqslant1/100$, the same annular bound and ordinary monotonicity 
therefore give
\begin{equation}\label{eq: active fixed-plane tangential bound}
 \begin{aligned}
 q^{2-n}\int_{B_{2q}(x)}\vert\pi_L\nabla u\vert^2\dif y
 &\leqslant
  2q^{2-n}\int_{B_{2q}(x)}
               \vert\pi_{L_{\mathcal A}}\nabla u\vert^2\dif y\\
 &\quad+
  2\Vert\pi_L-\pi_{L_{\mathcal A}}\Vert^2
       q^{2-n}\int_{B_{2q}(x)}\vert\nabla u\vert^2\dif y
 \leqslant C\delta.
 \end{aligned}
\end{equation}

To prove \eqref{eq: active fixed-plane moment}, write
$Y=y-x$, $v=\pi_LY$, $w=\pi_L^\perp Y$, and $e=\vert\nabla u\vert^2$. Choose $0\leqslant\eta_0\leqslant1$, which is equal to one on $[0,1]$ and zero on $[4,\infty)$, and set
$\eta(a)=\int_a^4\eta_0(v)\dif v$. The stationarity equation with
$X(y)=\eta(\vert Y\vert^2/q^2)w$ gives
\[
 q^{-2}\int\eta_0\vert w\vert^2e\dif y
 =\int\eta\vert\pi_L\nabla u\vert^2\dif y +2q^{-2}\int\eta_0\langle du(Y),du(w)\rangle\dif y.
\]
Here the trace in the two normal directions is
$2\vert\pi_L\nabla u\vert^2$. Since $du(w)=du(Y)-du(v)$,
\[
 2\langle du(Y),du(w)\rangle
 \leqslant3\vert du(Y)\vert^2+\vert du(v)\vert^2,
 \qquad
 \vert du(v)\vert^2\leqslant4q^2\vert\pi_L\nabla u\vert^2
       \quad\hbox{on }B_{2q}(x).
\]
Using \eqref{eq: active fixed-plane tangential bound} and the full-ball radial estimate \eqref{eq: equivalent condition for annular regions} at radius $2q$, we obtain
\[
 \begin{aligned}
 q^{-n}\int_{B_q(x)}\vert w\vert^2e\dif y
 &\leqslant
   8q^{2-n}\int_{B_{2q}(x)}\vert\pi_L\nabla u\vert^2\dif y
   +3q^{-n}\int_{B_{2q}(x)}\vert du(Y)\vert^2\dif y\\
 &\leqslant C\delta.
 \end{aligned}
\]
This estimate includes the part of the ball inside the $B_{\mathfrak{r_x}}(x)$.

Consider now
\begin{equation}\label{eq: selected regular circle interval}
 s_*r^{1/14}\leqslant t\leqslant s_*r^{-1/14}.
\end{equation}
On this interval,
\[
 t\leqslant r^{2/21},\qquad
 \mathfrak r_x/t\leqslant r^{47/28}.
\]
Take $r_{\rm ang}(D)\leqslant1/16$ small enough such that
$(D+2)r_{\rm ang}(D)^{2/21}\leqslant1/100$. If $y\in A_t(x;L)$, or if $y$ belongs to a radius-$t$ circle
with $\vert z-z_x\vert\leqslant Dt$, then $B_{t/4}(y)\subset B_{(D+2)t}(x)$ and the normal coordinate
on $B_{t/4}(y)$ has length at least $t/4$. Hence
\[
 t^{2-n}\int_{B_{t/4}(y)}\vert\nabla u\vert^2
 \leqslant Ct^{-n}\int_{B_{(D+2)t}(x)}
              \vert\pi_L^\perp(y'-x)\vert^2
              \vert\nabla u(y')\vert^2\dif y'
 \leqslant C_D\delta.
\]
After possibly shrinking $\delta_{\rm ang}(D)$, the $\epsilon$-regularity gives
\begin{equation}\label{eq: selected circle regularity}
 t^{j+1}\vert\nabla^{j+1}u\vert\leqslant C_{D,j}\sqrt\delta,
 \qquad j\geqslant0,
\end{equation}
in the neighborhoods used in Proposition~\ref{prop: circle comparison}. In particular, both endpoint angular energies are at most $C\delta$.

The interval \eqref{eq: selected regular circle interval} lies in $[s_*r^{1/12},s_*r^{-1/12}]$. Since $A_t(x;L)\subset B_{2t}(x)$,
applying Lemma~\ref{lem: growth control wrt L*}, changing its exponent $1/8$ to $1/2$, gives
\[
 T(t)\leqslant Cb \max\{(t/s_*)^{1/2},(s_*/t)^{1/2}\}.
\]
We take $r_{\rm ang}(D)$ below the growth thresholds at 
$2$ and $D+2$. For every $t>0$,
\[
 \begin{aligned}
 &\int_0^\infty
    \min\{(\rho/t)^{7/8},(t/\rho)^{7/8}\} \max\{(\rho/s_*)^{1/4},(s_*/\rho)^{1/4}\} \frac{\dif\rho}{\rho}\\
 &\qquad\leqslant
    \max\{(t/s_*)^{1/4},(s_*/t)^{1/4}\} \left[\int_0^t(\rho/t)^{5/8}\frac{\dif\rho}{\rho} +\int_t^\infty(t/\rho)^{5/8}\frac{\dif\rho}{\rho}\right]\\
 &\qquad=\frac{16}{5}\max\{(t/s_*)^{1/4},(s_*/t)^{1/4}\}.
 \end{aligned}
\]
The ODE comparison principle
with endpoints $a=s_*r^{1/14}$ and $c=s_*r^{-1/14}$ therefore gives
\begin{equation}\label{eq: selected angular endpoint bound}
 \begin{aligned}
 \mathcal E_\alpha(z_x,t)
 &\leqslant C\delta
       \left[(s_*r^{1/14}/t)^{7/4}
                         +(tr^{1/14}/s_*)^{7/4}\right]\\
 &\quad+Cb\max\{(t/s_*)^{1/2},(s_*/t)^{1/2}\}.
 \end{aligned}
\end{equation}
For $s_*r^{1/28}\leqslant t\leqslant s_*r^{-1/28}$, the endpoint contribution is bounded by
\[
 2C\delta r^{1/16}\leqslant2C\delta r^{1/64}\leqslant2Cb.
\]
Finally, \eqref{eq: circle translation estimate} and the ball growth bound at 
$D+2$ give \eqref{eq: selected angular growth}.
\end{proof}

\subsection{Centered second moments}

Choose a nonnegative radial function $\zeta\in C_c^\infty(B_2^{n-2})$ with $\int_L\zeta=1$ and $\inf_{B_1^{n-2}}\zeta>0$. Let
$\phi_0=\eta_0^2$ be a smooth nonincreasing cutoff function, which is equal to one
on $[0,1]$ and zero on $[2,\infty)$. Put
\[
 \zeta_t(z)=t^{2-n}\zeta(z/t),\qquad g_t(w)=\vert w\vert^2\phi_0(\vert w\vert/t),
\]
and define
\begin{equation}\label{eq: centered moment definition}
 \mathcal M(x,t)=t^{-2}\int \zeta_t(z-z_x)g_t(w-w_x)\vert\nabla u(z+w)\vert^2 \dif z\dif w.
\end{equation}

\begin{prop}\label{prop: centered moment bound}
Assume that the hypotheses of Lemma~\ref{lem: angular growth at selected scale} hold and $D\geqslant32$ holds and $r\leqslant2^{-672}$. Then
\begin{equation}\label{eq: centered moment growth}
 \mathcal M(x,t)\leqslant Cb\max\{t/s_*,s_*/t\}, \qquad x\in\mathcal G,\quad s_*r^{1/32}\leqslant t\leqslant s_*r^{-1/32}.
\end{equation}
The constant depends only on $n,M,\Lambda$ and the fixed cutoff functions.
\end{prop}
\begin{proof}
Writing $\rho=\vert w\vert$, applying the identity $g_t'=2\rho\eta_0^2+2\rho^2t^{-1}\eta_0\eta_0'$ gives
\begin{equation}\label{eq: centered cutoff bounds}
 0\leqslant g_t\leqslant Ct^2,\qquad \vert Dg_t\vert^2\leqslant Cg_t,\qquad g_{2t}\geqslant g_t.
\end{equation}
The support in \eqref{eq: centered moment definition} is contained in $B_{3t}(x)$. Thus \eqref{eq: active fixed-plane moment} gives
\begin{equation}\label{eq: initial centered moment bound}
 \mathcal M(x,t) \leqslant Ct^{-n}\int_{B_{3t}(x)} \vert\pi_L^\perp(y-x)\vert^2\vert\nabla u\vert^2\dif y \leqslant C\delta,
\end{equation}
whenever $\mathfrak r_x\leqslant3t\leqslant1/100$. This includes every scale used below: the largest is
$8s_*r^{-1/32}$, and $24s_*r^{-1/32}\leqslant24r^{13/96}\leqslant1/100$
by the choice of $r_{\rm ang}(32)$. At the smallest scale,
\[
 \frac{\mathfrak r_x}{s_*r^{1/32}/2} \leqslant2r^{55/32}\leqslant1.
\]

Write
$e=\vert\nabla u\vert^2$, $e_L=\vert\pi_L\nabla u\vert^2$, $G_{ij}=\langle\p_iu,\p_ju\rangle$, and
$S_{ij}=e\delta_{ij}-2G_{ij}$. Denote tangential indices by $i,j\leqslant n-2$ and normal indices by $a,b>n-2$. For any smooth compactly supported normal cutoff function $g=g(w-w_x)$, the stationarity equation gives, in distributions in the $z$-variable,
\begin{equation}\label{eq: tangential stress identity}
 \p_j\int ge\dif w
 =2\sum_i\p_i\int gG_{ji}\dif w -2\sum_a\int g_aG_{ja}\dif w.
\end{equation}
Differentiating it once more and using
$2\sum_j\p_jG_{ja}=\sum_b\p_bS_{ba}$ gives
\begin{equation}\label{eq: double stress identity}
 \Delta_L\int ge\dif w
 =2\sum_{j,i}\p_{ji}\int gG_{ji}\dif w +\sum_{a,b}\int g_{ab}S_{ab}\dif w.
\end{equation}
For a radial function $g=g(\rho)$, where $\rho=\vert w-w_x\vert$, the normal Hessian has eigenvalues $g''$ and $g'/\rho$, so
\begin{equation}\label{eq: radial stress contraction}
 \sum_{a,b}g_{ab}S_{ab}
 =(g''+g'/\rho)e_L
   +(g'/\rho-g'')
                 \left(\vert u_\rho\vert^2-\rho^{-2}\vert u_\alpha\vert^2\right).
\end{equation}
We also test the stationarity equation with
$X=\chi(z)h(\rho)(w-w_x)$. If $\psi=-\rho h'\geqslant0$, this gives
\begin{equation}\label{eq: radial stress identity}
 \begin{aligned}
 \int\chi\psi\vert u_\rho\vert^2
 &=\int\chi\psi (e_L+\rho^{-2}\vert u_\alpha\vert^2) -2\int\chi h e_L\\
 &\quad+2\int h \langle du(\nabla\chi),du(w-w_x)\rangle.
 \end{aligned}
\end{equation}
The integrals here are with respect to $\dif y$. The test field is smooth at $\rho=0$ when $h$ is constant near zero.

We compare the two cutoff functions in $\mathcal M(x,2t)$ and $\mathcal M(x,t)$ separately. Define
\[
 Z(z)=-(z-z_x)\int_t^{2t}\zeta_a(z-z_x)\frac{\dif a}{a}.
\]
Then
\[
 \operatorname{div}Z=\zeta_{2t}(z-z_x)-\zeta_t(z-z_x),\qquad \vert Z\vert\leqslant Ct^{3-n},\qquad \vert DZ\vert\leqslant Ct^{2-n}.
\]
Testing \eqref{eq: tangential stress identity} with $Z$, and using $\vert G_{ji}\vert\leqslant e_L$ and $\vert Dg_t\vert^2\leqslant Cg_t$, gives
\begin{equation}\label{eq: change of centered base cutoff}
 \begin{aligned}
 &\left\vert\int(\zeta_{2t}-\zeta_t)g_te\dif y\right\vert\\
 &\quad\leqslant Ct^{4-n}\int_{B_{16t}(x)}e_L
       +Ct^{3-n}
          \left(\int_{B_{16t}(x)}e_L\right)^{1/2}
          \left(\int_{B_{16t}(x)}g_te\right)^{1/2}\\
 &\quad\leqslant Ct^2
      \left[
       t^{2-n}\int_{B_{16t}(x)}e_L
       +\left(t^{2-n}\int_{B_{16t}(x)}e_L\right)^{1/2}
                       \mathcal M(x,16t)^{1/2}
      \right].
 \end{aligned}
\end{equation}
The centers of the cutoffs have been suppressed in this display. For its last step, use $\zeta_{16t}(z-z_x)\geqslant c(16t)^{2-n}$ on $\vert z-z_x\vert\leqslant16t$ and $g_t(w-w_x)\leqslant g_{16t}(w-w_x)$.

The difference $g_{2t}-g_t$ is nonnegative, bounded by $Ct^2$, and supported on $t\leqslant\rho\leqslant4t$. Choose $\chi=1$ on the support of $\zeta_{2t}(\cdot-z_x)$, supported in $\vert z-z_x\vert<8t$, with
$0\leqslant\chi\leqslant1$ and $\vert D\chi\vert\leqslant C/t$. Choose a nonincreasing function $h\geqslant0$, which is constant below $t/2$ and
zero above $8t$, such that $h+\psi\leqslant C$ and $\psi=-\rho h'\geqslant c$ on $[t,4t]$. On these supports, $\zeta_{16t}\geqslant c(16t)^{2-n}$ and
$g_{16t}(w-w_x)=\vert w-w_x\vert^2$. Hence
\begin{equation}\label{eq: mixed centered moment estimate}
 t^{2-n}\left\vert\int h \langle du(\nabla\chi),du(w-w_x)\rangle\right\vert 
 \leqslant C \left(t^{2-n}\int_{B_{16t}(x)}e_L\right)^{1/2} \mathcal M(x,16t)^{1/2}.
\end{equation}
The angular term is bounded by integration in polar coordinates:
\[
 \begin{aligned}
 t^{2-n}\int\chi\psi\rho^{-2}\vert u_\alpha\vert^2
 &\leqslant C\int_{t/2}^{8t}
       \sup_{\vert z-z_x\vert\leqslant16t}
             \mathcal E_{\alpha,x}(z,\rho;L)\frac{\dif\rho}{\rho}\\
 &\leqslant C
       \sup_{\substack{\vert z-z_x\vert\leqslant16t\\
                         t/2\leqslant\rho\leqslant16t}}
             \mathcal E_{\alpha,x}(z,\rho;L).
 \end{aligned}
\]
In \eqref{eq: radial stress identity}, one can discard the nonpositive term $-2\int\chi h e_L\leqslant0$. Combining the normal-cutoff estimate
with \eqref{eq: change of centered base cutoff}, dividing by
$4t^2$, and using
$C\sqrt{AB}\leqslant B/32+8C^2A$, we obtain
\begin{equation}\label{eq: centered two scale inequality}
 \begin{aligned}
 \mathcal M(x,2t)
 &\leqslant\frac14\mathcal M(x,t) +\frac1{32}\mathcal M(x,16t)\\
 &\quad+C\left[ t^{2-n}\int_{B_{16t}(x)}e_L +\sup_{\substack{\vert z-z_x\vert\leqslant16t\\
                         t/2\leqslant\rho\leqslant16t}}
                  \mathcal E_{\alpha,x}(z,\rho;L)\right].
 \end{aligned}
\end{equation}
The coefficient $1/4$ comes from the normalization by $(2t)^{-2}$.

For a fixed $x\in\mathcal G$, put
\[
 I=[s_*r^{1/32},s_*r^{-1/32}],\qquad
 \nu(t)=\min\{t/s_*,s_*/t\},\qquad
 K=\sup_{t\in I}\nu(t)\mathcal M(x,t).
\]
This supremum is finite by \eqref{eq: initial centered moment bound}. Apply \eqref{eq: centered two scale inequality} with its radius replaced by $t/2$. The source circles lie in
\[
 [s_*r^{1/32}/4,8s_*r^{-1/32}]
       \subset[s_*r^{1/28},s_*r^{-1/28}],
 \qquad 8r^{1/224}\leqslant1.
\]
We select $D=32$. The ball-growth estimate and \eqref{eq: selected angular growth} therefore bound the source by $Cb\nu(t)^{-1/2}$. Moreover,
\[
 \nu(t)\leqslant2\nu(t/2),\qquad
 \nu(t)\leqslant8\nu(8t),\qquad
 \nu(t)b\nu(t)^{-1/2}\leqslant b.
\]
If $t/2\notin I$ or $8t\notin I$, then one respectively has $t/s_*\leqslant2r^{1/32}$ or $t/s_*\geqslant r^{-1/32}/8$. The corresponding weighted endpoint term is therefore at most $C\delta r^{1/32}$ by \eqref{eq: initial centered moment bound}. Taking the supremum gives
\[
 K\leqslant\left(\frac24+\frac8{32}\right)K
                  +Cb+C\delta r^{1/32},
 \qquad
 K\leqslant C(b+\delta r^{1/32})\leqslant Cb,
\]
where the last inequality uses
$\delta r^{1/32}\leqslant\delta r^{1/64}\leqslant b$.
This proves \eqref{eq: centered moment growth}.
\end{proof}

\section{Variance and decay of the tangential energy}
\label{s: variance and power decay}

Throughout this section we assume $n\geqslant3$. Keep the selected plane $L=L_{z_*,s_*}$, $b=\theta_L(z_*,s_*)/\omega_{n-2}$, and the original coordinates $z=\pi_Ly$, $w=\pi_L^\perp y$, $z^0=\pi_Lx^0$, $w^0=\pi_L^\perp x^0$. All circles have normal center $w^0$; write $\mathcal E_\alpha(z,\rho)=\mathcal E_{\alpha,x^0}(z,\rho;L)$.
The cutoff ratio $t\in(0,1/8)$ has physical radius $ts_*$. Write $e=\vert\nabla u\vert^2$, $e_L=\vert\pi_L\nabla u\vert^2$, and $G_{ij}=\langle\p_i u,\p_j u\rangle$. The centered moment $\mathcal M$ is the one in \eqref{eq: centered moment definition}; the cutoff function $g_t$ used here is defined separately below. We will use the scaled norm $\Vert\varphi\Vert_{C^1_{s_*}}=\Vert\varphi\Vert_\infty+s_*\Vert D\varphi\Vert_\infty$.

\subsection{Angular smallness and auxiliary moments}

Fix $C_{\rm gr}\geqslant16$ larger than the ball-growth constant in
\eqref{eq: selected ball growth in theorem} at aperture $64$.
This choice depends only on $n,M,\Lambda$. For $0<\epsilon'\leqslant1/16$, put
\begin{equation}\label{eq: variance error}
 \sigma_0=\frac1{4n-6},\qquad
 \mathfrak e=(\epsilon')^{\sigma_0}+\frac{\delta r^{1/64}}b.
\end{equation}
\begin{equation}\label{eq: variance outer radius}
 R_{\epsilon'}=
 \left(\frac{8\sqrt{C_{\rm gr}}}{\epsilon'}\right)^8,\qquad
 K=64R_{\epsilon'}.
\end{equation}
Choose smooth $0\leqslant\eta,\chi\leqslant1$, equal to one on $[0,1]$ and
zero on $[2,\infty)$, with $\eta$ nonincreasing. For
$\rho=\vert w-w^0\vert$, define
\begin{equation}\label{eq: variance normal cutoff}
 \begin{gathered}
 \bar g_t(\rho)=2\int_0^\rho v\eta\bigl(v/(ts_*)\bigr)\dif v,
 \qquad g_t(w)=\bar g_t(\rho)\chi(\rho/s_*),\\
 \xi_t(w)=g_t(w)/\rho^2,\qquad \xi_t(w^0)=1.
 \end{gathered}
\end{equation}
Define three dimensionless functions on $L$:
\begin{equation}\label{eq: auxiliary moments}
 \begin{split}
 \theta_t(z)&=\int\zeta_{ts_*}(z-z')\xi_t(w)e(z'+w)\dif z'\dif w,\\
 p_t(z)&=\int\zeta_{ts_*}(z-z')
       \frac{w-w^0}{s_*\sqrt b}\xi_t(w)e(z'+w)\dif z'\dif w,\\
 q_t(z)&=\int\zeta_{ts_*}(z-z')
       \frac{g_t(w)}{b s_*^2}e(z'+w)\dif z'\dif w.
 \end{split}
\end{equation}

\begin{lem}[Angular energy and auxiliary moments]
\label{lem: auxiliary moment estimates}
There are constants $c>0$ and $C\geqslant1$, depending only on
$n,M,\Lambda$ and the fixed cutoffs, with the following property.
Use the selected configuration of Theorem~\ref{thm: alternative choice of balls}
with aperture $K$ and accuracy $\epsilon'$, and assume
\[
 b\geqslant\delta r^{1/64},\qquad \delta\leqslant c(\epsilon')^2.
\]
For the cutoff ratio $0<t<1/8$, require
\begin{equation}\label{eq: variance scale conditions}
 \begin{gathered}
 r\leqslant\min\{2^{-672},\ 2^{-160}t^{32},\ r_{\rm ang}(32),\ r(n,64),\ R_{\epsilon'}^{-14}\},\\
 \delta\leqslant\delta_{\rm ang}(32),\quad C\sqrt\delta\leqslant t/4.
 \end{gathered}
\end{equation}
Then the angular energy and auxiliary moments satisfy
\begin{equation}\label{eq: angular smallness for variance}
 \begin{gathered}
 \mathcal E_\alpha(z^0,\rho)/b
 \leqslant C(s_*/\rho)^{7/4}\left((\epsilon')^{\sigma_0}
                              +\delta r^{1/8}/b\right)
 \leqslant C(s_*/\rho)^{7/4}\mathfrak e,\\
 ts_*/32\leqslant \rho\leqslant s_*/4.
 \end{gathered}
\end{equation}
\begin{equation}\label{eq: nonnegative auxiliary variance}
 q_t\geqslant \vert p_t\vert^2/\theta_t\qquad(\theta_t>0).
\end{equation}
\begin{equation}\label{eq: integral auxiliary moment bound}
 s_*^{2-n}\int_{B_{6s_*}^L(z^0)}
                  (q_t+\theta_t+\vert p_t\vert)\dif z\leqslant C.
\end{equation}
If $b\leqslant C^{-1}t^2$, let $\theta,p$ be the averages of $\theta_t,p_t$
on $B_{2s_*}^L(z^0)$. Then
\begin{equation}\label{eq: almost constant moments}
 \begin{split}
 c_\theta\leqslant\theta\leqslant C,\qquad \vert p\vert\leqslant C,\\
 \Vert\theta_t-\theta\Vert_{L^\infty(B_{4s_*}^L(z^0))}
 +\Vert p_t-p\Vert_{L^\infty(B_{4s_*}^L(z^0))}
 \leqslant Ct^{1-n}\mathfrak e.
 \end{split}
\end{equation}
One may take $c_\theta=\min\{1,\varepsilon_0/(2^{2n-3}\omega_{n-2})\}$
after increasing $C$. If $Ct^{1-n}\mathfrak e\leqslant c_\theta/2$,
then $\theta_t\geqslant c_\theta/2$ on $B_{4s_*}^L(z^0)$.
All constants are independent of $t$ and $s_*$.
\end{lem}

\begin{proof}
The bound $b\leqslant C_b\delta$ from selection, with $C_b=C_b(n,M,\Lambda)$,
and the choice of $c$ give
\[
 \sqrt\delta+\sqrt b\leqslant\tfrac12\epsilon'
                      \leqslant\tfrac12(\epsilon')^{\sigma_0}.
\]
Selection gives, for $\varphi\in C_c^1(B_{Ks_*}(x^0))$,
\begin{equation}\label{eq: physical tests for variance}
 \begin{aligned}
 &s_*^{2-n}\left\vert\int\varphi\frac{e_L}b\dif y
                     -\int_{x^0+L}\varphi\dif\Hau^{n-2}\right\vert
 +s_*^{2-n}\left\vert\int\varphi\frac{G_{ja}}{\sqrt b}\dif y\right\vert
 \\
 &\qquad\leqslant C\epsilon'\Vert\varphi\Vert_{C^1_{s_*}},
 \qquad j\leqslant n-2<a.
 \end{aligned}
\end{equation}
All auxiliary-moment tests used with this estimate are supported
in $B_{8s_*}(x^0)\subset B_{Ks_*}(x^0)$.
Since $4R_{\epsilon'}\leqslant K$, the selected distance moment gives
\begin{equation}\label{eq: normal moment for variance}
 \frac1{b s_*^{n}}\int_{B_{4R_{\epsilon'} s_*}(x^0)}
       \dist(y,\mathcal T)^2e_L(y)\dif y\leqslant\epsilon'.
\end{equation}
Decreasing $c$ further, the graph through $x^0$ has slope at most
$C_0\sqrt\delta\leqslant\epsilon'/400\leqslant1/8$ over $x^0+L$.
Its height satisfies $\vert w-w^0\vert\leqslant C\sqrt\delta s_*$
when $\vert z-z^0\vert<8s_*$. The distance moment and
Proposition~\ref{prop: centered moment bound} give
\begin{align}
 \frac1{b s_*^{n-2}}
 \int_{\substack{\vert z-z^0\vert<8s_*\\\rho/4<\vert w-w^0\vert<4\rho}}e_L
 &\leqslant C\epsilon'(s_*/\rho)^2
 &&\left(0<\rho<s_*/8,\ C\sqrt\delta s_*<\rho\right),
 \label{eq: annular tangential bound for variance}\\
 \mathcal M(x,\rho)/b&\leqslant C\max\{\rho/s_*,s_*/\rho\}
 &&(x\in\mathcal G).
 \label{eq: centered growth for variance}
\end{align}
The shell has $\dist(y,\mathcal T)\geqslant c\rho$; the moment bound holds for
$s_*r^{1/32}\leqslant \rho\leqslant s_*r^{-1/32}$.
The scale conditions \eqref{eq: variance scale conditions} imply
$s_*r^{1/32}\leqslant ts_*/32$,
$s_*r^{-1/32}/4\geqslant2^{19}s_*>32s_*$, and
$R_{\epsilon'} s_*\leqslant s_*r^{-1/14}$.
Aperture $32$ covers all subsequent moments: $8s_*$ for the
integral bound, $8ts_*$ for the contact core, and radii below
$6s_*$ for the contact tail.

Set $T(\rho)=\rho^{2-n}\int_{A_\rho(x^0;L)}(e_L/b)\dif y$.
This is the forcing in Proposition~\ref{prop: circle comparison} divided
by $b$; accordingly, divide its Green comparison by $\sqrt b$ below.
The graph slope and definition of $A_\rho(x^0;L)$ give
\[
 \begin{gathered}
 \dist(y,\mathcal T)
 \geqslant\frac{\rho/2-3\rho/16}{\sqrt{1+1/64}}
 =\frac{5\rho}{2\sqrt{65}}>\rho/4,\\
 A_\rho(x^0;L)\subset B_{3\rho/2}(x^0)\subset B_{2\rho}(x^0).
 \end{gathered}
\]
Therefore
\begin{equation}\label{eq: angular forcing for variance}
 \begin{gathered}
 T(\rho)\leqslant C_{\rm gr}\max\{(\rho/s_*)^{1/2},(s_*/\rho)^{1/2}\}
       \quad(s_*r^{1/14}\leqslant \rho\leqslant s_*r^{-1/14}),\\
 T(\rho)\leqslant16\epsilon'(s_*/\rho)^{n}
       \quad(\rho\leqslant R_{\epsilon'} s_*).
 \end{gathered}
\end{equation}
Interpolation by $\min(A,B)\leqslant A^{1-\sigma_0}B^{\sigma_0}$, with
$v=\rho/s_*$ in the radius integrals, gives
\begin{align*}
 &\int_{s_*r^{1/14}}^{s_*r^{-1/14}}
       \min\{(\rho/s_*)^{7/8},(s_*/\rho)^{7/8}\}\sqrt{T(\rho)}\,\frac{\dif\rho}{\rho}\\
 &\quad\leqslant\sqrt{C_{\rm gr}}(\epsilon')^{\sigma_0/2}
 \left[\int_0^1v^{5/8-\sigma_0(n/2-1/4)}\frac{\dif v}{v}
       +\int_1^{R_{\epsilon'}}
                  v^{-5/8-\sigma_0(n/2+1/4)}\frac{\dif v}{v}\right]
       +\sqrt{C_{\rm gr}}\int_{R_{\epsilon'}}^\infty
                                      v^{-5/8}\frac{\dif v}{v}\\
 &\quad\leqslant4\sqrt{C_{\rm gr}}(\epsilon')^{\sigma_0/2}
       +\frac85\sqrt{C_{\rm gr}}R_{\epsilon'}^{-5/8}
 \leqslant C(\epsilon')^{\sigma_0/2}.
\end{align*}
Here $5/8-\sigma_0(n/2-1/4)\geqslant5/12$, the first two integrals
sum to at most $12/5+8/5=4$, and the tail is
$(\epsilon')^5/(5\cdot8^4C_{\rm gr}^2)\leqslant\epsilon'$.
For $\rho\leqslant s_*$,
\[
 \min\{(q/\rho)^{7/8},(\rho/q)^{7/8}\}
 \leqslant(s_*/\rho)^{7/8}
       \min\{(q/s_*)^{7/8},(s_*/q)^{7/8}\},\qquad q>0.
\]
The Green endpoint term divided by $\sqrt b$ is at most
$C\sqrt{\delta/b}(s_*/\rho)^{7/8}r^{1/16}$.
Since $r^{1/8}\leqslant r^{1/64}$, squaring proves
\eqref{eq: angular smallness for variance}.

\smallskip\noindent\emph{Auxiliary moments.}

The cutoff definitions give $0\leqslant\xi_t\leqslant1$, $\xi_t=1$ on $\rho\leqslant ts_*$,
$\xi_t\leqslant Ct^2s_*^2\rho^{-2}$, and
$g_t\leqslant C\min\{\rho^2,t^2s_*^2\}$.
For $\rho<s_*$,
\begin{equation}\label{eq: positive radial coefficient}
 \bar g_t'/\rho-\bar g_t''
       =-2\frac\rho{ts_*}\eta'\!\left(\frac\rho{ts_*}\right)\geqslant0.
\end{equation}
This coefficient is bounded and supported on $[ts_*,2ts_*]$.
On $s_*\leqslant\rho\leqslant2s_*$,
$\vert D_w^k g_t\vert\leqslant Ct^2s_*^{2-k}$ for $k=0,1,2$.
Cauchy--Schwarz gives \eqref{eq: nonnegative auxiliary variance}.
The centered moment at radius $8s_*$ gives
\[
 \begin{aligned}
 s_*^{2-n}\int_{B_{6s_*}^L(z^0)}q_t
 &\leqslant\frac1{b s_*^{n}}
       \int_{\substack{\vert z'-z^0\vert<7s_*\\\vert w-w^0\vert<2s_*}}
                                  \vert w-w^0\vert^2e(z'+w)\dif z'\dif w\\
 &\leqslant C\mathcal M(x^0,8s_*)/b\leqslant C.
 \end{aligned}
\]
Monotonicity bounds the corresponding integral of $\theta_t$,
and $\vert p_t\vert\leqslant\sqrt{\theta_tq_t}$ gives \eqref{eq: integral auxiliary moment bound}.

\smallskip\noindent\emph{Almost constant moments.}

On the relevant supports in $B_{8s_*}(x^0)$, ball growth
at aperture $8$ and ordinary monotonicity give
$\int e_L\leqslant Cb s_*^{n-2}$, $\int e\leqslant Cs_*^{n-2}$, and
$\int\vert G_{ja}\vert\leqslant C\sqrt b\,s_*^{n-2}$.
Convolve \eqref{eq: tangential stress identity} with $\zeta_{ts_*}$,
first for $g=\xi_t$, then for $g=(w_a-w_a^0)\xi_t/s_*$.
For the first choice,
$\Vert D\zeta_{ts_*}\Vert_\infty\leqslant C(ts_*)^{1-n}$ and
$\Vert D\xi_t\Vert_\infty\leqslant C(ts_*)^{-1}$ give
\begin{equation}\label{eq: zeroth moment gradient}
 s_*\Vert D\theta_t\Vert_{L^\infty(B_{4s_*}^L(z^0))}
                    \leqslant Ct^{1-n}\sqrt b.
\end{equation}
For the second choice, divide by $\sqrt b$.
Since $\Vert g\Vert_\infty\leqslant Ct$, the tangential contribution to
$s_*Dp_t$ is at most $Ct^{2-n}\sqrt b$. The mixed test
\[
 s_*^{n-1}\zeta_{ts_*}(z-z')
       \p_{w_b}\!\left(\frac{w_a-w_a^0}{s_*}\xi_t(w)\right)
\]
has $C^1_{s_*}$ norm at most $Ct^{1-n}$.
Thus \eqref{eq: physical tests for variance} gives
\begin{equation}\label{eq: first moment gradient}
 s_*\Vert Dp_t\Vert_{L^\infty(B_{4s_*}^L(z^0))}
 \leqslant Ct^{1-n}(\sqrt b+\epsilon')
 \leqslant Ct^{1-n}\mathfrak e.
\end{equation}
Finally $\mathfrak r_{x^0}\leqslant r^2\leqslant s_*r^{7/4}\leqslant s_*/2$.
Since $\xi_t=1$ on $\vert w-w^0\vert\leqslant ts_*$ and convolution carries
$B_{s_*}^L(z^0)$ into $B_{2s_*}^L(z^0)$, noncollapse and
the centered moment give
\[
 \begin{aligned}
 s_*^{2-n}\int_{B_{2s_*}^L(z^0)}\theta_t
 &\geqslant s_*^{2-n}\int_{B_{s_*}(x^0)}e
   -s_*^{2-n}\int_{B_{s_*}(x^0)\cap\{\vert w-w^0\vert>ts_*\}}e\\
 &\geqslant2^{2-n}\varepsilon_0-\frac{t^{-2}}{s_*^{n}}
       \int_{\substack{\vert z-z^0\vert<s_*\\\vert w-w^0\vert<s_*}}
                       \vert w-w^0\vert^2e
 \geqslant2^{2-n}\varepsilon_0-Cbt^{-2}.
 \end{aligned}
\]
Divide the last lower bound by $2^{n-2}\omega_{n-2}$ and increase $C$ in
$b\leqslant C^{-1}t^2$. Together with \eqref{eq: integral auxiliary moment bound}, this gives
$c_\theta\leqslant\theta\leqslant C$ and $\vert p\vert\leqslant C$.
The gradient estimates give \eqref{eq: almost constant moments}; its
smallness condition then yields $\theta_t\geqslant c_\theta/2$.
\end{proof}

\subsection{The variance function}

\begin{prop}[Estimates for the variance]
\label{prop: variance function}
Under the hypotheses of Lemma~\ref{lem: auxiliary moment estimates}, assume
\begin{gather}
 \delta r^{1/64}\leqslant b\leqslant C^{-1}t^2,\qquad
 Ct^{1-n}\mathfrak e\leqslant c_\theta/2,\qquad
 C(t^2+t^{-n-2}\mathfrak e)\leqslant1.
 \label{eq: variance smallness conditions}
\end{gather}
With $\theta,p$ as in that lemma and $\rho=\vert w-w^0\vert$, set
\[
 \begin{gathered}
 R_t(z)=\int_{ts_*<\vert w-w^0\vert<2ts_*}
       (\bar g_t'/\rho-\bar g_t'')\vert u_\rho(z+w)\vert^2/b\dif w,\\
 c_t=4+R_t(z^0),\qquad f_t=q_t-\vert p\vert^2/\theta.
 \end{gathered}
\]
Let $\mu$ be the selected pushforward of the retained surface
measure to $L$, and let $\mu_g\leqslant\mu$ be its submeasure on
$\pi_L\mathcal G\subset B_{s_*/2}^L(z^0)$, reduced by a constant
factor to mass $m_0s_*^{n-2}$, where $m_0=\omega_{n-2}/(4\cdot8^{n-2})$.
Then
\begin{equation}\label{eq: variance bounds}
 \begin{gathered}
 s_*^{2-n}\int_{B_{4s_*}^L(z^0)}\vert f_t\vert\leqslant C,\qquad
 f_t\geqslant-Ct^{1-n}\mathfrak e
                 \quad\hbox{on }B_{4s_*}^L(z^0),\\
 f_t\leqslant C(t+t^{1-n}\mathfrak e)
                 \quad\mu_g\hbox{-almost everywhere},\qquad
 4\leqslant c_t\leqslant C,\\
 \Vert s_*^2\Delta_Lf_t-c_t\Vert_{L^\infty(B_{4s_*}^L(z^0))}
                 \leqslant C(t^2+t^{-n-2}\mathfrak e).
 \end{gathered}
\end{equation}
The center measure also satisfies
\begin{equation}\label{eq: center measure for variance}
 s_*^{2-n}\left\vert\int\varphi\dif\mu-\int_L\varphi\dif z\right\vert
 \leqslant\epsilon'\Vert\varphi\Vert_{C^1_{s_*}}
 \qquad\left(\varphi\in C_c^1(B_{3s_*}^L(z^0))\right).
\end{equation}
All constants are independent of $r,t,b,\epsilon',\delta,s_*$ and
the lower bound of $\mathfrak{r}_x$.
\end{prop}

\begin{proof}
We estimate $s_*^2\Delta_Lq_t$ by convolving
\eqref{eq: double stress identity}--\eqref{eq: radial stress contraction}
for $g_t$ with $\zeta_{ts_*}$; each stress term has prefactor $b^{-1}$.
On $\vert z-z^0\vert<6s_*$, $ts_*/2<\vert w-w^0\vert<3ts_*$,
\eqref{eq: centered growth for variance} and \eqref{eq: annular tangential bound for variance} give
\[
 (b s_*^{n-2})^{-1}\int e\leqslant Ct^{-2},\qquad
 (b s_*^{n-2})^{-1}\int e_L\leqslant C\epsilon' t^{-2}.
\]
Regularity and \eqref{eq: tangential derivative estimate on circles} at radius comparable
to $ts_*$ give
\begin{equation}\label{eq: derivatives for variance}
 \frac{s_*}{\sqrt b}\Vert\nabla u\Vert_\infty\leqslant Ct^{-n/2-1},
 \qquad
 \frac{s_*^2}{\sqrt b}\Vert\nabla\p_j u\Vert_\infty
       \leqslant C\sqrt{\epsilon'}\,t^{-n/2-2}\quad(j\leqslant n-2).
\end{equation}
On $s_*\leqslant\vert w-w^0\vert\leqslant2s_*$, the same argument gives
$s_*^2e/b\leqslant C$.
Integration of $\p_j\p_\alpha u$ from $z^0$ to $z$,
together with \eqref{eq: angular smallness for variance}, gives
\begin{equation}\label{eq: angular bound on moment shell}
 \begin{gathered}
 \mathcal E_\alpha(z,\rho)/b
 \leqslant Ct^{-7/4}\mathfrak e+C\epsilon' t^{-n-2}
 \leqslant Ct^{-n-2}\mathfrak e,\\
 \vert z-z^0\vert\leqslant5s_*,\qquad ts_*\leqslant\rho\leqslant2ts_*.
 \end{gathered}
\end{equation}
The coefficient in \eqref{eq: positive radial coefficient}
is nonnegative, so $R_t\geqslant0$ and $c_t\geqslant4$.
The bounded coefficient, normal area $Ct^2s_*^2$, and derivative
estimates give
\begin{equation}\label{eq: radial moment oscillation}
 s_*\Vert DR_t\Vert_{L^\infty(B_{5s_*}^L(z^0))}
 \leqslant Ct^2(t^{-n/2-1})(\sqrt{\epsilon'} t^{-n/2-2})
 =C\sqrt{\epsilon'} t^{-n-1}.
\end{equation}
In particular, $\vert\zeta_{ts_*}*R_t-R_t(z^0)\vert
\leqslant C\sqrt{\epsilon'} t^{-n-1}$ on $B_{4s_*}^L(z^0)$.

For the double tangential term, multiply $g_t/s_*^2$ by a base
cutoff at scale $s_*$. This test has bounded $C^1_{s_*}$ norm and
vanishes on $x^0+L$, so \eqref{eq: physical tests for variance} gives
$(b s_*^{n})^{-1}\int g_t e_L\leqslant C\epsilon'$
on the needed supports. Since $\vert G_{ji}\vert\leqslant e_L$,
\[
 \left\vert\frac2b\sum_{j,i}\int
       \p_{ji}\zeta_{ts_*}(z-z')g_t(w)G_{ji}(z'+w)\dif z'\dif w\right\vert
 \leqslant Ct^{-n}\epsilon'.
\]
For the scalar tangential term, the test
$s_*^{n-2}\zeta_{ts_*}(z-z')(g_t''+g_t'/\rho)$
has $C^1_{s_*}$ norm at most $Ct^{1-n}$ and plane integral
$4s_*^{n-2}$. Therefore
\[
 \left\vert b^{-1}\int\zeta_{ts_*}(z-z')
                (g_t''+g_t'/\rho)e_L(z'+w)\dif z'\dif w-4\right\vert
 \leqslant Ct^{1-n}\epsilon'.
\]
The negative angular term is at most
\[
 C\int_{ts_*}^{2ts_*}\sup_{\vert z-z^0\vert\leqslant5s_*}
                 \mathcal E_\alpha(z,\rho)/b\,\frac{\dif\rho}{\rho}
 \leqslant Ct^{-n-2}\mathfrak e.
\]
The outer cutoff contributes at most $Ct^2$, since
$\vert D_w^2g_t\vert\leqslant Ct^2$, $s_*^2e/b\leqslant C$, and its normal area is $Cs_*^2$.
Combining all terms gives
\begin{equation}\label{eq: auxiliary Poisson estimate}
 \begin{split}
 c_t&\geqslant4,\\
 \Vert s_*^2\Delta_Lq_t-c_t\Vert_{L^\infty(B_{4s_*}^L(z^0))}
 &\leqslant C\left[t^2+(t^{-n}+t^{1-n})\epsilon'
       +t^{-n-2}\mathfrak e+\sqrt{\epsilon'} t^{-n-1}\right]\\
 &\leqslant C(t^2+t^{-n-2}\mathfrak e).
 \end{split}
\end{equation}
Here $t,\epsilon'<1$ and $\sigma_0<1/2$.
If the error is at most one, a nonnegative test
$\varphi\in C_c^\infty(B_{4s_*}^L(z^0))$ with
$s_*^{2-n}\int\varphi=1$ and $s_*^2\Vert\Delta_L\varphi\Vert_\infty\leqslant C$ gives
\[
 c_t\leqslant s_*^{2-n}\int q_t s_*^2\Delta_L\varphi+1
 \leqslant s_*^2\Vert\Delta_L\varphi\Vert_\infty
            s_*^{2-n}\int_{B_{4s_*}^L(z^0)}q_t+1\leqslant C.
\]

\smallskip\noindent\emph{Contact.}

Fix $x=z_x+w_x\in\mathcal G$. Then $\vert z_x-z^0\vert<2s_*$ and
$\vert w_x-w^0\vert\leqslant C\sqrt\delta s_*\leqslant ts_*/4$.
Positivity of the centered cutoffs bounds the contact core:
\[
 \frac1{b s_*^2}\int_{\vert w-w_x\vert\leqslant4ts_*}
      \zeta_{ts_*}(z_x-z)\xi_t(w)\vert w-w_x\vert^2e(z+w)\dif z\dif w
 \leqslant Ct^2\mathcal M(x,8ts_*)/b\leqslant Ct.
\]
For $\rho=\vert w-w_x\vert>4ts_*$ and $\vert z-z_x\vert\leqslant2ts_*$,
$B_{\rho/8}(z+w)$ is regular and lies where the centered cutoffs at
radius $2\rho$ are positive and $\vert w'-w_x\vert\geqslant7\rho/8$. Consequently,
\[
 \begin{aligned}
 e(z+w)/b
 &\leqslant C\rho^{-n}\int_{B_{\rho/8}(z+w)}e/b
 \leqslant C\rho^{-2}\mathcal M(x,2\rho)/b\\
 &\leqslant C\max\{s_*/\rho^3,1/(s_*\rho)\}.
 \end{aligned}
\]
The cutoff satisfies $\xi_t(w)\rho^2\leqslant Ct^2s_*^2$ and is supported
where $\rho<3s_*$. Since $\int\zeta_{ts_*}=1$, the contact tail is at most
\[
 Ct^2\left[s_*\int_{4ts_*}^{s_*}\rho^{-2}\dif\rho
             +s_*^{-1}\int_{s_*}^{3s_*}\dif\rho\right]
 \leqslant Ct^2\bigl[(4t)^{-1}+2\bigr]\leqslant Ct.
\]
Thus
\begin{equation}\label{eq: centered contact estimate}
 \frac1{b s_*^2}\int\zeta_{ts_*}(z_x-z)\xi_t(w)
                         \vert w-w_x\vert^2e(z+w)\dif z\dif w\leqslant Ct.
\end{equation}
The variance minimizes the same quadratic moment over normal centers.
Taking the competitor $a=w_x$ gives
\begin{equation}\label{eq: contact variance}
 \begin{aligned}
 0\leqslant q_t(z_x)-\frac{\vert p_t(z_x)\vert^2}{\theta_t(z_x)}
 &=\min_{a\in L^\perp}\frac1{b s_*^2}
       \int\zeta_{ts_*}(z_x-z)\xi_t(w)\vert w-a\vert^2e(z+w)\dif z\dif w\\
 &\leqslant Ct.
 \end{aligned}
\end{equation}
Since $\theta_t,\theta\geqslant c_\theta/2$,
\[
 \left\vert\frac{\vert p_t\vert^2}{\theta_t}-\frac{\vert p\vert^2}{\theta}\right\vert
 \leqslant\frac{(\vert p_t\vert+\vert p\vert)\vert p_t-p\vert}{\theta_t}
       +\frac{\vert p\vert^2\vert\theta_t-\theta\vert}{\theta_t\theta}
 \leqslant Ct^{1-n}\mathfrak e.
\]

The integral bound for $f_t$ follows from
\eqref{eq: integral auxiliary moment bound} and \eqref{eq: almost constant moments}.
The last comparison, \eqref{eq: nonnegative auxiliary variance}, and
\eqref{eq: contact variance} give its lower and retained-center
bounds. Since $\Delta_Lf_t=\Delta_Lq_t$,
\eqref{eq: auxiliary Poisson estimate} gives the Laplacian bound.
Finally, \eqref{eq: center measure for variance} is the selected center test
\eqref{eq: selected ball center tests}, restricted to the stated test functions.
\end{proof}

\subsection{A coercivity estimate}
\label{s: variance coercivity}

\begin{lem}[Coercivity]
\label{lem: variance coercivity}
For $n\geqslant3$, $C_{\mathrm v}\geqslant4$, and $m_0>0$, there are
$\lambda_0,\eta_0\in(0,1]$, depending only on these data and the
fixed cutoff profiles, with the following property.
For any $s_*>0$ and $z^0\in L$, let $4\leqslant c\leqslant C_{\mathrm v}$,
$0\leqslant E\leqslant1$, and let $f$ be smooth on $B_{4s_*}^L(z^0)$ with
\[
 f\geqslant-E,\qquad
 s_*^{2-n}\int_{B_{4s_*}^L(z^0)}\vert f\vert\leqslant C_{\mathrm v},\qquad
 \Vert s_*^2\Delta_Lf-c\Vert_{L^\infty(B_{4s_*}^L(z^0))}\leqslant E.
\]
Let $\mu\geqslant\mu_{\mathrm g}\geqslant0$, with $\mu_{\mathrm g}$ of mass
$m_0s_*^{n-2}>0$ supported in $B_{2s_*}^L(z^0)$, and suppose
$f\leqslant a$ $\mu_{\mathrm g}$-almost everywhere, where $a\geqslant0$.
Assume
\[
 s_*^{2-n}\left\vert\int\varphi\dif\mu-\int_L\varphi\dif z\right\vert
 \leqslant\eta\Vert\varphi\Vert_{C^1_{s_*}}
 \qquad\left(\varphi\in C_c^1(B_{3s_*}^L(z^0))\right).
\]
If $\eta\leqslant\eta_0$, then
\begin{equation}\label{eq: necessary variance error}
 a+(1+16/(n-2))E\geqslant\lambda_0/2>0.
\end{equation}
The constants are independent of $s_*$ and $x^0$.
\end{lem}

\begin{proof}
Let $v$ solve $\Delta_Lv=\Delta_Lf-c/s_*^2$ with zero boundary
values on $B_{4s_*}^L(z^0)$. The barriers
$\pm E(16-\vert z-z^0\vert^2/s_*^2)/(2(n-2))$ give
\[
 \begin{gathered}
 \Vert v\Vert_\infty\leqslant8E/(n-2),\qquad
 q=f-v+(1+8/(n-2))E\geqslant0,\\
 s_*^2\Delta_Lq=c,\qquad
 \vert q-f\vert\leqslant C_nE,\qquad C_n=1+16/(n-2).
 \end{gathered}
\]
In particular, $q\leqslant a+C_nE$ at retained centers.

\smallskip\noindent\emph{One integration by parts.}
Using the fixed radial profile $\zeta$, put
\[
 \begin{gathered}
 h(z)=q(z)-\frac{c\vert z-z^0\vert^2}{2(n-2) s_*^2},\qquad
 T=C_{\mathrm v}+(C_n+8C_{\mathrm v}/(n-2))4^{n-2}\omega_{n-2},\\
 D=8\left[1+4C_{\mathrm v}+4^{n}T
       \bigl(\Vert\nabla\zeta\Vert_\infty+\Vert D^2\zeta\Vert_\infty\bigr)\right].
 \end{gathered}
\]
The harmonic function $h$ has
$s_*^{2-n}\int_{B_{4s_*}^L(z^0)}\vert h\vert\leqslant T$.
Differentiate $h=\zeta_{s_*/4}*h$ on $B_{7s_*/2}^L(z^0)$ to obtain
\[
 \begin{aligned}
 s_*\vert\nabla_Lq\vert
 &\leqslant\frac{7C_{\mathrm v}}{2(n-2)}
       +4^{n-1}T\Vert\nabla\zeta\Vert_\infty\leqslant D/8,\\
 s_*^2\Vert D_L^2q\Vert
 &\leqslant\frac{C_{\mathrm v}}{n-2}
       +4^{n}T\Vert D^2\zeta\Vert_\infty\leqslant D/2.
 \end{aligned}
\]
For $z\in B_{13s_*/4}^L(z^0)$, Taylor's formula along the
segment of length $2s_*^2\vert\nabla_Lq(z)\vert/D\leqslant s_*/4$ gives
\[
 0\leqslant q\!\left(z-\frac{2s_*^2}{D}\nabla_Lq(z)\right)
 \leqslant q(z)-\frac{s_*^2\vert\nabla_Lq(z)\vert^2}{D},
 \qquad s_*^2\vert\nabla_Lq\vert^2\leqslant Dq.
\]
Since $D\geqslant4$, for every $0<\lambda\leqslant1$,
\[
 s_*^2\Delta_L(q+\lambda)^{1-2/D}
 =(1-2/D)(q+\lambda)^{-2/D}
       \left(c-\frac2D\frac{s_*^2\vert\nabla_Lq\vert^2}{q+\lambda}\right)
 \geqslant(q+\lambda)^{-2/D}.
\]
Choose $0\leqslant\chi\leqslant1$, equal to one on $B_{3s_*}^L(z^0)$,
supported in $B_{13s_*/4}^L(z^0)$, with a fixed radial profile
at scale $s_*$. Integration by parts and
$(q+\lambda)^{1-2/D}\leqslant q+2$ give
\begin{equation}\label{eq: Poisson sublevel estimate}
 \begin{gathered}
 s_*^{2-n}\int_{B_{3s_*}^L(z^0)}(q+\lambda)^{-2/D}
 \leqslant s_*^{2-n}\int(q+\lambda)^{1-2/D}s_*^2\Delta_L\chi
 \leqslant C_*,\\
 C_*=s_*^2\Vert\Delta_L\chi\Vert_\infty
                  \bigl[C_{\mathrm v}+(C_n+2)4^{n-2}\omega_{n-2}\bigr].
 \end{gathered}
\end{equation}

\smallskip\noindent\emph{Testing the original centers.}
Choose $0\leqslant\chi_0\leqslant1$, equal to one on $B_{2s_*}^L(z^0)$,
supported in $B_{3s_*}^L(z^0)$, with
$s_*\vert\nabla_L\chi_0\vert\leqslant2$.
Choose smooth nonincreasing $\vartheta$, equal to one on
$(-\infty,1]$ and zero on $[2,\infty)$, with $\vert\vartheta'\vert\leqslant2$.
Set
\[
 \lambda_0=\min\left\{1,
       \frac13\left(\frac{m_0}{4C_*}\right)^{D/2}\right\},
 \qquad
 \eta_0=\min\left\{1,\frac{m_0}{12+D/\lambda_0}\right\}.
\]
For $\varphi=\chi_0\vartheta(q/\lambda_0)$,
\[
 \begin{aligned}
 \Vert\varphi\Vert_{C^1_{s_*}}&\leqslant3+\frac{D}{4\lambda_0},\\
 s_*^{2-n}\int_L\varphi\dif z
 &\leqslant(3\lambda_0)^{2/D}
       s_*^{2-n}\int_{B_{3s_*}^L(z^0)}(q+\lambda_0)^{-2/D}
 \leqslant m_0/4.
 \end{aligned}
\]
If $a+C_nE<\lambda_0/2$ and $\eta\leqslant\eta_0$, then $\varphi=1$
at retained centers, contradicting
\[
 m_0=s_*^{2-n}\int\varphi\dif\mu_{\mathrm g}
 \leqslant s_*^{2-n}\int\varphi\dif\mu
 \leqslant\frac{m_0}{4}+\eta\left(3+\frac{D}{4\lambda_0}\right)
 \leqslant\frac{m_0}{2}.
\]
\end{proof}

\subsection{Power decay}

\begin{prop}\label{prop: power decay of L energy}
There are $\delta_0>0$, $\gamma>0$, and $C<\infty$, depending only on
$n,M,\Lambda$, such that, for every $0<\delta\leqslant\delta_0$ and
$0<r\leqslant1$,
\begin{equation}\label{eq: power decay of L energy}
 G(r)=\int_{\{x\in\mathcal T\cap B_2:\,\mathfrak r_x\leqslant r^2\}}
             \theta_L(x,r)\dif\Hau^{n-2}(x)
       \leqslant C\delta r^\gamma.
\end{equation}
One may take $\gamma=\min\{\gamma_{\rm sel},1/128\}$, where
$\gamma_{\rm sel}$ is the exponent in
Theorem~\ref{thm: alternative choice of balls} for the fixed parameters
chosen in the proof.
\end{prop}
\begin{proof}
We first fix the parameters independently of the map and the scale $r$.
Let $C_b$ be the constant in $b\leqslant C_b\delta$.
Choose $C_{\rm v}\geqslant\max\{4,C_b,C_b/c_\theta\}$ to dominate
the constants in Proposition~\ref{prop: variance function} and the
graph estimates. Apply Lemma~\ref{lem: variance coercivity} with
$m_0=\omega_{n-2}/(4\cdot8^{n-2})$ to fix $\lambda_0,\eta_0$.
Set
\begin{equation}\label{eq: fixed variance thresholds}
 C_1=C_{\rm v}\left(2+\frac{16}{n-2}\right),\qquad
 t_*=\frac{\lambda_0}{4C_1}\leqslant\frac1{32},\qquad
 e_*=\frac{c_\theta}{4C_{\rm v}}t_*^{n+3}.
\end{equation}
In particular, $C_{\rm v}t_*^2\leqslant1/4$ and
$0<e_*\leqslant t_*^{n+3}<1$.

Choose the accuracy so that
\[
 0<\epsilon'\leqslant
 \min\left\{\frac1{16},
       \frac{\omega_{n-2}}{160\cdot8^{n-2}},
       \eta_0,(e_*/2)^{1/\sigma_0}\right\},
\]
and then fix $R_{\epsilon'}$ and $K=64R_{\epsilon'}$ by
\eqref{eq: variance outer radius}. Use Theorem~\ref{thm: alternative choice of balls}
with this $K,\epsilon'$. Decrease its thresholds $\delta_0,r_0$ so that
\begin{equation}\label{eq: final variance parameter choices}
 \begin{gathered}
 \delta_0\leqslant
 \min\left\{\delta_{\rm ang}(32),\,c(\epsilon')^2,\,
                         \frac{t_*^2}{16C_{\rm v}^2}\right\},\\
 r_0\leqslant
 \min\left\{2^{-672},\,2^{-160}t_*^{32},\,
        r_{\rm ang}(32),\,r(n,64),\,R_{\epsilon'}^{-14}\right\}.
 \end{gathered}
\end{equation}
Here $c$ is the small constant in Lemma~\ref{lem: auxiliary moment estimates}.
These choices ensure all scale and graph conditions at the physical
cutoff radius $t_*s_*$. They also give
\[
 C_{\rm v}\sqrt\delta\leqslant t_*/4,\qquad
 b\leqslant
 \min\left\{C_{\rm v}^{-1}t_*^2,
                       \frac{c_\theta t_*^2}{2C_{\rm v}}\right\}.
\]

We claim that every selected configuration at these parameters satisfies
\begin{equation}\label{eq: necessary selected energy loss}
 (\epsilon')^{\sigma_0}+\frac{\delta r^{1/64}}b\geqslant e_*.
\end{equation}
Suppose otherwise. Then $\mathfrak e<e_*<1$ implies
$b>\delta r^{1/64}$, so the estimates of this section apply. Moreover,
\[
 C_{\rm v}t_*^{1-n}\mathfrak e<c_\theta/4,\qquad
 C_{\rm v}(t_*^2+t_*^{-n-2}\mathfrak e)<1/2.
\]
Proposition~\ref{prop: variance function} supplies a function $f_{t_*}$
to which Lemma~\ref{lem: variance coercivity} applies with
\[
 a=C_{\rm v}(t_*+t_*^{1-n}\mathfrak e),\qquad
 E=C_{\rm v}(t_*^2+t_*^{-n-2}\mathfrak e),\qquad
 \eta=\epsilon'\leqslant\eta_0.
\]
Since $t_*<1$ and $e_*\leqslant t_*^{n+3}$, coercivity would give
\[
 \frac{\lambda_0}{2}
 \leqslant a+\left(1+\frac{16}{n-2}\right)E
 \leqslant C_1(t_*+t_*^{-n-2}\mathfrak e)
 <2C_1t_*=\frac{\lambda_0}{2},
\]
a contradiction. This proves \eqref{eq: necessary selected energy loss}.
As $(\epsilon')^{\sigma_0}\leqslant e_*/2$, it follows that
\begin{equation}\label{eq: selected energy power bound}
 b\leqslant\frac2{e_*}\delta r^{1/64}.
\end{equation}

Now let $0<r<r_0$. The first alternative of
Theorem~\ref{thm: alternative choice of balls} already gives
$G(r)\leqslant C\delta r^{\gamma_{\rm sel}}$.
In the selected alternative, its lower bound
$b\geqslant c(n)G(r)r^{2\epsilon}$ and
\eqref{eq: selected energy power bound} imply
\[
 G(r)\leqslant Cb r^{-2\epsilon}
       \leqslant C\delta r^{1/64-2\epsilon}
       \leqslant C\delta r^{1/128},
 \qquad
 \epsilon=\frac1{1000(n-1)}.
\]
We used $1/64-2/[1000(n-1)]\geqslant1/128$ for $n\geqslant3$.
Thus \eqref{eq: power decay of L energy} holds with
$\gamma=\min\{\gamma_{\rm sel},1/128\}$ when $r<r_0$.

For $r_0\leqslant r\leqslant1$, the active bound
$\theta_L(x,r)\leqslant C\delta$ and the graph area bound give
\[
 G(r)\leqslant C\delta\,\Hau^{n-2}(\mathcal T\cap B_2)
       \leqslant C\delta
       \leqslant Cr_0^{-\gamma}\delta r^\gamma.
\]
Absorb the fixed factor $r_0^{-\gamma}$ into $C$.
\end{proof}

    \section{Weighted energy estimates and the annular Hessian bound}

    Throughout this section $n\geqslant3$. We complete the argument by
    recovering energies at the smaller
    radius and then treating the transverse directions. We keep
    $\theta_L(x,r)=\theta(x,r;L_{x,r})$ and the characteristic function
    $\psi_{\mathcal T}$ from Section~3. For convenience, write
    \[
        W(x,r)=\frac1{r^\beta+(\mathfrak r_x/r)^\beta}.
    \]
    At $\beta=0$ we interpret $W(x,r)=1/2$, also when $\mathfrak r_x=0$.
    The quantitative factor $\delta$ in the power estimate is retained
    throughout this section.

    \subsection{Recovery at the smaller radius}

    \begin{lem}\label{lem: quadratic recovery of L energy}
        Let $0<\gamma\leqslant1/128$ be as in
        Proposition~\ref{prop: power decay of L energy}, so that
        \begin{equation}\label{eq: strong L energy decay for recovery}
            \int_{\substack{x\in\mathcal T\cap B_{3/2}\\
                         \mathfrak r_x\leqslant s^2}}
            \theta_L(x,s)\dif\Hau^{n-2}(x)
            \leqslant C\delta s^\gamma\qquad(0<s\leqslant1).
        \end{equation}
        Assume also the bound $\theta_L(x,r)\leqslant C\delta$ on the
        active radii $\mathfrak r_x/2\leqslant r\leqslant2$.
        Then, for $0<s\leqslant1$ and $0<q\leqslant1$,
        \begin{equation}\label{eq: recovered L energy powers}
            \int_{\substack{x\in\mathcal T\cap B_{3/2}\\
                         \mathfrak r_x\leqslant s^2}}
            \theta_L(x,s^2/2)^q\dif\Hau^{n-2}(x)
            \leqslant C_q\delta^q s^{\gamma q/2}.
        \end{equation}
        In particular, for $0\leqslant\beta\leqslant\gamma q/8$,
        \begin{equation}\label{eq: weighted L energy powers}
            \int_0^2\frac{\dif r}{r}\int_{\mathcal T}
            \psi_{\mathcal T}(x,r)W(x,r)\theta_L(x,r)^q
                         \dif\Hau^{n-2}(x)
            \leqslant C_q\delta^q.
        \end{equation}
        The constants depend only on the fixed data and $q$, and are
        independent of the lower bound of $\mathfrak{r}_x$.
    \end{lem}
    \begin{proof}
        Put $d=n-2$ for this calculation and write
        $x_z=z+\mathfrak t_{\mathcal T}(z)$. Fix $0<s\leqslant1$, set
        $r=s^2/2$, and pull the surface measure back to $L_{\mathcal A}$:
        \[
            f(z)=\mathbf1_{\{x_z\in B_{3/2},\,\mathfrak r_{x_z}\leqslant s^2\}}
                  \theta_L(x_z,r)J_{\mathcal T}(z).
        \]
        Extend $f$ by zero outside its support. Thus $f$ is supported in
        $B_{3/2}^d$, $0\leqslant f\leqslant C\delta$, and
        \[
            \int f\dif z=
            \int_{\substack{x\in\mathcal T\cap B_{3/2}\\
                         \mathfrak r_x\leqslant s^2}}
                     \theta_L(x,r)\dif\Hau^d(x).
        \]
        If $|z-z'|\leqslant s/4$, then
        $|x_z-x_{z'}|\leqslant s/2$ and $B_r(x_{z'})\subset B_s(x_z)$.
        Test each smaller-ball minimum with the single plane $L_{x_z,s}$.
        For any source point, the graph centers whose radius-$r$ balls
        contain it have surface measure at most $2\omega_dr^d$.
        Fubini therefore gives
        \[
            \int_{B_{s/4}^d(z)}f(z')\dif z'
            \leqslant2\omega_d\int_{B_s(x_z)}
                     |\pi_{x_z,s}\nabla u|^2\dif y
            =2\omega_ds^d\theta_L(x_z,s).
        \]
        Multiplying by $s^{-d}f(z)$ and integrating yields
        \begin{align*}
            s^{-d}\iint_{|z-z'|\leqslant s/4}f(z)f(z')\dif z\dif z'
            &\leqslant2\omega_d
            \int_{\substack{x\in\mathcal T\cap B_{3/2}\\
                         \mathfrak r_x\leqslant s^2}}
                         \theta_L(x,r)\theta_L(x,s)\dif\Hau^d(x)\\
            &\leqslant C\delta^2s^\gamma.
        \end{align*}
        For the reverse inequality, set $a=s/8$. The overlap of two
        radius-$a$ balls is at most
        $\omega_da^d\mathbf1_{\{|z-z'|\leqslant s/4\}}$. Hence
        \begin{align*}
            s^{-d}\iint_{|z-z'|\leqslant s/4}f(z)f(z')\dif z\dif z'
            &\geqslant\frac{s^{-d}}{\omega_da^d}
               \int\left(\int_{B_a^d(v)}f(z)\dif z\right)^2\dif v\\
            &\geqslant(12+s)^{-d}\left(\int f\dif z\right)^2
             \geqslant13^{-d}\left(\int f\dif z\right)^2.
        \end{align*}
        In the second line we used Cauchy--Schwarz on
        $B_{3/2+a}^d$, together with
        $\int\int_{B_a^d(v)}f(z)\dif z\dif v=\omega_da^d\int f$.
        Thus $\int f\leqslant C\delta s^{\gamma/2}$.
        H\"older's inequality and
        $\Hau^d(\mathcal T\cap B_{3/2})\leqslant C(n)$ prove
        \eqref{eq: recovered L energy powers}.

        If $0<r\leqslant1/2$, put $r=s^2/2$. The support condition
        $\mathfrak r_x\leqslant r/2$ implies
        $\mathfrak r_x\leqslant s^2$, and
        $W(x,r)\leqslant2^\beta s^{-2\beta}$. Consequently,
        \begin{align*}
            \int_0^{1/2}\frac{\dif r}{r}\int_{\mathcal T}
            \psi_{\mathcal T}W\theta_L(x,r)^q\dif\Hau^d(x)
            &\leqslant C_q2^{\beta+1}\delta^q
                     \int_0^1s^{\gamma q/2-2\beta}\frac{\dif s}{s}\\
            &=\frac{C_q2^{\beta+1}\delta^q}{\gamma q/2-2\beta}
             \leqslant\frac{4C_q2^{\beta+1}}{\gamma q}\delta^q.
        \end{align*}
        For $1/2\leqslant r\leqslant2$, use
        $W(x,r)\leqslant2^\beta$, $\theta_L(x,r)\leqslant C\delta$,
        and the graph area bound. This contributes at most
        $C_q2^\beta\delta^q\log4$ and proves
        \eqref{eq: weighted L energy powers}.
    \end{proof}

    \subsection{The transverse directions}

    \begin{lem}\label{lem: transverse shell comparison for completion}
        Set $r_c=1/(1000n)$. If $n\geqslant3$, put
        $\sigma=1/(n-1)$. For $x\in\mathcal T\cap B_{3/2}$ and
        $8\mathfrak r_x\leqslant r\leqslant r_c/4$,
        \begin{align}
            \theta_\alpha(x,r)+\theta_n(x,r)
            &\leqslant C\delta^{1-\sigma}
            \left[\theta_L(x,20r)^\sigma+
            \int_r^{r_c}(r/t)^{3/8}\theta_L(x,20t)^\sigma
                                             \frac{\dif t}{t}\right]
            \nonumber\\
            &\qquad+C\delta\left[r^{7/4}+
                         (\mathfrak r_x/r)^{7/4}\right].
            \label{eq: transverse shell comparison for completion}
        \end{align}
        On the remaining active radii $\mathfrak r_x/2\leqslant r\leqslant2$,
        the last two endpoint terms alone bound the transverse energy.
        At every active radius one also has
        $\theta_\alpha(x,r)+\theta_n(x,r)\leqslant C\delta$.
    \end{lem}
    \begin{proof}
        Fix $x,r$ and keep $L=L_{x,r}$ fixed throughout the proof.
        The transverse coordinate moment and the plane angle estimate give
        \begin{align*}
            r^{-n}\int_{B_r(x)}|\pi_L^\perp(y-x)|^2|\nabla u|^2\dif y
            &\leqslant2r^{-n}\int_{B_r(x)}
               |\pi_{L_{\mathcal A}}^\perp(y-x)|^2|\nabla u|^2\dif y
               +C\delta\theta(x,r)\leqslant C\delta.
        \end{align*}
        This proves the uniform bound. If $r<8\mathfrak r_x$, it is at
        most $C8^{7/4}\delta(\mathfrak r_x/r)^{7/4}$; if $r>r_c/4$,
        it is at most $C(4/r_c)^{7/4}\delta r^{7/4}$.
        It remains to consider $8\mathfrak r_x\leqslant r\leqslant r_c/4$.

        Use the original coordinates $y=z+w$, where $z\in L$ and
        $w\in L^\perp$, and write $z_x=\pi_Lx$, $w_x=\pi_L^\perp x$.
        For circles in this fixed plane, set
        \[
            \mathcal E_\alpha(z,t)=\fint_0^{2\pi}
             |\partial_\alpha u(z+w_x+t(\cos\alpha,\sin\alpha))|^2\dif\alpha,
            \qquad
            T(t)=t^{2-n}\int_{B_{3t/2}(x)\setminus B_{t/2}(x+L)}
                                |\pi_L\nabla u|^2\dif y.
        \]
        Here $\partial_\alpha$ denotes $t$ times the unit angular
        derivative. The fixed-plane comparison and ball inclusion imply
        \[
            T(t)\leqslant C\begin{cases}
                (r/t)^{n-2}\theta_L(x,20r),&\mathfrak r_x\leqslant t\leqslant r,\\
                (t/r)^{n-2}\theta_L(x,20t),&r\leqslant t\leqslant r_c,
            \end{cases}
            \qquad T(t)\leqslant C\delta.
        \]
        Every enlarged ball is active and $20r_c<2$.
        Fixed-fraction regularity bounds the circle endpoint energies
        by $C\delta$. The square-root circle comparison gives
        \begin{align*}
            \sqrt{\mathcal E_\alpha(z_x,r)}
            &\leqslant C\sqrt\delta
                \left[(\mathfrak r_x/r)^{7/8}+(r/r_c)^{7/8}\right]\\
            &\quad+C\int_{\mathfrak r_x}^{r_c}
               \min\{(t/r)^{7/8},(r/t)^{7/8}\}\sqrt{T(t)}\frac{\dif t}{t}.
        \end{align*}
        If $\mathfrak r_x=0$, apply the comparison first with lower
        endpoint $a>0$. The uniform bound $\mathcal E_\alpha\leqslant C\delta$
        makes its lower endpoint term tend to zero as $a\downarrow0$.

        Interpolate the two source bounds with
        $\min\{A,B\}\leqslant A^{1-\sigma}B^\sigma$. Since
        $7/8-(n-2)\sigma/2\geqslant3/8$, the inner part is at most
        \[
            C\delta^{(1-\sigma)/2}\theta_L(x,20r)^{\sigma/2}
                 \int_0^1t^{3/8}\frac{\dif t}{t}
            =\frac{8C}{3}\delta^{(1-\sigma)/2}
                          \theta_L(x,20r)^{\sigma/2}.
        \]
        For the outer part,
        \[
            \left[\int_r^{r_c}(r/t)^{3/8}
                  \theta_L(x,20t)^{\sigma/2}\frac{\dif t}{t}\right]^2
            \leqslant\frac83\int_r^{r_c}(r/t)^{3/8}
                  \theta_L(x,20t)^\sigma\frac{\dif t}{t}.
        \]
        The Green kernel at a radius between $r/4$ and $2r$ is at most
        $4^{7/8}$ times the kernel at $r$. The circle translation estimate
        on $|z-z_x|\leqslant2r$ has square at most
        $C\theta_L(x,20r)$, by the fixed-plane comparison. Squaring and
        using $\theta_L(x,20r)\leqslant C\delta$ therefore gives
        \begin{align*}
            \sup_{\substack{|z-z_x|\leqslant2r\\r/4\leqslant t\leqslant2r}}
                    \mathcal E_\alpha(z,t)
            &\leqslant C\delta^{1-\sigma}
            \left[\theta_L(x,20r)^\sigma+
                  \int_r^{r_c}(r/t)^{3/8}\theta_L(x,20t)^\sigma
                                               \frac{\dif t}{t}\right]\\
            &\qquad+C\delta\left[(\mathfrak r_x/r)^{7/4}+r^{7/4}\right].
        \end{align*}

        To treat the radial derivative, choose smooth cutoffs
        $0\leqslant\eta,\chi\leqslant1$ with $\eta=1$ on $[1/2,1]$,
        $\operatorname{supp}\eta\subset(1/4,2)$, $\chi=1$ on $B_1^{n-2}$,
        and $\operatorname{supp}\chi\subset B_2^{n-2}$.
        Set $h(s)=\int_s^\infty\eta(t)\dif t/t$, so
        $0\leqslant h\leqslant\log8$ and $-sh'(s)=\eta(s)$.
        With $\rho=|w-w_x|$, stationarity applied to
        $\chi((z-z_x)/r)h(\rho/r)(w-w_x)$ gives
        \begin{align*}
            \int\chi\eta|u_\rho|^2
            &=\int\chi\eta\bigl(|\pi_L\nabla u|^2+\rho^{-2}|u_\alpha|^2\bigr)
             -2\int\chi h|\pi_L\nabla u|^2\\
            &\qquad+2\int h\langle\nabla_{\nabla_z\chi}u,
                                      \nabla_{w-w_x}u\rangle.
        \end{align*}
        The cutoffs have the scales just specified. They equal one on
        $B_r(x)\setminus B_{r/2}(x+L)$, where
        \[
            \rho^2|\pi_L^\perp\nabla u|^2
            =\rho^2|u_\rho|^2+|u_\alpha|^2
            \leqslant r^2\bigl(|u_\rho|^2+\rho^{-2}|u_\alpha|^2\bigr).
        \]
        Discarding the nonpositive term in the stress identity, its
        tangential and angular terms are bounded respectively by
        \[
            C\theta_L(x,20r),\qquad
            C\sup_{\substack{|z-z_x|\leqslant2r\\r/4\leqslant t\leqslant2r}}
                    \mathcal E_\alpha(z,t)
        \]
        after multiplication by $r^{2-n}$. Its mixed term is bounded by
        \begin{align*}
            Cr^{2-n}\left|\int h
                  \langle\nabla_{\nabla_z\chi}u,\nabla_{w-w_x}u\rangle\right|
            &\leqslant C\left(r^{2-n}\int_{B_{3r}(x)}|\pi_L\nabla u|^2\right)^{1/2}
               \left(r^{-n}\int_{B_{3r}(x)}|w-w_x|^2|\nabla u|^2\right)^{1/2}\\
            &\leqslant C\sqrt\delta\sqrt{\theta_L(x,20r)}.
        \end{align*}
        Since $\sigma\leqslant1/2$ and $\theta_L(x,20r)\leqslant C\delta$,
        \[
            \theta_L(x,20r)+\sqrt\delta\sqrt{\theta_L(x,20r)}
            \leqslant C\delta^{1-\sigma}\theta_L(x,20r)^\sigma.
        \]
        This proves \eqref{eq: transverse shell comparison for completion}.
    \end{proof}

    \subsection{Completion of the estimates}

    \begin{prop}\label{prop: weighted energies with delta factor}
        Under the annular hypotheses, the derived whole-ball estimate
        \eqref{eq: equivalent condition for annular regions}, and the power estimate
        \eqref{eq: strong L energy decay for recovery}, there exists
        $\beta_* =\beta_*(n,M,\Lambda)>0$ such that
        \begin{equation}\label{eq: completed weighted energy estimate}
            \int_0^2\bigl(\theta_L^\beta(\mathcal T,r)+
                       \theta_\alpha^\beta(\mathcal T,r)+
                       \theta_n^\beta(\mathcal T,r)\bigr)
                       \frac{\dif r}{r}\leqslant C\delta
            \qquad(0\leqslant\beta\leqslant\beta_*).
        \end{equation}
        One may take $\beta_*=\gamma/[8(n-1)]$.
    \end{prop}
    \begin{proof}
        Put $\sigma=1/(n-1)$.
        Lemma~\ref{lem: quadratic recovery of L energy} with $q=1$
        gives the tangential estimate. Direct comparison of denominators
        gives, for $0<r\leqslant t$,
        \[
            W(x,r)\leqslant(t/r)^\beta W(x,t),\qquad
            W(x,r)\leqslant r^{-\beta},\qquad
            W(x,r)\leqslant(\mathfrak r_x/r)^{-\beta}
              \quad(\mathfrak r_x>0).
        \]
        In particular, taking $t=20r$ and using
        $\psi_{\mathcal T}(x,r)\leqslant\psi_{\mathcal T}(x,20r)$,
        \[
            \int_0^{r_c}\frac{\dif r}{r}\int_{\mathcal T}
                \psi_{\mathcal T}(x,r)W(x,r)\theta_L(x,20r)^\sigma
                        \dif\Hau^{n-2}(x)
            \leqslant C20^\beta\delta^\sigma.
        \]
        Here $20r_c<2$ and
        $\beta\leqslant\gamma\sigma/8$ permits the use of
        \eqref{eq: weighted L energy powers} with $q=\sigma$.
        Tonelli and the same weight comparison give, for each center,
        \begin{align*}
            &\int_{2\mathfrak r_x}^{r_c/4}W(x,r)
               \int_r^{r_c}(r/t)^{3/8}\theta_L(x,20t)^\sigma
                               \frac{\dif t}{t}\frac{\dif r}{r}\\
            &\qquad\leqslant\frac1{3/8-\beta}
               \int_{2\mathfrak r_x}^{r_c}W(x,t)
                         \theta_L(x,20t)^\sigma\frac{\dif t}{t}.
        \end{align*}
        Empty intervals contribute zero. Since
        $3/8-\beta>1/4$, the source terms in
        Lemma~\ref{lem: transverse shell comparison for completion}
        contribute at most
        \[
            C20^\beta\left(1+\frac1{3/8-\beta}\right)
                    \delta^{1-\sigma}\delta^\sigma\leqslant C\delta.
        \]
        The two endpoint terms have the explicit bounds
        \begin{align*}
            \int_{2\mathfrak r_x}^{2}W(x,r)r^{7/4}\frac{\dif r}{r}
            &\leqslant\frac{2^{7/4-\beta}}{7/4-\beta},\\
            \int_{2\mathfrak r_x}^{2}W(x,r)
                    (\mathfrak r_x/r)^{7/4}\frac{\dif r}{r}
            &\leqslant\frac{2^{-(7/4-\beta)}}{7/4-\beta}
              \qquad(\mathfrak r_x>0).
        \end{align*}
        At a points where $\mathfrak{r}_x=0$, the second integrand vanishes.
        The graph area bound makes their total contribution at most
        $C\delta$. This proves \eqref{eq: completed weighted energy estimate}.
    \end{proof}

    \begin{proof}[Completion of Theorem~\ref{thm: small integration of hessian in annular regions}]
        Use Proposition~\ref{prop: power decay of L energy} in
        \eqref{eq: strong L energy decay for recovery}, and fix
        $\beta=\gamma/[8(n-1)]$.
        Proposition~\ref{prop: weighted energies with delta factor}
        and Lemma~\ref{lem: weighted energy decomposition in annular regions}
        give
        \[
            \int_{\mathcal A\cap B_1}|\nabla^2u|\dif y
            \leqslant C\sqrt\delta+C\beta^{-1/2}\sqrt{C\delta}
            \leqslant C(n,M,\Lambda)\sqrt\delta.
        \]
        All bounds are uniform in the lower bound of $\mathfrak{r}_x$. If
        $\mathfrak r$ vanishes, one may either use the limiting circle
        comparison in the preceding proof, or first apply the argument
        to $\max\{\mathfrak r,\rho\}$ and then let $\rho\downarrow0$.
        The latter truncation preserves the Lipschitz bound, the full-ball
        pinching, and noncollapse by monotonicity. The estimates use only
        these bounds and the Lipschitz bounds for the graph and stopping
        function, so the nonsmooth maximum causes no difficulty. Monotone convergence
        applies to the weighted energies, and the corresponding annular
        regions increase to $\mathcal A$. This completes the proof.
    \end{proof}

\bibliography{reference}
\bibliographystyle{plain}
\end{document}